\documentclass[11pt]{amsart}
\usepackage{amssymb,amsmath,amsthm,dynkin-diagrams}
\usepackage{graphicx,xcolor}
\usepackage{xfrac}
\usepackage[textwidth=18cm,textheight=24cm,centering,a4paper]{geometry}
\usepackage{tikz,tikz-cd}
\usetikzlibrary{arrows.meta}
\usepackage{caption}
\usepackage[colorlinks=true,allcolors=black,hyperfootnotes=false]{hyperref}
\usepackage[style=alphabetic,backend=biber]{biblatex}
\usepackage{todonotes}
\DeclareFieldFormat*{title}{\mkbibquote{\mkbibemph{#1}}\addsemicolon}
\DeclareFieldFormat{journaltitle}{#1}
\DeclareFieldFormat{booktitle}{#1}
\DeclareFieldFormat[article]{volume}{\textbf{#1}}
\DeclareFieldFormat[article]{number}{no.~#1}
\DeclareFieldFormat[article]{eid}{Paper No.~#1}
\DeclareFieldFormat[article]{pages}{#1}
\DeclareFieldFormat{eprint:arxiv}{\href{https://arxiv.org/abs/#1}{arXiv:#1}}
\renewbibmacro*{in:}{\ifentrytype{article}{}{\bibstring{in}\printunit{\intitlepunct}}}
\renewbibmacro*{journal+issuetitle}{%
	\usebibmacro{journal}\setunit*{\addspace}\printfield{volume}\setunit*{\addnbspace}\printtext[parens]{\printdate}\newunit
	\printfield{number}\newunit
	\printfield{eid}\newunit}
\renewbibmacro*{publisher+location+date}{\printlist{publisher}\newunit\printlist{location}\newunit\printdate\newunit}
\DeclareBibliographyDriver{misc}{
	\usebibmacro{begentry}\usebibmacro{author}\newunit
	\usebibmacro{title}\newunit
	\printfield{howpublished}\newunit
	\usebibmacro{eprint}\setunit*{\addnbspace}\printtext[parens]{\printdate}\newunit
	\printfield{note}\newunit
	\usebibmacro{addendum+pubstate}\usebibmacro{finentry}}
\DeclareBibliographyAlias{online}{misc}

\usepackage{textcomp}

\tikzset{affine k axis/.style={gray!60, densely dotted, thin}}

\definecolor{oddtext}{RGB}{133,77,14}
\definecolor{ambientgreen}{RGB}{21,128,61}
\definecolor{moduleone}{RGB}{30,64,175}
\definecolor{moduletwo}{RGB}{56,182,245}
\definecolor{modulethree}{RGB}{147,51,234}
\definecolor{modulefour}{RGB}{4,108,78}
\definecolor{modulefive}{RGB}{74,205,128}

\tikzset{
	lattice point/.style={circle, fill=gray!75, inner sep=0pt, minimum size=3pt},
	affine level plane/.style={draw=ambientgreen, fill=ambientgreen!5, line width=0.8pt},
	affine borel plane/.style={draw=oddtext, fill=oddtext!10, line width=0.8pt},
	affine k axis/.style={gray!60, densely dotted, thin},
	affine frame/.style={-stealth, gray!70!black, thin},
	affine level label/.style={anchor=west, font=\small, text=gray!70!black},
	affine vertex/.style={circle, inner sep=0pt, minimum size=3.8pt},
	pics/affine lattice plane/.style={code={
		\foreach \x in {-2,...,2}{
			\foreach \y in {-2,...,2}{
				\pgfmathtruncatemacro{\d}{abs(\x)+abs(\y)}
				\ifnum\d<3 \node[lattice point, minimum size=2pt] at (\x,\y,0) {};\fi
			}
		}
	}},
	pics/affine integer roots/.style={code={
		\foreach \x/\y in {2/0,-2/0,0/2,0/-2}{
			\node[affine vertex, fill=red] at (\x,\y,0) {};
		}
		\foreach \x/\y in {0/0,1/1,1/-1,-1/1,-1/-1}{
			\node[affine vertex, fill=red] at (\x-0.085,\y,0) {};
			\node[affine vertex, fill=modulethree] at (\x+0.085,\y,0) {};
		}
		\foreach \x/\y in {1/0,-1/0,0/1,0/-1}{
			\node[affine vertex, fill=moduleone] at (\x-0.085,\y,0) {};
			\node[affine vertex, fill=moduletwo] at (\x+0.085,\y,0) {};
		}
	}},
	pics/affine half-integer roots/.style={code={
		\foreach \x/\y in {1/0,-1/0,0/1,0/-1}{
			\node[affine vertex, fill=modulefour] at (\x-0.085,\y,0) {};
			\node[affine vertex, fill=modulefive] at (\x+0.085,\y,0) {};
		}
	}}
}

\newcommand{\sh}[1]{\langle #1\rangle}
\allowdisplaybreaks
\newcounter{alphaequation}

\newtheorem{theoremA}{Theorem}

\theoremstyle{definition}
\newtheorem{definitionA}[theoremA]{Definition}

\theoremstyle{plain}

\numberwithin{equation}{section}
\newtheorem{conjecture}[equation]{Conjecture}
\newtheorem{theorem}[equation]{Theorem}
\newtheorem{proposition}[equation]{Proposition}
\newtheorem{definition}[equation]{Definition}

\newtheorem{lemma}[equation]{Lemma}
\newtheorem{corollary}[equation]{Corollary}
\newtheorem{remark}[equation]{Remark}
\newtheorem{notation}[equation]{Notation}

\theoremstyle{remark}
\newtheorem{example}[equation]{{\bf Example}}
\theoremstyle{plain}

\newcommand{\fa}{{\mathfrak a}}
\newcommand{\fb}{{\mathfrak b}}
\newcommand{\fw}{{\mathfrak w}}
\newcommand{\fc}{{\mathfrak c}}
\newcommand{\fg}{{\mathfrak g}}
\newcommand{\fh}{{\mathfrak h}}
\newcommand{\fsl}{{\mathfrak{sl}}}
\newcommand{\fgl}{{\mathfrak{gl}}}
\newcommand{\fs}{{\mathfrak{s}}}
\newcommand{\fsp}{{\mathfrak{sp}}}
\newcommand{\fp}{{\mathfrak p}}
\newcommand{\fq}{{\mathfrak q}}

\newcommand{\fn}{{\mathfrak n}}
\newcommand{\fl}{{\mathfrak l}}
\newcommand{\Iw}{{\mathcal I}}
\newcommand{\Tau}{\mathbb T}
\newcommand{\Ofd}{{\mathcal{O}^{\mathrm{fd}}}}

\newcommand{\Ddeg}{D(2|1,\mathrm{deg})}
\newcommand{\Daff}{D^{(1)}(2|1,\mathrm{deg})}

\DeclareMathOperator{\Id}{Id}

\newcommand{\Lind}{\mathbf{L}\widetilde{\Ind}}
\newcommand{\Rcoind}{\mathbf{R}\widetilde{\coInd}}
\DeclareMathOperator{\Res}{Res}
\DeclareMathOperator{\Ind}{Ind}
\DeclareMathOperator{\ch}{ch}
\DeclareMathOperator{\coInd}{coInd}
\DeclareMathOperator{\Hom}{Hom}
\DeclareMathOperator{\U}{U}
\DeclareMathOperator{\Ext}{Ext}
\DeclareMathOperator{\coker}{coker}

\newcommand{\Kom}{\operatorname{Kom}}

\newcommand{\sto}{{\scriptstyle\ellipticarrow}}
\newcommand{\sfrom}[1]{{\scriptstyle\ellipticarrowcw{#1}}}

\newcommand{\fK}{{\mathbf{K}}}
\newcommand{\fT}{{\mathbf{T}}}
\newcommand{\fZ}{{\mathbf{Z}}}
\newcommand{\fM}{{\mathbf{M}}}

\usepackage[normalem]{ulem}
\usepackage{color}

\newcommand{\ttt}{\text{-}}

\definecolor{oddtext}{RGB}{133,77,14}
\definecolor{vtwo}{RGB}{8,145,178}
\definecolor{vone}{RGB}{190,24,93}
\definecolor{evenroot}{RGB}{255,0,0}
\colorlet{oddrootone}{moduleone}
\colorlet{oddroottwo}{moduletwo}
\colorlet{oddrootthree}{modulethree}
\colorlet{oddrootfour}{modulefour}
\colorlet{oddrootfive}{modulefive}

\tikzset{
  inclusion box/.style={
    draw=oddtext,
    fill=oddtext!6,
    line width=1.1pt,
    rounded corners=5pt
  },
  vertex/.style={circle, fill=black, inner sep=0pt, minimum size=4.5pt},
  top row vertex/.style={vertex, fill=red},
  every label/.style={font=\Large},
  box label/.style={font=\Large, text=oddtext},
  root vertex/.style={circle, inner sep=0pt, minimum size=4.5pt},
  even vertex/.style={root vertex, fill=evenroot},
  odd one/.style={root vertex, fill=oddrootone},
  odd two/.style={root vertex, fill=oddroottwo},
  odd node/.style={
    circle,
    draw=black,
    fill=white,
    line width=0.8pt,
    minimum size=7.5mm,
    inner sep=0pt,
    font=\Large
  },
  root label/.style={font=\normalsize},
  ambient box/.style={
    draw=vtwo,
    fill=vtwo!5,
    line width=1.1pt,
    rounded corners=7pt
  },
  ambient label/.style={font=\Large, text=vtwo},
  lattice point/.style={circle, fill=gray!30, inner sep=0pt, minimum size=3pt},
  weight label/.style={font=\small, text=gray!70!black},
  affine root vertex/.style={circle, inner sep=0pt, minimum size=3.2pt},
  affine even vertex/.style={affine root vertex, fill=evenroot},
  affine odd one/.style={affine root vertex, fill=oddrootone},
  affine odd two/.style={affine root vertex, fill=oddroottwo},
  affine odd three/.style={affine root vertex, fill=oddrootthree},
  affine odd four/.style={affine root vertex, fill=oddrootfour},
  affine odd five/.style={affine root vertex, fill=oddrootfive},
  affine lattice point/.style={circle, fill=gray!30, inner sep=0pt, minimum size=2pt},
  affine level label/.style={font=\small, text=gray!70!black},
  affine box label/.style={font=\large, text=oddtext},
  affine level plane/.style={fill=gray!4, draw=none},
  affine borel plane/.style={fill=oddtext!12, draw=none},
  affine borel edge/.style={draw=oddtext, line width=0.8pt, rounded corners=7pt},
  pics/affine lattice plane/.style={code={
    \foreach \x in {-2,...,2}{
      \foreach \y in {-2,...,2}{
        \pgfmathtruncatemacro{\d}{abs(\x)+abs(\y)}
        \ifnum\d<3 \node[affine lattice point] at (\x,\y) {};\fi
      }
    }
  }},
  pics/affine integer roots/.style={code={
    \foreach \x/\y in {-2/0,2/0,0/-2,0/2}{
      \node[affine even vertex] at (\x,\y) {};
    }
    \foreach \x/\y in {-1/-1,-1/1,1/-1,1/1}{
      \node[affine even vertex] at (\x-0.08,\y) {};
      \node[affine odd five] at (\x+0.08,\y) {};
    }
    \node[affine even vertex] at (-0.08,0) {};
    \node[affine odd five] at (0.08,0) {};
    \foreach \x/\y in {-1/0,1/0,0/-1,0/1}{
      \node[affine odd one] at (\x-0.10,\y) {};
      \node[affine odd two] at (\x+0.10,\y) {};
    }
  }},
  pics/affine half-integer roots/.style={code={
    \foreach \x/\y in {-1/0,1/0,0/-1,0/1}{
      \node[affine odd three] at (\x-0.10,\y) {};
      \node[affine odd four] at (\x+0.10,\y) {};
    }
  }}
}

\newcommand{\ellipticpath}{%
  (-140:0.75ex and 0.42ex)
  arc[start angle=-140, end angle=115, x radius=0.75ex, y radius=0.42ex]
  -- +(-0.22ex, 0)%
}

\newcommand{\drawelliptic}[1]{%
  \tikz[baseline=-0.45ex, scale=#1]{%
    \draw[->, >=stealth, line width=0.42pt] \ellipticpath;}%
}

\newcommand{\ellipticarrow}{%
  \mathchoice{\drawelliptic{1.0}}{\drawelliptic{1.0}}%
             {\drawelliptic{0.72}}{\drawelliptic{0.55}}}

\newcommand{\ellipticarrowcw}[1]{%
  \overset{#1}{\mathchoice
    {\drawellipticcw{1.0}}
    {\drawellipticcw{1.0}}
    {\drawellipticcw{0.72}}
    {\drawellipticcw{0.55}}}}

\newcommand{\drawellipticcw}[1]{%
  \tikz[baseline=-0.45ex, scale=#1]{%
    \draw[->, >=stealth, line width=0.42pt]
      (160:0.75ex and 0.42ex)
      arc[start angle=160, end angle=-115, x radius=0.75ex, y radius=0.42ex]
      -- +(-0.22ex, 0);}%
}

\begin{document}

	\author[Arthamonov]{Semeon Arthamonov}
	\address{Semeon Arthamonov:\newline
        Beijing Institute of Mathematical Sciences and Applications (BIMSA), 
		No. 544, Hefangkou Village, Huaibei Town, Huairou District, Beijing 101408.}
\email{arthamonov@bimsa.cn}

	\author[Khoroshkin]{Anton Khoroshkin}
	\address{Anton Khoroshkin: \newline
		Department of Mathematics, University of Haifa, Mount Carmel, 3498838, Haifa, Israel
	}
	\email{khoroshkin@gmail.com}
	
	\author[Makedonskyi]{Ievgen Makedonskyi}
	\address{Ievgen Makedonskyi:\newline
		Beijing Institute of Mathematical Sciences and Applications (BIMSA), 
		No. 544, Hefangkou Village, Huaibei Town, Huairou District, Beijing 101408.}
	\email{mak@bimsa.cn}
\author[Sarafannikov]{Daniil~Sarafannikov}
\address{Daniil Sarafannikov:\newline
Qiuzhen College, Tsinghua University, Beijing, China. }
\email{sardanis123@gmail.com}

	\title{Double Affine Hecke Algebras from Lie Superalgebras}

\dedicatory{To the memory of Oleg Ogievetsky (1958–2026)}
    
	\begin{abstract}
The goal of this paper is to provide a unified framework in which affine and double affine Hecke algebras, as well as spherical subalgebras, arise via decategorification from the representation theory of Lie superalgebras. Restricting finite-dimensional modules to a subalgebra defines a functor with two derived adjoints: induction and coinduction. For ordinary Lie algebras, these adjoints differ by a twist, which comes from Serre duality on flag varieties. The main novelty of this paper is that the odd part of a Lie superalgebra can compensate for this twist. We introduce a class of parabolic embeddings for which this occurs, called \emph{balanced embeddings}, defined by a combinatorial condition on weights. Every suitable collection of minimal balanced embeddings produces a Hecke-type algebra together with its polynomial representation. The generators come from autoequivalences of a derived category and satisfy the quadratic Hecke relations; the parameters record the grading of the odd part; and the self-adjointness and unitarity properties follow from the adjunctions between the functors. On the other hand, a suitable collection of subalgebras with balanced intersections yields the spherical subalgebra of a double affine Hecke algebra. In this way, we recover the affine and double affine Hecke algebras of reduced root systems with equal parameters, the double affine Hecke algebras of type $C^\vee C_n$ with all their parameters, and the genus-two generalization of the spherical double affine Hecke algebra. A further example comes from a degeneration of the affine Lie superalgebra $\widehat{\mathfrak{sl}(n|n)}$.
\end{abstract}

	\maketitle
\thispagestyle{empty}    
\enlargethispage{3\baselineskip}
\par\removelastskip\kern-2.5em
{\small { \tableofcontents }}

	\section{Introduction}\label{sec:Introduction}

	\subsection{Hecke algebras: from Coxeter groups to genus two}\label{ssec:IntroHistory}
	The Hecke algebra of a Coxeter group $W$ with the simple reflections $s_1,\dots,s_n$ is a deformation of the group algebra of $W$ with a parameter $t$. Its generators $T_1,\dots,T_n$ satisfy the same braid relations as $s_1,\dots,s_n$, while the relations $s_i^2=1$ are replaced by the quadratic relations
	\begin{equation}\label{eq:IntroQuadratic}
		(T_i+1)(T_i-t)=0.
	\end{equation}
	These algebras go back to Iwahori~\cite{Iwahori-1964}, who studied the convolution algebra of the functions on a finite Chevalley group that are invariant under the left and right translations by a Borel subgroup. For the Chevalley groups over $p$-adic fields and their Iwahori subgroups the same construction~\cite{IwahoriMatsumoto-1965} gives the affine Hecke algebras (AHA). The AHA is generated by the Hecke algebra of a finite Weyl group $W$ and by the commuting elements $X^\lambda$, where $\lambda$ runs over the weight lattice $P$, see~\cite{Lusztig-1989}. It acts on the ring of Laurent polynomials $\mathbb Z[t^{\pm1}][P]$: the elements $X^\lambda$ act by multiplication, and the generators $T_i$ act by the Demazure--Lusztig operators. This is the polynomial representation of the AHA.

	Cherednik~\cite{Cherednik-1992} added a generator $T_0$, which corresponds to the affine simple root and involves a $q$-shift of the variables. This gives the double affine Hecke algebra (DAHA), which depends on the parameters $q$ and $t$. Its spherical subalgebra acts on the $W$-invariant Laurent polynomials and contains the commuting $q$-difference operators of Macdonald. These operators are self-adjoint with respect to an explicit scalar product, and their common eigenfunctions are the Macdonald polynomials~\cite{Macdonald-2000}, see also the books~\cite{Cherednik-2005,Macdonald-2003}. The DAHA of type $C^\vee C_n$~\cite{Sahi-1999} has the largest number of parameters and governs the Koornwinder polynomials~\cite{Koornwinder-1992}.

	A generalization of a different kind comes from topology. The group $SL_2(\mathbb Z)$, which is the mapping class group of the torus with one puncture, acts by automorphisms on the spherical DAHA of type $A_1$, and Arthamonov and Shakirov~\cite{ArthamonovShakirov-2019} constructed an analogue of this algebra for the closed surface of genus two. We call it the genus two DAHA.

	The definitions of these algebras are different, but the algebras have common features: they act by explicit operators on (symmetric) Laurent polynomials, their generators $T_i$ satisfy quadratic relations, and the difference operators in their spherical subalgebras are self-adjoint. This leads to the question that we study in this paper.
	\begin{quote}
		\emph{What is the common reason for these properties, and can it be used to find new algebras?}
	\end{quote}

	Our answer comes from the representation theory of Lie superalgebras over an algebraically closed field $\Bbbk$ of characteristic zero, and it is based on two previous papers. In~\cite{KKhM} the polynomial representations of the AHA and of the DAHA were realized as the Grothendieck groups of the categories of graded finite-dimensional modules over the Lie superalgebras $\fb\otimes\Bbbk[\xi]$ and $\Iw\otimes\Bbbk[\xi]$, where $\fb$ is a Borel subalgebra, $\Iw$ is the Iwahori subalgebra, and $\xi$ is an odd variable. The operators $T_i$ come from the restriction and the derived induction functors. In~\cite{AMS} the difference operators of~\cite{ArthamonovShakirov-2019} were obtained in a similar way from a degeneration of the Lie superalgebra $D(2|1,\alpha)$. Both papers use embeddings $\fc\subset\fa$ of Lie superalgebras with the same remarkable property:
	\begin{equation}\label{eq:IntroBalance}
		\emph{the sum of the weights of $\fa_{\overline1}/\fc_{\overline1}$ is equal to the sum of the weights of $\fa_{\overline0}/\fc_{\overline0}$.}
	\end{equation}
	In this paper we study such embeddings systematically. We show that they produce the affine and the double affine Hecke algebras and the genus two DAHA in a uniform way, and we construct more examples.

	\subsection{The main idea in rank \texorpdfstring{$1$}{1} examples}\label{ssec:IntroIdea}
	Let us explain the main idea in the case when the even part of $\fa/\fc$ is one-dimensional. Let $\fb=\Bbbk h\oplus\Bbbk e$ be the Borel subalgebra of $\fsl_2=\Bbbk f\oplus\Bbbk h\oplus\Bbbk e$, let $\alpha=2\varpi$ be the positive root, and let $x:=X^{\varpi}$, so that the characters of finite-dimensional integrable $\fb$-modules belong to $\mathbb Z[x^{\pm1}]$.
The restriction functor $\Res$ from $\fsl_2$-modules to $\fb$-modules has a left and a right derived adjoint functor, the induction $\Lind$ and the coinduction $\Rcoind$. The coinduction computes the cohomology of homogeneous vector bundles on $\mathbb P^1$~\cite{Bot57}, and the Serre duality on $\mathbb P^1$ says that
	\[\Lind(V)\simeq\Rcoind(V\otimes\Bbbk_\alpha)[1],\]
	where $\Bbbk_\alpha$ is the one-dimensional module of weight $\alpha$. On the level of characters the composition $\Res\circ\Lind$ is the Demazure operator~\cite{Jos85,vdK93}
	\[Df(x)=\frac{f(x)-x^{-2}f(x^{-1})}{1-x^{-2}}.\]
	Since $D^2=D$, the operator $T:=D-1$ satisfies the relation~\eqref{eq:IntroQuadratic} for the degenerate value $t=0$.

Now let $\fc\subset\fw$ be an embedding of Lie superalgebras with the same even part, and let $[\fw_{\overline1},\fw_{\overline1}]=0$. Then the induction and the coinduction are exact functors, and they also differ by a twist:
	\[\Ind(V)\simeq\coInd\bigl(V\otimes\Lambda^{\mathrm{top}}(\fw_{\overline1}/\fc_{\overline1})\bigr).\]
	Every embedding $\fc\subset\fa$ with $[\fa_{\overline1},\fa_{\overline1}]=0$ is the composition of the odd step $\fc\subset\fc_{\overline0}\oplus\fa_{\overline1}$ and the even step $\fc_{\overline0}\oplus\fa_{\overline1}\subset\fa$. The main idea of this paper is that \emph{the twist of the odd step can cancel the twist of the even step}: this happens if and only if the condition~\eqref{eq:IntroBalance} holds. Here are two examples with the even part $\fb\subset\fsl_2$.

	\smallskip\noindent\textbf{Type $A_1$.} Let $\fc:=\fb\otimes\Bbbk[\xi]\subset\fa:=\fsl_2\otimes\Bbbk[\xi]$, where $\xi$ is an odd variable, see Figure~\ref{fig:SupercurrentsSl2} on page~\pageref{fig:SupercurrentsSl2}. The quotient $\fa/\fc$ is spanned by the even vector $f$ and the odd vector $f\xi$, both of weight $-\alpha$. So the twists cancel each other, and only the shifts survive: $\Lind(V)\simeq\Rcoind(V)\sh{1}[1]$, where $\sh{1}$ is the shift of the degree in $\xi$. If the variable $t$ counts this degree, then $[\Res\circ\Lind]f=D(\varphi f)$, where $\varphi=1+tx^{-2}$ is the character of $\Lambda(\fa_{\overline1}/\fc_{\overline1})$.

\begin{figure}[ht]
	\centering
	\begin{tikzpicture}[x=1.3cm,y=1.3cm, scale=0.7]
		\draw[ambient box] (-2.7,-0.95) rectangle (2.7,1.9);
		\draw[inclusion box] (-0.4,-0.75) rectangle (2.45,1.7);
		\foreach \x in {-3,...,3}{
			\foreach \y in {0,1}{
				\node[lattice point] at (\x,\y) {};
			}
		}
		\foreach \x/\w in {-3/-3\varpi,-2/-\alpha,-1/-\varpi,0/0,1/\varpi,2/\alpha,3/3\varpi}{
			\node[weight label] at (\x,-1.25) {$\w$};
		}
		\node[even vertex, label=above:$f$] at (-2,0) {};
		\node[even vertex, label=above:$h$] at (0,0) {};
		\node[even vertex, label=above:$e$] at (2,0) {};
		\node[odd one, label={[text=oddrootone]above:$v_1^-$}] at (-1.25,1) {};
		\node[odd two, label={[text=oddroottwo]above:$v_2^-$}] at (-0.75,1) {};
		\node[odd one, label={[text=oddrootone]above:$v_1^+$}] at (0.75,1) {};
		\node[odd two, label={[text=oddroottwo]above:$v_2^+$}] at (1.25,1) {};
		\node[ambient label] at (-1,-0.45) {$\fa$};
		\node[box label] at (1,-0.45) {$\fc$};
	\end{tikzpicture}
	\caption{The weights of the embedding $\fc\hookrightarrow\fa$ of Example~\ref{ex:CveeC1}. The bottom row contains the even basis elements $f,h,e$, and the top row contains the odd basis elements $v_i^{\pm}$; the vectors $v_1^{\pm}$ and $v_2^{\pm}$ of the same weight are drawn side by side. The gray dots form the weight lattice $P=\mathbb Z\varpi$ of $\fsl_2$ in each row, and $\alpha=2\varpi$.}\label{fig:CveeC1}
\end{figure}
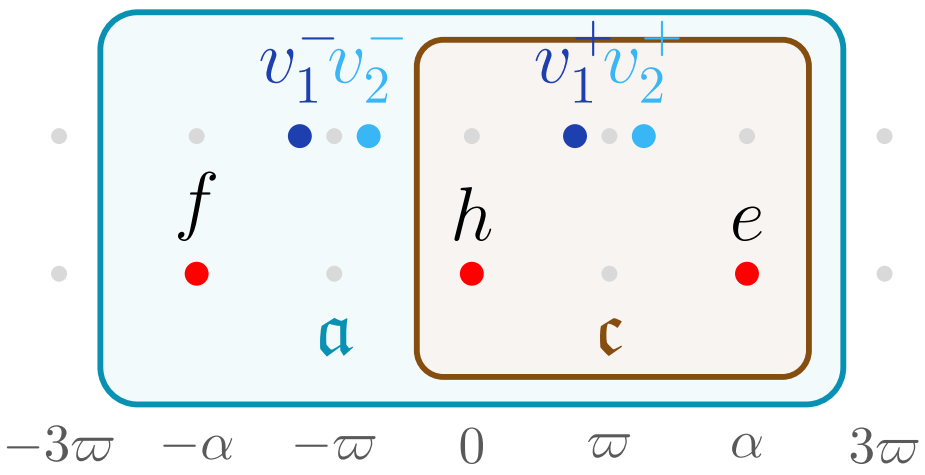

	\smallskip\noindent\textbf{Type $C^\vee C_1$.} Let $\fa_{\overline0}:=\fsl_2$, and let $\fa_{\overline1}$ be the sum of two copies of the two-dimensional $\fsl_2$-module, whose degrees are counted by independent variables $t_1$ and $t_2$. Let $\fc_{\overline0}:=\fb$, and let $\fc_{\overline1}$ be spanned by the two highest weight vectors, see Figure~\ref{fig:CveeC1} on p. \pageref{fig:CveeC1}. The quotient $\fa/\fc$ is spanned by the even vector $f$ and by two odd vectors of weight $-\frac12\alpha$. So the twists cancel each other again, and $[\Res\circ\Lind]f=D(\varphi f)$ with $\varphi=(1+t_1x^{-1})(1+t_2x^{-1})$.

	\smallskip
	In both examples let $T:=[\Res\circ\Lind]-1$. The operator $D$ commutes with the multiplication by the polynomials that are invariant under $x\mapsto x^{-1}$, and its image consists of such polynomials. Hence $(T+1)^2=D(\varphi)(T+1)$. Since $D(\varphi)=1-t$ in the first example and $D(\varphi)=1-t_1t_2$ in the second one, we get
	\[(T+1)(T+t)=0\qquad\text{and}\qquad(T+1)(T+t_1t_2)=0.\]
	In the first example $T$ is the Demazure--Lusztig operator with the parameter $-t$, and together with the multiplications by $x^{\pm1}$ it generates the AHA of type $A_1$. In the second one $T$ is one of the two generators $T_0$, $T_1$ of the DAHA of type $C^\vee C_1$; the other one comes in the same way from the affine simple root and depends on two more parameters. We see that \emph{the parameter of the quadratic relation is the degree of the top exterior power of $\fa_{\overline1}/\fc_{\overline1}$}, and the sign comes from the homological shift $[1]$. Moreover, since the twists cancel each other, the functor $\Res\circ\Lind$ is self-adjoint up to shifts, and the operator $T$, unlike $D-1$, is invertible and lifts to an autoequivalence of the derived category of $\fc$-modules.

	\subsection{The framework and the main theorems}\label{ssec:IntroFramework}
	A Lie superalgebra $\fg=\fg_{\overline0}\oplus\fg_{\overline1}$ is called \emph{Cartan-decomposable} (Definition~\ref{def:AKMSLiesuperalbegra}) if $[\fg_{\overline1},\fg_{\overline1}]=0$ and $\fg\simeq\fg^{\mathrm{red}}\ltimes R$, where $\fg^{\mathrm{red}}=\fn^-\oplus\fh\oplus\fn^+$ is a reductive Lie algebra with a fixed triangular decomposition, and $R$ is a residually nilpotent ideal. We assume that $\fg$ is graded by a free abelian group $\Tau$ of finite rank and that $\fg_{\overline0}$ has degree zero; the degrees of $\fg_{\overline1}$ supply the parameters of the Hecke algebras. Let $\Ofd(\fg)$ be the category of finite-dimensional $\Tau$-graded $\fg$-modules that are integrable with respect to $\fg^{\mathrm{red}}$. The shift $\sh{\underline\tau}$ of the $\Tau$-grading multiplies the characters by $t^{\underline\tau}$.

	An embedding $\fc\hookrightarrow\fa$ of Cartan-decomposable Lie superalgebras is called \emph{parabolic} if
	\[\fh_{\fc}=\fh_{\fa},\qquad\fn^+_{\fa}\subset\fc,\qquad\fa_{\overline0}\subset\fc+\fn^-_{\fa}\qquad\text{and}\qquad\dim\fa/\fc<\infty.\]
	Under mild assumptions on the radical of $\fa$, see~\S\ref{sssec:ReductionToParabolic}, the restriction functor has the derived adjoint functors
	\[\Lind^{\fa}_{\fc}\ \dashv\ \Res^{\fa}_{\fc}\ \dashv\ \Rcoind^{\fa}_{\fc}\]
	between $D^b(\Ofd(\fc))$ and $D^b(\Ofd(\fa))$. The two adjoint functors differ by a homological shift and by the product of the even and the odd twists (Proposition~\ref{prop:InductionCoinductionTwist}).

	Let $W$ be the Weyl group and $\rho_{\bar0}$ the half-sum of the positive roots of $\fa^{\mathrm{red}}$.
	\begin{definitionA}[see Definitions~\ref{def:BalancedEmbedding} and~\ref{def:MinimalBalanced}]\label{def:IntroBalanced}
		A parabolic embedding $\fc\hookrightarrow\fa$ is called \emph{balanced} if the condition~\eqref{eq:IntroBalance} holds and for every weight $\lambda$ of $\Lambda(\fa_{\overline1}/\fc_{\overline1})$ the weight $\lambda+\rho_{\bar0}$ either is singular, i.e.\ fixed by a reflection in $W$, or belongs to the convex hull $\operatorname{conv}(W\rho_{\bar0})$.

		A balanced embedding is called \emph{minimal} if no weight of the intermediate exterior powers $\Lambda^i(\fa_{\overline1}/\fc_{\overline1})$, $0<i<\dim\fa_{\overline1}/\fc_{\overline1}$, belongs to the orbit $W\cdot0=W\rho_{\bar0}-\rho_{\bar0}$.
	\end{definitionA}
	By the Borel--Weil--Bott theorem, the second condition implies that the derived induction of the trivial module has only trivial constituents (Theorem~\ref{thm:InductionOfTrivial}). Both embeddings of~\S\ref{ssec:IntroIdea} are minimal balanced.

	\begin{theoremA}[Proposition~\ref{prop:BalancedSerreDuality}, Theorem~\ref{thm:UpperTriangular}]\label{thm:IntroBalanced}
		Let $\fc\hookrightarrow\fa$ be a balanced embedding, let $d:=\dim\fa_{\overline0}/\fc_{\overline0}$, and let $\underline w\in\Tau$ be the degree of $\Lambda^{\mathrm{top}}(\fa_{\overline1}/\fc_{\overline1})$.
		\begin{enumerate}
			\item We have $\Lind^{\fa}_{\fc}\simeq\Rcoind^{\fa}_{\fc}\circ\sh{\underline w}[d]$. In particular, the \emph{Zuckerman functor} $\fZ_{\fc\sto\fa}:=\Res^{\fa}_{\fc}\circ\Lind^{\fa}_{\fc}$ is self-adjoint up to shifts.
	\item Suppose that $\rho_{\bar0}$ is a vertex of the convex hull $\Pi$ of the $W$-orbits of all the weights $\lambda+\rho_{\bar0}$ of Definition~\ref{def:IntroBalanced}. Then on the level of characters the induction is upper triangular: for the simple $\fc$-module $L_{\fc}(\lambda)$ with highest weight $\lambda$, the class of $\Lind^{\fa}_{\fc}(L_{\fc}(\lambda))$ is a linear combination over $\mathbb Z[\Tau]$ of the characters of the simple $\fa$-modules with highest weights $\mu\preccurlyeq\lambda_+$, where $\lambda_+$ is the dominant weight in the orbit $W\lambda$, and $\mu\preccurlyeq\nu$ means that $\nu-\mu$ is a nonnegative multiple of $\rho_{\bar0}-p$ for some $p\in\Pi$.
		\end{enumerate}
	\end{theoremA}
If all the weights $\lambda+\rho_{\bar0}$ belong to $\operatorname{conv}(W\rho_{\bar0})$, then $\Pi=\operatorname{conv}(W\rho_{\bar0})$, and $\preccurlyeq$ is the usual dominance order (Remark~\ref{rem:OddOrder}). Otherwise, the order $\preccurlyeq$ is larger, and it takes into account the odd roots as well. The assumption on $\rho_{\bar0}$ holds in all our examples.

	\begin{theoremA}[Theorems~\ref{thm:Spherical},~\ref{thm:HeckeRelations}, Corollary~\ref{cor:HeckeInvertible}]\label{thm:IntroMinimal}
		Let $\fc\hookrightarrow\fa$ be a minimal balanced embedding with $d\geq1$, where $d$ and $\underline w$ are as in Theorem~\ref{thm:IntroBalanced}. 
        \begin{enumerate}
        \item Then the restriction functor $\Res^{\fa}_{\fc}\colon D^b(\Ofd(\fa))\rightarrow D^b(\Ofd(\fc))$ is spherical, and
        \begin{equation*}
        \fZ_{\fc\sto\fa}\circ\fZ_{\fc\sto\fa}\simeq \fZ_{\fc\sto\fa}\oplus\fZ_{\fc\sto\fa}\sh{\underline w}[d].
        \end{equation*}
		\item The \emph{Hecke functor} $\fT_{\fc\sto\fa}$, defined by the exact triangle $\Id\rightarrow\fZ_{\fc\sto\fa}\rightarrow\fT_{\fc\sto\fa}\xrightarrow{+1}$, is an autoequivalence of $D^b(\Ofd(\fc))$, and the operator $[\fT_{\fc\sto\fa}]$ on the Grothendieck group $K_0(\Ofd(\fc))$ satisfies the quadratic relation
		\begin{equation}\label{eq:IntroHeckeQuadratic}
			\bigl([\fT_{\fc\sto\fa}]+1\bigr)\bigl([\fT_{\fc\sto\fa}]-(-1)^{d}t^{\underline w}\bigr)=0.
		\end{equation}
        \end{enumerate}
	\end{theoremA}
	For the theory of spherical functors see~\cite{AnnoLogvinenko-2017,Kuznetsov-2019}. Up to a homological shift, $\fT_{\fc\sto\fa}$ is the inverse of the spherical twist corresponding to $\Res^{\fa}_{\fc}$.

	\subsection{Hecke-type algebras and the main examples}\label{ssec:IntroExamples}
	To get algebras with several generators, we consider several embeddings inside one Lie superalgebra $\fg$, whose even part may be an affine Lie algebra.

	\begin{definitionA}[see Definition~\ref{def:HeckeFamily}]\label{def:IntroHeckeFamily}
		A collection of Lie superalgebras $\fc\subset\fa_i\subset\fg$, $i=0,\dots,n$, is called a \emph{balanced Hecke-type family} if all the embeddings $\fc\hookrightarrow\fa_i$ are minimal balanced and $\fc_{\overline0}\neq(\fa_i)_{\overline0}$.
	\end{definitionA}
	For a balanced Hecke-type family of the Hecke functors $\fT_i:=\fT_{\fc\sto\fa_i}$ and the tensor products $X^\lambda:=\Bbbk_\lambda\otimes-$ with the one-dimensional $\fc$-modules act on the same category $D^b(\Ofd(\fc))$. The algebra
	\[\mathcal H(\fg;\fa_0,\dots,\fa_n;\fc)\subset\operatorname{End}_{\mathbb Z[\Tau]}\bigl(K_0(\Ofd(\fc))\bigr)\]
	generated over $\mathbb Z[\Tau]$ by the operators $[\fT_i]^{\pm1}$ and $[X^\lambda]$ is called the \emph{balanced affine Hecke algebra} or, if $\fg_{\overline0}$ is an affine Lie algebra, the \emph{balanced double affine Hecke algebra} (Definition~\ref{def:AffineHeckeType}). The space $K_0(\Ofd(\fc))$ is its polynomial representation. 
	\begin{theoremA}[Theorem~\ref{thm:HeckeRelations}]\label{thm:IntroHecke}
		Let $\fa_0,\dots,\fa_n$ be a balanced Hecke-type family. The operators $[\fT_i]$ satisfy the quadratic relations~\eqref{eq:IntroHeckeQuadratic}. The operators $[\fT_i]$ and $[X^\lambda]$ are unitary with respect to the graded $\Ext$-pairing (Definition~\ref{def:GradedExtPairing}), whenever it is well defined. If $\dim(\fa_i)_{\overline0}/\fc_{\overline0}=1$, then
		\[\bigl([\fT_i]+1\bigr)[X^\lambda]-[X^{s_i\lambda}]\bigl([\fT_i]+1\bigr)=\frac{X^\lambda-X^{s_i\lambda}}{1-X^{-\alpha_i}}\,\varphi_i,\]
		where $-\alpha_i$ is the weight of $(\fa_i)_{\overline0}/\fc_{\overline0}$, $s_i$ is the corresponding reflection, and $\varphi_i$ is the character of $\Lambda\bigl((\fa_i)_{\overline1}/\fc_{\overline1}\bigr)$.
	\end{theoremA}
	For the AHA the last formula is the Bernstein--Lusztig relation. We do not claim that the braid relations hold for an arbitrary balanced Hecke-type family, see Remark~\ref{rem:BraidRelations}.

	\begin{definitionA}[see Definition~\ref{def:SphericalFamily}]\label{def:IntroSphericalFamily}
		A collection of Lie superalgebras $\fp_i\subset\fg$, $i=0,\dots,m$, is called a \emph{spherical family} if all the embeddings $\fp_i\cap\fp_0\hookrightarrow\fp_0$, $i\neq 0$, are balanced.
	\end{definitionA}
	These embeddings need not be minimal, and the word ``spherical'' refers here to the spherical subalgebras of Hecke algebras. The \emph{Macdonald functors} of a spherical family are the endofunctors
	\[\fM_{0\sfrom{}i}:=\Lind^{\fp_0}_{\fp_0\cap\fp_i}\circ\Res^{\fp_i}_{\fp_0\cap\fp_i}\circ\Lind^{\fp_i}_{\fp_0\cap\fp_i}\circ\Res^{\fp_0}_{\fp_0\cap\fp_i},\qquad i=1,\dots,m,\]
	of the category $D^b(\Ofd(\fp_0))$. The operators $[\fM_{0\sfrom{}i}]$ and the multiplications by the elements of $K_0(\Ofd(\fp_0))$ generate the \emph{balanced spherical affine Hecke algebra} (Definition~\ref{def:SphericalHecke}). If a diagram automorphism $\pi$ of $\fg$ maps $\fp_0$ to $\fp_i$, we also consider the functor $\fM_{0\sfrom{\pi}i}:=\Lind^{\fp_0}_{\fp_0\cap\fp_i}\circ\Res^{\fp_i}_{\fp_0\cap\fp_i}\circ\pi$.

	\begin{theoremA}[Theorem~\ref{thm:MacdonaldAdjoint}, Corollary~\ref{cor:MacdonaldSelfAdjoint}]\label{thm:IntroMacdonald}
		For a spherical family the functors $\fM_{0\sfrom{}i}$, and the functors $\fM_{0\sfrom{\pi}i}$ with $\pi^2=\Id$, are self-adjoint up to shifts. After a suitable normalization, the corresponding operators on $K_0(\Ofd(\fp_0))$ are self-adjoint with respect to the graded $\Ext$-pairing, whenever it is well defined.
	\end{theoremA}
	By Lemma~\ref{lem:ExtPairingExplicit}, this pairing is given by the constant term of an explicit product, like the scalar products in the theory of Macdonald polynomials.

	Our first main examples are collected in Table~\ref{tab:MainExamples}. The first three are the known algebras in their polynomial representations. For the DAHA the Macdonald functors give the Macdonald and the Koornwinder $q$-difference operators.
     In the last two examples some singular weights lie outside the convex hull; this is why Definition~\ref{def:IntroBalanced} allows them, and why the odd roots are needed in Theorem~\ref{thm:IntroBalanced}(2). In particular, we recover the self-adjointness of the operators of~\cite{ArthamonovShakirov-2019}, which was proved in~\cite{AMS}.
	\begin{table}[ht]
		\centering\small
		\renewcommand{\arraystretch}{1.3}
		\begin{tabular}{l|l|l|l|l}
			algebra & $\fg_{\overline0}$ & $\fg_{\overline1}$ & parameters & see\\\hline
			AHA with equal parameters & $\fs$ & $\fs\otimes\xi$ & $t$ & Ex.~\ref{ex:AHA}\\
			DAHA with equal parameters & $\widehat{\fs}$ & $\widehat{\fs}\otimes\xi$ & $q,t$ & Ex.~\ref{ex:DAHA}, \ref{ex:MacdonaldOperators}\\
			DAHA of type $C^\vee C_n$ & $\widehat{\fsp_{2n}}$ & $\bigl(V_{\varepsilon_1}^{\oplus2}\oplus V_{\varepsilon_1+\varepsilon_2}\oplus z^{\frac12}V_{\varepsilon_1}^{\oplus2}\bigr)[z^{\pm1}]$ & $q,t_1,\dots,t_5$ & Ex.~\ref{ex:CveeCn}, \ref{ex:Koornwinder}\\
			genus two DAHA & $\widehat{\fsl_2\oplus\fsl_2\oplus\fsl_2}$ & $(\Bbbk^2\otimes\Bbbk^2\otimes\Bbbk^2)[z^{\pm1}]$ & $q,t$ & Ex.~\ref{ex:GenusTwo}\\
			degeneration of $\widehat{\fsl(n|n)}$ & $\widehat{\fsl_n\oplus\fsl_n}$ & $(V\otimes U^*\oplus U\otimes V^*)[z^{\pm1}]$ & $q,t_1,t_2$ & \S\ref{sec:DegeneratedGL}
		\end{tabular}
		\caption{The main examples. Here $\fs$ is a simple Lie algebra, $V_\lambda$ is the simple $\fsp_{2n}$-module with highest weight $\lambda$, and $V$ and $U$ are the tautological modules of the two summands $\fsl_n$.}\label{tab:MainExamples}
	\end{table}

	In the last example we choose a Borel subalgebra of $\widehat{\fsl(n|n)}$ with odd simple roots $\alpha_0,\dots,\alpha_{2n-1}$ and replace the brackets of the odd elements by zero. The quotient $\fa_i/\fc$ has the odd weights $-\alpha_i$, $-\alpha_{i+1}$ and the even weight $-\alpha_i-\alpha_{i+1}$, and the operators $[\fT_i]$ satisfy the quadratic relations with the parameter $-t_1t_2$. To the best of our knowledge, the algebra generated by the operators $[\fT_i]$ and $[X^\lambda]$ of this example has not been considered before. Its Macdonald operators are expressed through the difference operators that appeared recently in the study of the spin Ruijsenaars--Schneider models~\cite{ArutyunovHardiKlabbers-2026}.

\section{From (derived) (co)induction for Lie superalgebras to Hecke functors}\label{sec:CoInduction}
	This section contains the definitions of the induction and the coinduction functors adapted to the case of Cartan-decomposable Lie superalgebras, and of their derived functors. Every such (co)induction splits into an even and an odd part (\S\ref{ssec:InductionCoinduction}). The even (co)induction is well known in geometric representation theory: it is the (co)induction from a parabolic subgroup, and it is described by the cohomology of homogeneous vector bundles on partial flag varieties, as in the Borel--Weil--Bott theorem~\cite{Bot57,Kem76}, \cite[Part~II]{Jan03}. For minimal parabolic subalgebras it gives the Demazure functors~\cite{Jos85,vdK93}, and its analogues for $(\fg,K)$-modules are the Bernstein and the Zuckerman functors~\cite{EW80,Vogan-1981,KV95}; categorical actions of braid groups on derived categories are a central topic of geometric representation theory, see e.g.~\cite{bezrukavnikov2012affine}. One of the main ideas of this paper is to add the odd (co)induction. For balanced embeddings (Definition~\ref{def:BalancedEmbedding}) it compensates the twist by the canonical bundle in the Serre duality between the even induction and coinduction (\S\ref{ssec:EvenInduction}), and this leads to self-adjoint operators on the level of the Grothendieck group. We call the corresponding endofunctors of the derived category \emph{Hecke functors}; they are defined in~\S\ref{ssec:HeckeFunctors}.

    \subsection{Cartan-decomposable Lie superalgebras}\label{sec:LieSuperalgebras}
	
	Throughout the paper $\Bbbk$ denotes an algebraically closed field of characteristic zero. Unless stated otherwise, all vector spaces, algebras and tensor products are taken over $\Bbbk$.
	We do not prove any of the general statements about Lie superalgebras here. The standard references are~\cite{Mus} and~\cite{DictionaryOn}.
    
    \textbf{Notation.} Throughout the paper we mostly deal with embeddings of Lie superalgebras. We always denote by $\fa$ the bigger Lie superalgebra and by $\fc$ the smaller one, so that $\fa$ contains $\fc$:
	\[\fc\subset\fa.\]
	Whenever an intermediate Lie superalgebra appears, we denote it by $\mathfrak{w}$, so that $\fc\subset\mathfrak{w}\subset\fa$. The letter $\fg$ is kept for a single Lie superalgebra considered on its own.

	Let $\fg =\fg_{\overline{0}}\oplus\fg_{\overline{1}}$ be a Lie superalgebra.	
	In particular, $\fg_{\overline 0}$ is an ordinary Lie algebra and $\fg_{\overline 1}$ is a $\fg_{\overline 0}$-module. A module over a Lie superalgebra is always assumed to be $\mathbb{Z}/2\mathbb{Z}$-graded, and the action is assumed to respect this grading. We denote by $\U(\fg)$ the universal enveloping algebra of $\fg$. It is an associative superalgebra, and the Poincar\'e--Birkhoff--Witt theorem holds for it in the form
	\[\U(\fg)\simeq S(\fg_{\overline 0})\otimes \Lambda(\fg_{\overline 1})\]
	as $\mathbb{Z}/2\mathbb{Z}$-graded vector spaces, see~\cite[Chapter~6]{Mus}.
	
	Recall that an ideal $R\subset\mathfrak g$ of a Lie superalgebra is said to be \emph{residually nilpotent} if the intersection of its lower central series is zero.
	
	\begin{definition}\label{def:AKMSLiesuperalbegra}
		We say that a quintuple $(\mathfrak g,\mathfrak g^{\mathrm{red}},R,\mathfrak h,\mathfrak n^+)$ is a \textit{Cartan-decomposable} Lie superalgebra if
		\begin{equation}\label{eq:ReductivePart}
			\fg \simeq \fg^{\mathrm{red}}\ltimes R,
		\end{equation}
		where
		\begin{itemize}
			\item  $R$ is a residually nilpotent ideal, 
			\item $\fg^{\mathrm{red}}$ is a reductive Lie algebra with fixed triangular decomposition $\fg^{\mathrm{red}}=\fn^- \oplus \fh \oplus\mathfrak n^+ $,
			\item $[\fg_{\overline 1},\fg_{\overline 1}]=0$.
		\end{itemize}
	\end{definition}
	The last condition implies that the odd part $\fg_{\overline1}\subset\fg$ of a Cartan-decomposable Lie superalgebra is an ideal.
	Hereinafter we simply refer to this quintuple as $\mathfrak g$. We call $\fg^{\mathrm{red}}$ the \emph{reductive part} of $\fg$ and $R$ the \emph{radical} of $\fg$. We denote by $P$ the lattice of $\fh$-integral weights. We denote by $\Phi_{\overline 0}(\fg)$ the set of even roots of this Lie superalgebra, by $\Phi_{\overline 1}(\fg)$ the set of its odd roots. For $\gamma \in \Phi_{\overline p}(\fg)$ we denote the multiplicity of the root $\gamma$, i.e. the dimension of the vector space of the vectors of $\fg$ of the weight $\gamma$ and parity $\fp$.

	\begin{definition}
		We say that $\fc\hookrightarrow \fa$ is a \textit{parabolic embedding} of Cartan-decomposable Lie superalgebras if
		\begin{itemize}
			\item $\fh_{\fc}=\fh_{\fa}$,
			\item $\fn_{\fa}^+ \subset \fc$,
			\item $\fa_{\overline 0}\subset \fc + \fn_{\fa}^{-}$,
			\item $\dim \fa/\fc< \infty$.
		\end{itemize}
	\end{definition}
	In this paper we will work with the following special case of embeddings, corresponding to the trivial relative Weyl vector.
	
	\begin{definition}\label{def:RelativeWeylVector}
		Let $\fc\hookrightarrow \fa$ be a parabolic embedding of Cartan-decomposable Lie superalgebras and let $\{\gamma_i^{\overline 0}\}$, $\{\gamma_i^{\overline 1}\}$ be the $\fh$-roots such that 
		\[\fa_{\overline p}=\fc_{\overline p}\oplus\bigoplus_i \Bbbk e_{\gamma_i^{\overline p}}.\]
		We define the \textit{relative Weyl vector} as $\rho_{\fa/\fc}:=\rho^{\overline0}_{\fa/\fc}-\rho^{\overline1}_{\fa/\fc}$, where $\rho^{\overline0}_{\fa/\fc}:=\frac12\sum_{i}\gamma_i^{\overline 0}$ and $\rho^{\overline1}_{\fa/\fc}:=\frac12\sum_{i}\gamma_i^{\overline 1}$ are the half-sums of the even and of the odd weights of $\fa/\fc$.
	\end{definition}
	Throughout the paper all the vectors denoted by the letter $\rho$ with various indices contain the factor $\frac12$, like the usual Weyl vector. The sums without this factor, for example the weights of the top exterior powers of $\fa_{\overline0}/\fc_{\overline0}$ and $\fa_{\overline1}/\fc_{\overline1}$, are written as $2\rho^{\overline0}_{\fa/\fc}$ and $2\rho^{\overline1}_{\fa/\fc}$.
	
	\begin{definition}
		Let $\Tau$ be a free abelian group of finite rank, we say that a Cartan-decomposable Lie superalgebra $\mathfrak g$ is \textit{$\Tau$-graded} if
		\label{def:TGradedLieSuperalgebra}
		\begin{enumerate}
			\item 
			$
			\fg=\bigoplus_{\underline{\tau} \in \Tau}\fg^{(\underline{\tau})}
			$
			is a graded Lie superalgebra,
			\item $\fg_{\overline{0}} \subset \fg^{(0)}$, the even part is contained in $\Tau$-degree zero.
		\end{enumerate}
		
		We say that a morphism between $\Tau$-graded Cartan-decomposable Lie superalgebras is \textit{homogeneous} if it preserves the grading.
	\end{definition}

	\subsection{Categories of representations}\label{ssec:CategoriesOfRepresentations}
	Let $\Tau$ be a free abelian group of finite rank and let $\fg$ be a $\Tau$-graded Cartan-decomposable Lie superalgebra (Definition~\ref{def:TGradedLieSuperalgebra}). We denote by $\Ofd(\fg)$ the category of finite-dimensional $\Tau$-graded $\fg$-modules which are integrable with respect to $\fg^{\mathrm{red}}$; its morphisms are the homomorphisms of $\fg$-modules preserving the $\Tau$-grading.

	For $V\in\Ofd(\fg)$ the functor $\ttt\otimes V$ is an exact endofunctor of $\Ofd(\fg)$. In particular, for $\underline\tau\in\Tau$ let $\Bbbk_{\underline\tau}$ be the one-dimensional trivial $\fg$-module concentrated in degree $\underline\tau$. Then the functor $\ttt\otimes\Bbbk_{\underline\tau}$ shifts the $\Tau$-grading by $\underline\tau$; we denote this shift by $M\mapsto M\sh{\underline\tau}$.

	The radical $R$ acts nilpotently on every object of $\Ofd(\fg)$ and therefore annihilates every simple object. Hence
	\[K_0(\Ofd(\fg))\simeq K_0(\Ofd(\fg^{\mathrm{red}})).\]

	Every $M\in\Ofd(\fg)$ decomposes into components with respect to the weights and the $\Tau$-grading:
	\[M=\bigoplus_{\lambda\in P,\ \underline\tau\in\Tau}M^{(\underline\tau)}_{\lambda}.\]
    We denote by $\mathrm{wt}(M) \subset P$ the set of weights $\lambda$ of the module $M$ such that $M_\lambda=\oplus_{\underline{\tau}\in\mathbb T}M_\lambda^{(\underline\tau)} \neq 0$.
    
	The \emph{character} of $M$ is
	\[\ch(M):=\sum_{\lambda\in P,\ \underline\tau\in\Tau}\dim M^{(\underline\tau)}_{\lambda}\,X^{\lambda}t^{\underline\tau}\ \in\ \Bbbk[P][\Tau]\simeq\Bbbk[P\times\Tau],\]
	where $\Bbbk[P\times\Tau]$ is the group algebra of the abelian group $P\times\Tau$. In particular, $\ch(M\sh{\underline\tau})=t^{\underline\tau}\ch(M)$. We extend the character to bounded complexes by
	\[\ch(M^\bullet):=\sum_{i\in\mathbb Z}(-1)^i\ch(M^i)\ \in\ \Bbbk[P][\Tau].\]
	The character is additive on short exact sequences. Hence, by Lemma~\ref{lem:EulerCharacteristic}, it depends only on the Euler characteristic $[M^\bullet]$, it is well defined on $D^b(\Ofd(\fg))$, and $\ch(B^\bullet)=\ch(A^\bullet)+\ch(C^\bullet)$ for every exact triangle $A^\bullet\rightarrow B^\bullet\rightarrow C^\bullet\xrightarrow{+1}$. Thus we have the homomorphism
	\[\ch\colon K_0(\Ofd(\fg))\rightarrow\Bbbk[P][\Tau],\qquad [M]\mapsto\ch(M),\]
	which is injective, since the characters of the simple $\fg^{\mathrm{red}}$-modules are linearly independent. In what follows we identify the classes in the Grothendieck group with their characters.

	\subsection{Restriction, induction and coinduction}\label{ssec:InductionCoinduction}
	Let $\fc\hookrightarrow\fa$ be a homogeneous embedding of $\Tau$-graded Cartan-decomposable Lie superalgebras.
	\begin{definition}\label{def:Restriction}
		The \emph{restriction functor}
		\[\Res^{\fa}_{\fc}\colon\Ofd(\fa)\rightarrow\Ofd(\fc)\]
		sends an $\fa$-module $M$ to the same $\Tau$-graded vector space regarded as a $\fc$-module, and a morphism of $\fa$-modules to the same linear map.
	\end{definition}
	The restriction functor is exact because it does not change the underlying vector spaces.

	\begin{definition}\label{def:NaiveInduction}
		For a $\fc$-module $V$ the \emph{induced} and the \emph{coinduced} modules are
		\[\Ind^{\fa}_{\fc}(V):=\U(\fa)\otimes_{\U(\fc)}V,\qquad \coInd^{\fa}_{\fc}(V):=\Hom_{\U(\fc)}(\U(\fa),V).\]
	\end{definition}
	The functors $\Ind^{\fa}_{\fc}$ and $\coInd^{\fa}_{\fc}$ are the left and the right adjoint of the restriction functor on the categories of all modules. However, they do not preserve finite-dimensional modules, and we use their integrable versions instead. For an $\fa$-module $M$ we denote by $M_{\mathrm{int}}$ the maximal $\fa^{\mathrm{red}}$-integrable quotient of $M$, i.e. the quotient of $M$ by the smallest submodule with an $\fa^{\mathrm{red}}$-integrable quotient, and by $M^{\mathrm{int}}$ the maximal $\fa^{\mathrm{red}}$-integrable submodule of $M$, whenever they exist.

	\begin{definition}\label{def:IntegrableInduction}
		The \emph{integrable induction} and the \emph{integrable coinduction} functors are
		\[\widetilde\Ind^{\fa}_{\fc}(V):=\bigl(\U(\fa)\otimes_{\U(\fc)}V\bigr)_{\mathrm{int}},\qquad \widetilde\coInd^{\fa}_{\fc}(V):=\bigl(\Hom_{\U(\fc)}(\U(\fa),V)\bigr)^{\mathrm{int}}.\]
	\end{definition}
	For $V\in\Ofd(\fc)$ the maximal integrable quotient of $\Ind^{\fa}_{\fc}(V)$ and the maximal integrable submodule of $\coInd^{\fa}_{\fc}(V)$ exist and are finite-dimensional, and with the induced gradings they are objects of $\Ofd(\fa)$. Thus $\widetilde\Ind^{\fa}_{\fc}$ and $\widetilde\coInd^{\fa}_{\fc}$ are functors $\Ofd(\fc)\rightarrow\Ofd(\fa)$. The following proposition is well known; see e.g.~\cite{KKhM} or~\cite[Proposition~26]{AMS}.

	\begin{proposition}\label{prop:Adjoint}
		Let $\fc\hookrightarrow\fa$ be an embedding of Cartan-decomposable Lie superalgebras. Then
		\begin{itemize}
			\item $\widetilde\Ind^{\fa}_{\fc}\colon\Ofd(\fc)\rightarrow\Ofd(\fa)$ is left adjoint to $\Res^{\fa}_{\fc}\colon\Ofd(\fa)\rightarrow\Ofd(\fc)$; in particular, $\widetilde\Ind^{\fa}_{\fc}$ is right exact;
			\item $\widetilde\coInd^{\fa}_{\fc}\colon\Ofd(\fc)\rightarrow\Ofd(\fa)$ is right adjoint to $\Res^{\fa}_{\fc}\colon\Ofd(\fa)\rightarrow\Ofd(\fc)$; in particular, $\widetilde\coInd^{\fa}_{\fc}$ is left exact.
		\end{itemize}
		In other words, we have the adjunctions
		\begin{equation}\label{eq:ResIndAdjunction}
			\begin{tikzcd}[column sep=3em]
				\Ofd(\fc)
				\arrow[rr, shift left=3, "\widetilde\Ind^{\fa}_{\fc}"]
				\arrow[rr, shift right=3, "\widetilde\coInd^{\fa}_{\fc}"', "\perp" near end]
				&&
				\Ofd(\fa)
				\arrow[ll, "\Res^{\fa}_{\fc}" description, "\perp"' near start]
			\end{tikzcd}
		\end{equation}
	\end{proposition}

	The following statements about compositions of (co)inductions are standard and straightforward; we refer for their proofs to our previous papers~\cite{KKhM,AMS}.
	\begin{lemma}\label{lem:trans}
		For a chain of embeddings $\fc\subset\mathfrak{w}\subset\fa$ we have
		\[\Res^{\fa}_{\fc}=\Res^{\mathfrak{w}}_{\fc}\circ\Res^{\fa}_{\mathfrak{w}},\qquad
		\widetilde\Ind^{\fa}_{\fc}\simeq\widetilde\Ind^{\fa}_{\mathfrak{w}}\circ\widetilde\Ind^{\mathfrak{w}}_{\fc},\qquad
		\widetilde\coInd^{\fa}_{\fc}\simeq\widetilde\coInd^{\fa}_{\mathfrak{w}}\circ\widetilde\coInd^{\mathfrak{w}}_{\fc}.\]
	\end{lemma}

	We will frequently use the following lemma.
	\begin{lemma}\label{lem:commutationRestriction}
		The integrable induction and coinduction commute with the tensor product by a module restricted from $\fa$: for every $B\in\Ofd(\fa)$ we have
		\[\widetilde\Ind^{\fa}_{\fc}(\ttt\otimes\Res^{\fa}_{\fc}B)\simeq\widetilde\Ind^{\fa}_{\fc}(\ttt)\otimes B,\qquad
		\widetilde\coInd^{\fa}_{\fc}(\ttt\otimes\Res^{\fa}_{\fc}B)\simeq\widetilde\coInd^{\fa}_{\fc}(\ttt)\otimes B.\]
		The same holds for the derived functors, whenever they are defined.
	\end{lemma}
	\begin{proof}
		For $A\in\Ofd(\fc)$ and $K\in\Ofd(\fa)$ we have natural isomorphisms
		\begin{multline*}
			\Hom_{\Ofd(\fa)}(\widetilde\Ind^{\fa}_{\fc}(A\otimes\Res^{\fa}_{\fc}B),K)\simeq\Hom_{\Ofd(\fc)}(A\otimes\Res^{\fa}_{\fc}B,\Res^{\fa}_{\fc}K)\simeq\Hom_{\Ofd(\fc)}(A,\Res^{\fa}_{\fc}K\otimes(\Res^{\fa}_{\fc}B)^*)\simeq\\
			\simeq\Hom_{\Ofd(\fc)}(A,\Res^{\fa}_{\fc}(K\otimes B^*))\simeq\Hom_{\Ofd(\fa)}(\widetilde\Ind^{\fa}_{\fc}A,K\otimes B^*)\simeq\Hom_{\Ofd(\fa)}(\widetilde\Ind^{\fa}_{\fc}A\otimes B,K).
		\end{multline*}
		Hence both functors are left adjoint to isomorphic functors, and therefore they are isomorphic. The same argument, applied to the adjunction of Proposition~\ref{prop:Adjoint} for the coinduction, gives the second isomorphism, and both isomorphisms extend to the derived functors.
	\end{proof}

	Finally, the (co)induction splits into an odd and an even part. By Definition~\ref{def:AKMSLiesuperalbegra}, the odd part $\fa_{\overline1}$ is an ideal of $\fa$ and $[\fa_{\overline1},\fa_{\overline1}]=0$. Hence the superspace
	\[\mathfrak{w}:=\fc_{\overline0}\oplus\fa_{\overline1}\]
	is a Lie superalgebra, and $\fc\subset\mathfrak{w}\subset\fa$. By Lemma~\ref{lem:trans} we have
	\begin{equation}\label{eq:OddEvenSplitting}
		\widetilde\Ind^{\fa}_{\fc}\simeq\widetilde\Ind^{\fa}_{\mathfrak{w}}\circ\widetilde\Ind^{\mathfrak{w}}_{\fc},\qquad
		\widetilde\coInd^{\fa}_{\fc}\simeq\widetilde\coInd^{\fa}_{\mathfrak{w}}\circ\widetilde\coInd^{\mathfrak{w}}_{\fc}.
	\end{equation}
	The first step, the \emph{odd (co)induction}, is an exact functor. Indeed, $\mathfrak{w}^{\mathrm{red}}=\fc^{\mathrm{red}}$, and $\mathfrak{w}/\fc\simeq\fa_{\overline1}/\fc_{\overline1}$ is odd and finite-dimensional, so that $\Ind^{\mathfrak{w}}_{\fc}(V)\simeq\Lambda(\fa_{\overline1}/\fc_{\overline1})\otimes V$ as vector spaces by the Poincar\'e--Birkhoff--Witt theorem. Hence the induced and the coinduced modules are finite-dimensional and already integrable,
	\[\widetilde\Ind^{\mathfrak{w}}_{\fc}=\Ind^{\mathfrak{w}}_{\fc},\qquad \widetilde\coInd^{\mathfrak{w}}_{\fc}=\coInd^{\mathfrak{w}}_{\fc},\]
	and these functors are exact. The second step, the \emph{even (co)induction} $\widetilde\Ind^{\fa}_{\mathfrak{w}}$, $\widetilde\coInd^{\fa}_{\mathfrak{w}}$, is right (resp. left) exact but in general not exact, since $\fa/\mathfrak{w}\simeq\fa_{\overline0}/\fc_{\overline0}$ is even. To describe its derived functors we have to recall a bit more homological algebra from geometric representation theory; this is done in the next subsection.

	\subsection{Even (co)induction and Serre duality}\label{ssec:EvenInduction}
	In this subsection we describe the even (co)induction $\widetilde\Ind^{\fa}_{\mathfrak{w}}$, $\widetilde\coInd^{\fa}_{\mathfrak{w}}$ and its derived functors. The results are classical: these functors are finite-dimensional analogues of the Bernstein and the Zuckerman functors for $(\fg,K)$-modules~\cite{Vogan-1981,KV95}, and geometrically they are described by the cohomology of homogeneous vector bundles~\cite{Bot57}, \cite[Part~II]{Jan03}.

	\subsubsection{Reduction to a parabolic subalgebra}\label{sssec:ReductionToParabolic}
	First, note that the even part $\mathfrak{w}\hookrightarrow\fa$ is an embedding of the form
	\[\fp\ltimes R\hookrightarrow\fg\ltimes R,\]
	where $\fg:=\fa^{\mathrm{red}}$ is a reductive Lie algebra, $R$ is the radical of $\fa$, and $\fp:=\mathfrak{w}\cap\fg$ is a parabolic subalgebra of $\fg$, since it contains the Borel subalgebra $\fh_{\fa}\oplus\fn^+_{\fa}$ by the definition of an embedding. Here we assume that $R\subset\mathfrak{w}$, i.e. that the even part of $R$ is contained in $\fc$ (the odd part $R_{\overline1}=\fa_{\overline1}$ is contained in $\mathfrak{w}$ by construction), and that $R$ is a locally finite $\fg$-module. Both assumptions hold, for instance, for the Lie superalgebras of supercurrents considered in~\cite{KKhM}.

	The radical does not affect the (co)induction. Indeed, by the Poincar\'e--Birkhoff--Witt theorem, for every $\mathfrak{w}$-module $V$ we have isomorphisms of $\fg$-modules
	\[\U(\fg\ltimes R)\otimes_{\U(\fp\ltimes R)}V\simeq\U(\fg)\otimes_{\U(\fp)}V,\qquad
	\Hom_{\U(\fp\ltimes R)}(\U(\fg\ltimes R),V)\simeq\Hom_{\U(\fp)}(\U(\fg),V),\]
	and, since $R$ is a locally finite $\fg$-module, taking the maximal integrable quotients and submodules is compatible with these isomorphisms. Therefore
	\[\Res^{\fa}_{\fg}\circ\widetilde\Ind^{\fa}_{\mathfrak{w}}\simeq\widetilde\Ind^{\fg}_{\fp}\circ\Res^{\mathfrak{w}}_{\fp},\qquad
	\Res^{\fa}_{\fg}\circ\widetilde\coInd^{\fa}_{\mathfrak{w}}\simeq\widetilde\coInd^{\fg}_{\fp}\circ\Res^{\mathfrak{w}}_{\fp},\]
	and the same holds for the derived functors constructed below. In other words, the radical only contributes an additional action of $R$ and the $\Tau$-grading, which survive all the constructions of this subsection. So it is enough to work out the case of a parabolic subalgebra $\fp$ of a reductive Lie algebra $\fg$, both of which are even, i.e. ordinary Lie algebras. The center of $\fg$ is contained in $\fp$ and acts on the (co)induced modules by the same characters as on $V$, so we may and will assume that $\fg$ is semisimple.

	\subsubsection{Equivariant sheaves on flag varieties}\label{sssec:EquivariantSheaves}
	Let $\mathbf G$ be the connected and simply connected algebraic group with Lie algebra $\fg$, and let $\mathbf B\subset\mathbf P\subset\mathbf G$ be the subgroups with Lie algebras $\fh\oplus\fn^+\subset\fp\subset\fg$. Let $\Phi^+$ be the set of roots of $\fn^+$, $\Delta\subset\Phi^+$ the set of simple roots, $\fp=\fl\oplus\fn_{\fp}$ the Levi decomposition with $\fl\supset\fh$, $\Phi_{\fl}$ the set of roots of $\fl$, and $\Delta_{\fl}:=\Delta\cap\Phi_{\fl}$. We set
	\[X:=\mathbf G/\mathbf P,\qquad d:=\dim X=\dim\fn_{\fp},\qquad 2\rho_{\fp}:=\sum_{\alpha\in\Phi^+\setminus\Phi_{\fl}}\alpha,\]
	so that $2\rho_{\fp}$ is the weight of the line $\wedge^{d}\fn_{\fp}$. Note that $-2\rho_{\fp}$ is the relative Weyl vector of the embedding $\fp\hookrightarrow\fg$ in the sense of Definition~\ref{def:RelativeWeylVector}. For $\mu\in P$ with $\sh{\mu,\alpha^\vee}=0$ for all $\alpha\in\Delta_{\fl}$ we denote by $\Bbbk_{\mu}$ the one-dimensional $\fp$-module of weight $\mu$; for instance, $\Bbbk_{2\rho_{\fp}}\simeq\wedge^d\fn_{\fp}$.

	Finite-dimensional integrable $\fg$-modules and $\fp$-modules are the same as finite-dimensional rational representations of $\mathbf G$ and $\mathbf P$, respectively. For $V\in\Ofd(\fp)$ let $\mathcal L(V):=\mathbf G\times^{\mathbf P}V$ be the associated $\mathbf G$-equivariant vector bundle on $X$, see~\cite{Bot57} and~\cite[\nopp I.5]{Jan03}. The functor $V\mapsto\mathcal L(V)$ is an equivalence between $\Ofd(\fp)$ and the category $\mathrm{Coh}^{\mathbf G}(X)$ of $\mathbf G$-equivariant coherent sheaves on $X$; its inverse takes the fiber at the base point. Similarly, $\Ofd(\fg)\simeq\mathrm{Coh}^{\mathbf G}(\mathrm{pt})$. Let $\pi\colon X\rightarrow\mathrm{pt}$ be the projection to a point. Under these equivalences
	\begin{itemize}
		\item the restriction functor $\Res^{\fg}_{\fp}$ is the pull-back $\pi^*$, since $\pi^*W=X\times W\simeq\mathcal L(\Res^{\fg}_{\fp}W)$;
		\item the integrable coinduction is the push-forward $\pi_*$, i.e. the functor of global sections: by Frobenius reciprocity $\widetilde\coInd^{\fg}_{\fp}(V)\simeq H^0(X,\mathcal L(V))$, and its derived functors are the cohomology groups $\mathbf R^i\widetilde\coInd^{\fg}_{\fp}(V)\simeq H^i(X,\mathcal L(V))$, see~\cite[\nopp I.3, I.5]{Jan03} and Theorem~\ref{thm:EvenInduction} below.
	\end{itemize}
	With our choice of the Borel subalgebra, a line bundle $\mathcal L(\Bbbk_\mu)$ has nonzero global sections if and only if $-\mu$ is dominant. For example, for $\fg=\fsl_2$ and $\fp=\fh\oplus\fn^+$ we have $X=\mathbb P^1$, $d=1$, $2\rho_{\fp}=\alpha$, and $\mathcal L(\Bbbk_{-n\varpi})\simeq\mathcal O(n)$, where $\varpi$ is the fundamental weight.

	The variety $X$ is smooth and projective of dimension $d$, its cotangent bundle is $\Omega^1_X\simeq\mathcal L\bigl((\fg/\fp)^*\bigr)\simeq\mathcal L(\fn_{\fp})$, and therefore its canonical bundle is
	\[\omega_X=\wedge^d\Omega^1_X\simeq\mathcal L(\Bbbk_{2\rho_{\fp}});\]
	for instance, $\omega_{\mathbb P^1}\simeq\mathcal L(\Bbbk_{\alpha})\simeq\mathcal O(-2)$. By Grothendieck--Serre duality~\cite{HarRD}, \cite[\nopp III.7]{Har77}, the push-forward $\mathbf R\pi_*$ has the right adjoint
	\[\pi^!:=\pi^*(-)\otimes\omega_X[d].\]
	Since $\pi^*\simeq\pi^!(-)\otimes\omega_X^{-1}[-d]$, the pull-back $\pi^*$ has the left adjoint $\mathbf R\pi_*(-\otimes\omega_X)[d]$. Altogether, we have the chain of adjoint functors
	\[\mathbf R\pi_*(-\otimes\omega_X)[d]\ \dashv\ \pi^*\ \dashv\ \mathbf R\pi_*\ \dashv\ \pi^!\]
	between the derived categories $D^b(\mathrm{Coh}^{\mathbf G}(X))$ and $D^b(\mathrm{Coh}^{\mathbf G}(\mathrm{pt}))$. Comparing it with the adjunctions~\eqref{eq:ResIndAdjunction}, we get the following two diagrams, in the algebraic and in the geometric language:
	\begin{equation}\label{eq:AlgebraicGeometricAdjunctions}
		\begin{tikzcd}[column sep=2.8em]
			D^b(\Ofd(\fp))
			\arrow[rr, shift left=5, "\Lind^{\fg}_{\fp}"]
			\arrow[rr, shift right=5, "\Rcoind^{\fg}_{\fp}"', "\perp" near end]
			&&
			D^b(\Ofd(\fg))
			\arrow[ll, "\Res^{\fg}_{\fp}" description, "\perp"' near start]
		\end{tikzcd}
		\qquad\qquad
		\begin{tikzcd}[column sep=3.6em]
			D^b(\mathrm{Coh}^{\mathbf G}(X))
			\arrow[rr, shift left=7.5, "{\mathbf R\pi_*(-\otimes\omega_X)[d]}"]
			\arrow[rr, shift right=2.5, "\mathbf R\pi_*" description, "\perp" near end]
			&&
			D^b(\mathrm{Coh}^{\mathbf G}(\mathrm{pt}))
			\arrow[ll, shift right=2.5, "\pi^*" description, "\perp"' near start]
			\arrow[ll, shift left=7.5, "\pi^!", "\perp"' near start]
		\end{tikzcd}
	\end{equation}
	Under the equivalences above, the three arrows of the left diagram correspond to the first three arrows of the right diagram: $\Res^{\fg}_{\fp}=\pi^*$, $\Rcoind^{\fg}_{\fp}=\mathbf R\pi_*$ and $\Lind^{\fg}_{\fp}=\mathbf R\pi_*(-\otimes\omega_X)[d]$, see Theorem~\ref{thm:EvenInduction} below. The last arrow $\pi^!$ explains the first one: Serre duality turns the right adjoint $\pi^!$ of $\mathbf R\pi_*$ into the left adjoint of $\pi^*$, at the cost of the twist by the canonical bundle $\omega_X$ and of the homological shift by $d=\dim X$.

	\subsubsection{Adapted classes and Serre duality}\label{sssec:AdaptedClassesEven}
	Consider the following classes of modules:
	\[\mathfrak A^-:=\bigl\{V\in\Ofd(\fp)\colon H^i(X,\mathcal L(V^*))=0\ \text{for } i>0\bigr\},\qquad
	\mathfrak A^+:=\bigl\{V\in\Ofd(\fp)\colon H^i(X,\mathcal L(V))=0\ \text{for } i>0\bigr\}.\]
	Thus $V\in\mathfrak A^-$ if and only if $V^*\in\mathfrak A^+$, and by Serre duality $V\in\mathfrak A^-$ if and only if $H^i(X,\mathcal L(V)\otimes\omega_X)=0$ for $i<d$. Fix $\nu\in P$ such that $\sh{\nu,\alpha^\vee}=0$ for $\alpha\in\Delta_{\fl}$ and $\sh{\nu,\alpha^\vee}>0$ for $\alpha\in\Delta\setminus\Delta_{\fl}$, e.g. the sum of the fundamental weights corresponding to $\Delta\setminus\Delta_{\fl}$. For $k\geq0$ let $W_k:=\widetilde\Ind^{\fg}_{\fp}(\Bbbk_{k\nu})$ be the irreducible $\fg$-module with highest weight $k\nu$. The unit $\Bbbk_{k\nu}\hookrightarrow\Res^{\fg}_{\fp}W_k$ of the adjunction is the embedding of the highest weight line, and its dual is a surjection $\Res^{\fg}_{\fp}W_k^*\twoheadrightarrow\Bbbk_{-k\nu}$.

	\begin{theorem}\label{thm:EvenInduction}
		Let $\fp$ be a parabolic subalgebra of a semisimple Lie algebra $\fg$, and let $X$, $d$ and $\rho_{\fp}$ be as above.
		\begin{enumerate}
			\item The class $\mathfrak A^-$ is adapted to $\widetilde\Ind^{\fg}_{\fp}$, and the class $\mathfrak A^+$ is adapted to $\widetilde\coInd^{\fg}_{\fp}$. A module $V$ belongs to $\mathfrak A^-$ whenever every composition factor of $V$ has a highest weight $\lambda$ with $\sh{\lambda,\alpha^\vee}\geq-1$ for all $\alpha\in\Delta\setminus\Delta_{\fl}$. For every $V\in\Ofd(\fp)$ and $k\gg0$ the surjection and the injection
			\[V\otimes\Bbbk_{k\nu}\otimes\Res^{\fg}_{\fp}W_k^*\twoheadrightarrow V,\qquad V\hookrightarrow V\otimes\Bbbk_{-k\nu}\otimes\Res^{\fg}_{\fp}W_k\]
			have the source in $\mathfrak A^-$ and the target in $\mathfrak A^+$, respectively.
			\item Every $V\in\Ofd(\fp)$ admits an $\mathfrak A^-$-resolution and an $\mathfrak A^+$-resolution of length at most $d$. In particular, the derived functors
			\[\Lind^{\fg}_{\fp},\ \Rcoind^{\fg}_{\fp}\colon D^b(\Ofd(\fp))\rightarrow D^b(\Ofd(\fg))\]
			are well defined, and they are the left and the right adjoint of the restriction functor, as shown in the left diagram of~\eqref{eq:AlgebraicGeometricAdjunctions}.
			\item For $V\in\Ofd(\fp)$ and $i\in\mathbb Z$ we have
			\[\mathbf R^{i}\widetilde\coInd^{\fg}_{\fp}(V)\simeq H^{i}(X,\mathcal L(V)),\qquad
			\mathbf L^{-i}\widetilde\Ind^{\fg}_{\fp}(V)\simeq\bigl(\mathbf R^{i}\widetilde\coInd^{\fg}_{\fp}(V^*)\bigr)^*\simeq H^{d-i}\bigl(X,\mathcal L(V)\otimes\omega_X\bigr).\]
			In particular, $\mathbf R^{i}\widetilde\coInd^{\fg}_{\fp}(V)$ and $\mathbf L^{-i}\widetilde\Ind^{\fg}_{\fp}(V)$ vanish unless $0\leq i\leq d$.
			\item There are isomorphisms of functors
			\[\Lind^{\fg}_{\fp}(V)\simeq\Rcoind^{\fg}_{\fp}(V\otimes\Bbbk_{2\rho_{\fp}})[d],\qquad
			\Lind^{\fg}_{\fp}(V)\simeq\bigl(\Rcoind^{\fg}_{\fp}(V^*)\bigr)^*.\]
		\end{enumerate}
	\end{theorem}
	\begin{proof}[Sketch of proof]
		First, let us explain~(3) in degree zero. The functor $\widetilde\coInd^{\fg}_{\fp}$ is right adjoint to the restriction, hence it is the induction functor $\operatorname{ind}^{\mathbf G}_{\mathbf P}$ of~\cite[\nopp I.3]{Jan03}, and $\operatorname{ind}^{\mathbf G}_{\mathbf P}V\simeq H^0(X,\mathcal L(V))$ by~\cite[\nopp I.5]{Jan03}. Comparing the two adjunctions of Proposition~\ref{prop:Adjoint} for finite-dimensional modules, we get $\widetilde\Ind^{\fg}_{\fp}(V)\simeq\bigl(\widetilde\coInd^{\fg}_{\fp}(V^*)\bigr)^*$.

		Second, let us prove~(1). The long exact sequences of cohomology show that $\mathfrak A^-$ is closed under kernels of surjections, that $\mathfrak A^+$ is closed under cokernels of injections, and that their objects are acyclic in the sense of Definition~\ref{def:Acyclic}. For a simple $\fp$-module $E$ with highest weight $\lambda$ one has $H^i(X,\mathcal L(E^*))\simeq H^i(\mathbf G/\mathbf B,\mathcal L(\Bbbk_{-\lambda}))$. The assumption on $\lambda$ implies that either $\lambda$ is dominant, or $\sh{\lambda+\rho,\alpha^\vee}=0$ for some simple root $\alpha$, where $\rho$ is the half-sum of the positive roots of $\fg$. In the first case the higher cohomology vanishes by Kempf's theorem~\cite{Kem76}, \cite[\nopp II.4]{Jan03}, and in the second case all cohomology vanishes by Bott's theorem~\cite{Bot57}. This gives the criterion for $\mathfrak A^-$. It applies to the composition factors of $V\otimes\Bbbk_{k\nu}$ for $k\gg0$, and the projection formula $\mathcal L(V^*\otimes\Res^{\fg}_{\fp}W)\simeq\mathcal L(V^*)\otimes\pi^*W$ shows that $V\otimes\Bbbk_{k\nu}\otimes\Res^{\fg}_{\fp}W_k^*\in\mathfrak A^-$. This is the equivariant form of Serre's theorem on global generation~\cite[\nopp II.5.17]{Har77}. The injections are obtained by duality.

		Third, let us prove~(2) and the rest of~(3). Applying~(1) repeatedly, we obtain a resolution of $V$ by objects of $\mathfrak A^-$. By dimension shifting, its $d$-th syzygy $K_d$ satisfies $H^i(X,\mathcal L(K_d^*))\simeq H^{i+d}(X,\mathcal L(V^*))=0$ for $i>0$ by Grothendieck's vanishing theorem~\cite[\nopp III.2.7]{Har77}. Hence $K_d\in\mathfrak A^-$, and the resolution can be truncated at length $d$; the same argument applies to $\mathfrak A^+$. Thus the derived functors are defined and computed by these resolutions. Since the sheaves $\mathcal L(I)$ with $I\in\mathfrak A^+$ are acyclic for the global sections, this gives the first isomorphism in~(3), and the duality $\widetilde\Ind^{\fg}_{\fp}(A)\simeq\bigl(\widetilde\coInd^{\fg}_{\fp}(A^*)\bigr)^*$ for $A\in\mathfrak A^-$ gives the second one. The adjunctions on the derived level follow from the derived Frobenius reciprocity~\cite[\nopp I.4]{Jan03} together with this duality.

		Finally, the last isomorphism in~(3) is Serre duality~\cite[\nopp III.7]{Har77} for the vector bundle $\mathcal L(V^*)=\mathcal L(V)^\vee$. It is $\mathbf G$-equivariant, because the semisimple group $\mathbf G$ acts trivially on the line $H^d(X,\omega_X)$. Since the category $\Ofd(\fg)$ is semisimple, every object of $D^b(\Ofd(\fg))$ is the direct sum of its shifted cohomology, and~(4) follows from~(3). Alternatively, the first isomorphism in~(4) follows from the uniqueness of adjoint functors and the chain of adjunctions above.
	\end{proof}

	\begin{remark}\label{rem:EvenConventions}
		According to Remark~\ref{rem:GradingConventions}, the left derived functor $\Lind^{\fg}_{\fp}$ is computed by negatively graded resolutions (the homological convention used before), so that $\Lind^{\fg}_{\fp}(V)$ is concentrated in degrees $-d,\dots,0$, while the right derived functor $\Rcoind^{\fg}_{\fp}$ is computed by positively graded resolutions (the cohomological convention), so that $\Rcoind^{\fg}_{\fp}(V)$ is concentrated in degrees $0,\dots,d$. Serre duality, Theorem~\ref{thm:EvenInduction}(4), says that the two derived functors differ exactly by the homological shift $[d]=[\dim X]$ and by the twist with the relative canonical bundle $\omega_X\simeq\mathcal L(\Bbbk_{2\rho_{\fp}})$ of $\pi\colon X\rightarrow\mathrm{pt}$:
		\[\mathbf L^{-i}\widetilde\Ind^{\fg}_{\fp}(V)\simeq\mathbf R^{d-i}\widetilde\coInd^{\fg}_{\fp}(V\otimes\Bbbk_{2\rho_{\fp}}),\qquad 0\leq i\leq d.\]
		For example, for $\fg=\fsl_2$ and $\fp=\fh\oplus\fn^+$ we get $\Lind(\Bbbk_{\mu})\simeq\Rcoind(\Bbbk_{\mu+\alpha})[1]$; in particular, $\widetilde\Ind(\Bbbk_{n\varpi})\simeq L(n\varpi)$ and $\mathbf L^{-1}\widetilde\Ind(\Bbbk_{-(n+2)\varpi})\simeq L(n\varpi)$ for $n\geq0$, where $L(n\varpi)$ is the irreducible module with highest weight $n\varpi$; cf. the computations of~\cite{KKhM} for minimal parabolic subalgebras. More generally, for parabolic subalgebras $\fp_2\subset\fp_1$ of $\fg$ the same holds for $\widetilde\Ind^{\fp_1}_{\fp_2}$ and $\widetilde\coInd^{\fp_1}_{\fp_2}$, with $X$ replaced by $\mathbf P_1/\mathbf P_2$ and $\omega_X$ replaced by the relative canonical bundle of $\mathbf G/\mathbf P_2\rightarrow\mathbf G/\mathbf P_1$, which corresponds to the weight $2\rho_{\fp_2}-2\rho_{\fp_1}$. The dimensions and the weights are additive along chains of parabolic subalgebras, in accordance with Lemma~\ref{lem:trans}.
	\end{remark}

	Let us return to an embedding $\fc\hookrightarrow\fa$ and its splitting~\eqref{eq:OddEvenSplitting}, where the even part $\mathfrak{w}\hookrightarrow\fa$ is of the form $\fp\ltimes R\hookrightarrow\fg\ltimes R$ as in~\S\ref{sssec:ReductionToParabolic}. By the reduction, Theorem~\ref{thm:EvenInduction} holds for $\widetilde\Ind^{\fa}_{\mathfrak{w}}$ and $\widetilde\coInd^{\fa}_{\mathfrak{w}}$: we call a $\mathfrak{w}$-module acyclic if its restriction to $\fp$ belongs to $\mathfrak A^-$ (resp. $\mathfrak A^+$), extend $\Bbbk_{k\nu}$ to $\mathfrak{w}$ by the zero action of $R$, and set $W_k:=\widetilde\Ind^{\fa}_{\mathfrak{w}}(\Bbbk_{k\nu})$. Since the odd (co)induction is exact, we obtain the derived functors for the whole embedding.

	\begin{corollary}\label{cor:InductionFactorization}
		The functors $\widetilde\Ind^{\fa}_{\fc}$ and $\widetilde\coInd^{\fa}_{\fc}$ admit adapted classes, every object of $\Ofd(\fc)$ admits adapted resolutions of length at most $d=\dim\fa_{\overline0}/\fc_{\overline0}$, and
		\begin{equation}\label{eq:InductionOddEvenFactorization}
			\Lind^{\fa}_{\fc}\simeq\Lind^{\fa}_{\mathfrak{w}}\circ\Ind^{\mathfrak{w}}_{\fc},\qquad
			\Rcoind^{\fa}_{\fc}\simeq\Rcoind^{\fa}_{\mathfrak{w}}\circ\coInd^{\mathfrak{w}}_{\fc}.
		\end{equation}
	\end{corollary}
	\begin{proof}
		The class of modules $V\in\Ofd(\fc)$ such that $\Ind^{\mathfrak{w}}_{\fc}(V)$ is $\widetilde\Ind^{\fa}_{\mathfrak{w}}$-acyclic is adapted to $\widetilde\Ind^{\fa}_{\fc}$. Indeed, it consists of acyclic modules and is closed under kernels of surjections, since $\Ind^{\mathfrak{w}}_{\fc}$ is exact. It contains the modules $V\otimes\Bbbk_{k\nu}\otimes\Res^{\fa}_{\fc}W_k^*$ for $k\gg0$, since
		\[\Ind^{\mathfrak{w}}_{\fc}\bigl(V\otimes\Bbbk_{k\nu}\otimes\Res^{\fa}_{\fc}W_k^*\bigr)\simeq\Ind^{\mathfrak{w}}_{\fc}(V)\otimes\Bbbk_{k\nu}\otimes\Res^{\fa}_{\mathfrak{w}}W_k^*\]
		by the tensor identity, and these modules cover $V$. The bound on the length of resolutions follows as in Theorem~\ref{thm:EvenInduction}(2), and~\eqref{eq:InductionOddEvenFactorization} holds since the derived functors are computed by these resolutions. The case of the coinduction is dual.
	\end{proof}

	\subsection{Odd (co)induction}\label{ssec:OddInduction}
	Let $\fc\hookrightarrow\fa$ be a homogeneous embedding of $\Tau$-graded Cartan-decomposable Lie superalgebras, and let $\fw=\fc_{\overline0}\oplus\fa_{\overline1}$ be the intermediate Lie superalgebra of~\eqref{eq:OddEvenSplitting}. Choose a basis of $\fa/\fc$ formed by the images of vectors $e_{\gamma^{\overline p}_i}\in\fa_{\overline p}$ that are homogeneous with respect to the $\fh$-weights $\gamma^{\overline p}_i\in P$ and to the $\Tau$-grading. The even vectors $e_{\gamma^{\overline0}_i}$ have $\Tau$-degree $0$, and we denote by $\underline w_i\in\Tau$ the $\Tau$-degree of the odd vector $e_{\gamma^{\overline1}_i}$.
    We set
	\[\rho^{\overline0}_{\fa/\fc}:=\frac12\sum_i\gamma^{\overline0}_i,\qquad \rho^{\overline1}_{\fa/\fc}:=\frac12\sum_i\gamma^{\overline1}_i,\qquad \underline w:=\sum_i\underline w_i\in\Tau,\]
	so that $\rho_{\fa/\fc}=\rho^{\overline0}_{\fa/\fc}-\rho^{\overline1}_{\fa/\fc}$ is the relative Weyl vector of the embedding (Definition~\ref{def:RelativeWeylVector}). The top exterior powers
	\[\Lambda^{\mathrm{top}}(\fa_{\overline1}/\fc_{\overline1}),\qquad \Lambda^{\mathrm{top}}(\fa_{\overline0}/\fc_{\overline0})\]
	are one-dimensional modules over $\fw_{\overline0}=\fc_{\overline0}$, and we extend them to $\fw$ by the trivial action of $\fa_{\overline1}$, which is possible since $[\fa_{\overline1},\fa_{\overline1}]=0$. Their weights are $2\rho^{\overline1}_{\fa/\fc}$ and $2\rho^{\overline0}_{\fa/\fc}$, and their $\Tau$-degrees are $\underline w$ and $0$, respectively.

	\begin{lemma}\label{lem:OddSerreDuality}
		The odd induction and coinduction differ by the twist with $\Lambda^{\mathrm{top}}(\fa_{\overline1}/\fc_{\overline1})$: for $V\in\Ofd(\fc)$ there are natural isomorphisms of $\fw$-modules
		\[\Ind^{\fw}_{\fc}(V)\simeq\coInd^{\fw}_{\fc}\bigl(V\otimes\Lambda^{\mathrm{top}}(\fa_{\overline1}/\fc_{\overline1})\bigr)\simeq\coInd^{\fw}_{\fc}(V)\otimes\Lambda^{\mathrm{top}}(\fa_{\overline1}/\fc_{\overline1}).\]
		In other words, the odd induction and coinduction coincide up to the twist by the weight $2\rho^{\overline1}_{\fa/\fc}$ and the shift $\sh{\underline w}$ of the $\Tau$-grading.
	\end{lemma}
	\begin{proof}
		Let $U\subset\fa_{\overline1}$ be the span of the vectors $e_{\gamma^{\overline1}_i}$. Since $[\fa_{\overline1},\fa_{\overline1}]=0$, these vectors generate an exterior algebra $\Lambda(U)\subset\U(\fw)$, and by the Poincar\'e--Birkhoff--Witt theorem $\U(\fw)\simeq\Lambda(U)\otimes\U(\fc)\simeq\U(\fc)\otimes\Lambda(U)$. Hence $\Ind^{\fw}_{\fc}(V)\simeq\Lambda(U)\otimes V$ and $\coInd^{\fw}_{\fc}(V)\simeq\Lambda(U)^*\otimes V$ as vector spaces. The multiplication $\Lambda(U)\otimes\Lambda(U)\rightarrow\Lambda^{\mathrm{top}}(U)$ is a perfect pairing, and the projection of $\U(\fw)$ onto its top component $\U(\fc)\otimes\Lambda^{\mathrm{top}}(U)$ makes $\U(\fw)$ a Frobenius extension of $\U(\fc)$ twisted by $\Lambda^{\mathrm{top}}(U)\simeq\Lambda^{\mathrm{top}}(\fa_{\overline1}/\fc_{\overline1})$, see~\cite{BF93}. This gives the first isomorphism. For instance, if $\fw/\fc$ is spanned by one vector $e$ of weight $\gamma$ and $\Tau$-degree $\underline w$, and $\Bbbk_\lambda$ is a one-dimensional $\fc$-module of weight $\lambda$ spanned by $v$, then $\Ind^{\fw}_{\fc}(\Bbbk_\lambda)$ has the top $\Bbbk_\lambda$ and the socle spanned by $e\otimes v$, of weight $\lambda+\gamma$ and $\Tau$-degree $\underline w$; the module $\coInd^{\fw}_{\fc}(\Bbbk_{\lambda+\gamma}\sh{\underline w})$ has the same top and socle. The second isomorphism is the tensor identity, since $\Lambda^{\mathrm{top}}(\fa_{\overline1}/\fc_{\overline1})$ is a $\fw$-module.
	\end{proof}

	For an arbitrary embedding $\fc\hookrightarrow\fa$ we consider the one-dimensional $\fc$-module
	\[\Bbbk_{\fc\sto\fa}:=\Lambda^{\mathrm{top}}(\fa_{\overline1}/\fc_{\overline1})\otimes\Lambda^{\mathrm{top}}(\fa_{\overline0}/\fc_{\overline0})^*\]
	of weight $2\rho^{\overline1}_{\fa/\fc}-2\rho^{\overline0}_{\fa/\fc}=-2\rho_{\fa/\fc}$ and $\Tau$-degree $\underline w$.

	\begin{proposition}\label{prop:InductionCoinductionTwist}
		Let $\fc\hookrightarrow\fa$ be an embedding whose even part is as in~\S\ref{sssec:ReductionToParabolic}, and let $d=\dim\fa_{\overline0}/\fc_{\overline0}$. Then the derived induction and coinduction differ by the twist with $\Bbbk_{\fc\sto\fa}$ and by the homological shift by $d$: for $V\in D^b(\Ofd(\fc))$ we have
		\[\Lind^{\fa}_{\fc}(V)\simeq\Rcoind^{\fa}_{\fc}(V\otimes\Bbbk_{\fc\sto\fa})[d].\]
	\end{proposition}
	\begin{proof}
		By Corollary~\ref{cor:InductionFactorization}, $\Lind^{\fa}_{\fc}\simeq\Lind^{\fa}_{\fw}\circ\Ind^{\fw}_{\fc}$ and $\Rcoind^{\fa}_{\fc}\simeq\Rcoind^{\fa}_{\fw}\circ\coInd^{\fw}_{\fc}$. For the even part, Theorem~\ref{thm:EvenInduction}(4) and the reduction of~\S\ref{sssec:ReductionToParabolic} give
		\[\Lind^{\fa}_{\fw}(N)\simeq\Rcoind^{\fa}_{\fw}\bigl(N\otimes\Lambda^{\mathrm{top}}(\fa_{\overline0}/\fc_{\overline0})^*\bigr)[d],\qquad N\in D^b(\Ofd(\fw)),\]
		since $\fa_{\overline0}/\fc_{\overline0}\simeq\fa/\fw\simeq\fg/\fp$ and $\Lambda^{\mathrm{top}}(\fg/\fp)^*\simeq\Lambda^d\fn_{\fp}\simeq\Bbbk_{2\rho_{\fp}}$. Combining this with Lemma~\ref{lem:OddSerreDuality} and the tensor identity for $\coInd^{\fw}_{\fc}$, we get
		\[\Lind^{\fa}_{\fc}(V)\simeq\Rcoind^{\fa}_{\fw}\Bigl(\coInd^{\fw}_{\fc}\bigl(V\otimes\Lambda^{\mathrm{top}}(\fa_{\overline1}/\fc_{\overline1})\bigr)\otimes\Lambda^{\mathrm{top}}(\fa_{\overline0}/\fc_{\overline0})^*\Bigr)[d]\simeq\Rcoind^{\fa}_{\fc}(V\otimes\Bbbk_{\fc\sto\fa})[d].\qedhere\]
	\end{proof}

\subsection{Hecke functors}\label{ssec:HeckeFunctors}
	As before, we start with an embedding $\fc\hookrightarrow\fa$ of Cartan-decomposable Lie superalgebras whose even part is as in~\S\ref{sssec:ReductionToParabolic}, so that the derived functors $\Lind^{\fa}_{\fc}$ and $\Rcoind^{\fa}_{\fc}$ of Corollary~\ref{cor:InductionFactorization} are defined.

	\begin{lemma}\label{lem:ResIndAdjoint}
		\begin{enumerate}\renewcommand{\theenumi}{\alph{enumi}}
			\item The endofunctor $\Res^{\fa}_{\fc}\circ\widetilde\Ind^{\fa}_{\fc}$ of $\Ofd(\fc)$ is left adjoint to the endofunctor $\Res^{\fa}_{\fc}\circ\widetilde\coInd^{\fa}_{\fc}$.
			\item Respectively, the endofunctor $\Res^{\fa}_{\fc}\circ\Lind^{\fa}_{\fc}$ of $D^b(\Ofd(\fc))$ is left adjoint to the endofunctor $\Res^{\fa}_{\fc}\circ\Rcoind^{\fa}_{\fc}$.
		\end{enumerate}
	\end{lemma}
	\begin{proof}
		Compositions of adjoint functors are adjoint. Namely, for $M,N\in\Ofd(\fc)$ Proposition~\ref{prop:Adjoint} gives natural isomorphisms
		\[\Hom_{\Ofd(\fc)}\bigl(\Res^{\fa}_{\fc}\widetilde\Ind^{\fa}_{\fc}M,N\bigr)\simeq\Hom_{\Ofd(\fa)}\bigl(\widetilde\Ind^{\fa}_{\fc}M,\widetilde\coInd^{\fa}_{\fc}N\bigr)\simeq\Hom_{\Ofd(\fc)}\bigl(M,\Res^{\fa}_{\fc}\widetilde\coInd^{\fa}_{\fc}N\bigr),\]
		which proves~(a). The same argument, applied to the derived adjunctions of Corollary~\ref{cor:InductionFactorization}, proves~(b).
	\end{proof}

	Let
	\[\eta\colon\Id\rightarrow\Res^{\fa}_{\fc}\circ\widetilde\Ind^{\fa}_{\fc},\qquad \varepsilon\colon\Res^{\fa}_{\fc}\circ\widetilde\coInd^{\fa}_{\fc}\rightarrow\Id\]
	be the unit of the adjunction $\widetilde\Ind^{\fa}_{\fc}\dashv\Res^{\fa}_{\fc}$ and the counit of the adjunction $\Res^{\fa}_{\fc}\dashv\widetilde\coInd^{\fa}_{\fc}$, respectively; these are natural transformations of endofunctors of $\Ofd(\fc)$.

	\begin{definition}\label{def:KFunctors}
		Let $\fK_{\fc\sto\fa}$ and $\fK^*_{\fc\sto\fa}$ be the additive endofunctors of $\Ofd(\fc)$ given by
		\[\fK_{\fc\sto\fa}(M):=\coker\bigl(M\xrightarrow{\ \eta_M\ }\Res^{\fa}_{\fc}\widetilde\Ind^{\fa}_{\fc}M\bigr),\qquad
		\fK^*_{\fc\sto\fa}(M):=\ker\bigl(\Res^{\fa}_{\fc}\widetilde\coInd^{\fa}_{\fc}M\xrightarrow{\ \varepsilon_M\ }M\bigr).\]
	\end{definition}
	Since the identity functor is exact and $\Res^{\fa}_{\fc}\circ\widetilde\Ind^{\fa}_{\fc}$ is right exact, the snake lemma shows that $\fK_{\fc\sto\fa}$ is right exact; dually, $\fK^*_{\fc\sto\fa}$ is left exact. In order to define their derived functors, we refine the adapted classes $\mathfrak A^{\pm}_{\fc\sto\fa}$ of Corollary~\ref{cor:InductionFactorization}:
	\[\mathfrak A^-_{\eta}:=\bigl\{M\in\mathfrak A^-_{\fc\sto\fa}\colon\eta_M\ \text{is injective}\bigr\},\qquad
	\mathfrak A^+_{\varepsilon}:=\bigl\{M\in\mathfrak A^+_{\fc\sto\fa}\colon\varepsilon_M\ \text{is surjective}\bigr\}.\]

	\begin{lemma}\label{lem:HeckeAdapted}
		The class $\mathfrak A^-_{\eta}$ is adapted both to $\widetilde\Ind^{\fa}_{\fc}$ and to $\fK_{\fc\sto\fa}$, and the class $\mathfrak A^+_{\varepsilon}$ is adapted both to $\widetilde\coInd^{\fa}_{\fc}$ and to $\fK^*_{\fc\sto\fa}$. Every object of $\Ofd(\fc)$ admits resolutions of length at most $d=\dim\fa_{\overline0}/\fc_{\overline0}$ by objects of these classes.
	\end{lemma}
	\begin{proof}
		First, $\mathfrak A^-_{\eta}$ is closed under kernels of surjections: so is $\mathfrak A^-_{\fc\sto\fa}$, and if $\eta_M$ is injective, then so is $\eta_{M'}$ for every submodule $M'\subset M$ by the naturality of $\eta$. Let $0\rightarrow A\rightarrow B\rightarrow C\rightarrow0$ be a short exact sequence with $C\in\mathfrak A^-_{\eta}$. Then the sequence $0\rightarrow\Res^{\fa}_{\fc}\widetilde\Ind^{\fa}_{\fc}A\rightarrow\Res^{\fa}_{\fc}\widetilde\Ind^{\fa}_{\fc}B\rightarrow\Res^{\fa}_{\fc}\widetilde\Ind^{\fa}_{\fc}C\rightarrow0$ is exact and $\eta_C$ is injective, so the snake lemma shows that the sequence $0\rightarrow \fK_{\fc\sto\fa}(A)\rightarrow \fK_{\fc\sto\fa}(B)\rightarrow \fK_{\fc\sto\fa}(C)\rightarrow0$ is exact. Thus the objects of $\mathfrak A^-_{\eta}$ are $\fK_{\fc\sto\fa}$-acyclic.

		Second, there are enough objects in $\mathfrak A^-_{\eta}$: the covers $V\otimes\Bbbk_{k\nu}\otimes\Res^{\fa}_{\fc}W_k^*\twoheadrightarrow V$ of Corollary~\ref{cor:InductionFactorization} have injective units for $k\gg0$. Indeed, the unit of $\widetilde\Ind^{\fa}_{\fc}=\widetilde\Ind^{\fa}_{\fw}\circ\Ind^{\fw}_{\fc}$ is the composition of the unit $V\hookrightarrow\Res^{\fw}_{\fc}\Ind^{\fw}_{\fc}V$ of the odd part, which is injective by the Poincar\'e--Birkhoff--Witt theorem, and of the unit of the even part. By the tensor identity, it remains to check that the unit of the even part is injective on $N\otimes\Bbbk_{k\nu}$ for a given $N$ and $k\gg0$. By the reduction to $\fp\subset\fg$, the unit $\eta_N$ is dual to the evaluation map $\Res^{\fg}_{\fp}H^0(X,\mathcal L(N^*))\rightarrow N^*$ at the base point, which is surjective if and only if the vector bundle $\mathcal L(N^*)$ is generated by its global sections. Since the line bundle $\mathcal L(\Bbbk_{-\nu})$ is ample, this holds for $\mathcal L(N^*\otimes\Bbbk_{-k\nu})$ with $k\gg0$ by Serre's theorem~\cite[\nopp II.5.17]{Har77}.

		Finally, the $d$-th syzygy of a resolution by such covers belongs to $\mathfrak A^-_{\fc\sto\fa}$, as in the proof of Theorem~\ref{thm:EvenInduction}(2), and its unit is injective, since it is a submodule of a module with an injective unit. Hence the resolution can be truncated at length $d$. The statements about $\mathfrak A^+_{\varepsilon}$ follow by duality, since $\eta_M$ is dual to $\varepsilon_{M^*}$.
	\end{proof}

	By Lemma~\ref{lem:HeckeAdapted}, the functors $\fK_{\fc\sto\fa}$ and $\fK^*_{\fc\sto\fa}$ have derived functors on the bounded derived category.
	\begin{definition}\label{def:HeckeFunctors}
		The \emph{Hecke functor} $\fT_{\fc\sto\fa}$ and the \emph{coHecke functor} $\fT^*_{\fc\sto\fa}$ are the endofunctors of $D^b(\Ofd(\fc))$
		\[\fT_{\fc\sto\fa}:=\mathbf L\fK_{\fc\sto\fa},\qquad \fT^*_{\fc\sto\fa}:=\mathbf R\fK^*_{\fc\sto\fa}.\]
	\end{definition}
	By Proposition~\ref{prop:HeckeTriangles}(1) below and Lemma~\ref{lem:DerivedAdditive}, these functors act on the Grothendieck group $K_0(\Ofd(\fc))$ by
	\[[\fT_{\fc\sto\fa}]=[\Res^{\fa}_{\fc}]\,[\Lind^{\fa}_{\fc}]-1,\qquad [\fT^*_{\fc\sto\fa}]=[\Res^{\fa}_{\fc}]\,[\Rcoind^{\fa}_{\fc}]-1.\]
	For the Lie superalgebras of supercurrents over a Borel subalgebra and a minimal parabolic subalgebra, $\fT_{\fc\sto\fa}$ and $\fT^*_{\fc\sto\fa}$ are the Demazure twist and cotwist of~\cite{KKhM}, which categorify the generators of the affine Hecke algebra; this explains the name.

	\begin{proposition}\label{prop:HeckeTriangles}
		\begin{enumerate}
			\item There is a pair of exact triangles of endofunctors of $D^b(\Ofd(\fc))$:
			\[\Id\xrightarrow{\ \eta\ }\Res^{\fa}_{\fc}\circ\Lind^{\fa}_{\fc}\rightarrow \fT_{\fc\sto\fa}\xrightarrow{+1},\qquad
			\fT^*_{\fc\sto\fa}\rightarrow\Res^{\fa}_{\fc}\circ\Rcoind^{\fa}_{\fc}\xrightarrow{\ \varepsilon\ }\Id\xrightarrow{+1},\]
			where $\eta$ and $\varepsilon$ denote the unit and the counit of the derived adjunctions.
			\item The Hecke functor is left adjoint to the coHecke functor: for all $M^\bullet,N^\bullet\in D^b(\Ofd(\fc))$
			\[\mathbf R\Hom_{\Ofd(\fc)}\bigl(\fT_{\fc\sto\fa}M^\bullet,N^\bullet\bigr)\simeq\mathbf R\Hom_{\Ofd(\fc)}\bigl(M^\bullet,\fT^*_{\fc\sto\fa}N^\bullet\bigr);\]
			in particular, $\Ext^i_{\Ofd(\fc)}(\fT_{\fc\sto\fa}M^\bullet,N^\bullet)\simeq\Ext^i_{\Ofd(\fc)}(M^\bullet,\fT^*_{\fc\sto\fa}N^\bullet)$ for all $i\in\mathbb Z$.
		\end{enumerate}
	\end{proposition}
	\begin{proof}
		We omit the indices $\fa$ and $\fc$. First, let $P^\bullet$ be a bounded complex of objects of $\mathfrak A^-_{\eta}$ quasi-isomorphic to $M^\bullet$. Then $\Res\Lind(M^\bullet)$ is represented by the complex $\Res\widetilde\Ind(P^\bullet)$, the unit $\eta_{P^\bullet}$ is injective in each degree, and $\fT(M^\bullet)$ is represented by its cokernel $\fK(P^\bullet)$. The cokernel of a termwise injective morphism of complexes is quasi-isomorphic to its cone, which gives the first triangle. The second triangle is obtained dually from resolutions by objects of $\mathfrak A^+_{\varepsilon}$.

		Second, under the adjunction of Lemma~\ref{lem:ResIndAdjoint}(b) the unit $\eta$ corresponds to the counit $\varepsilon$: if a morphism $f\colon\Res\Lind M^\bullet\rightarrow N^\bullet$ corresponds to $f^\flat\colon M^\bullet\rightarrow\Res\Rcoind N^\bullet$, then $f\circ\eta_{M^\bullet}=\varepsilon_{N^\bullet}\circ f^\flat$ by the triangle identities. Applying $\mathbf R\Hom(-,N^\bullet)$ to the first triangle and $\mathbf R\Hom(M^\bullet,-)$ to the second one, we obtain the exact triangles
		\[\mathbf R\Hom(\fT M^\bullet,N^\bullet)\rightarrow\mathbf R\Hom(\Res\Lind M^\bullet,N^\bullet)\xrightarrow{\ \eta^*\ }\mathbf R\Hom(M^\bullet,N^\bullet)\xrightarrow{+1},\]
		\[\mathbf R\Hom(M^\bullet,\fT^*N^\bullet)\rightarrow\mathbf R\Hom(M^\bullet,\Res\Rcoind N^\bullet)\xrightarrow{\ \varepsilon_*\ }\mathbf R\Hom(M^\bullet,N^\bullet)\xrightarrow{+1}.\]
		The adjunction identifies their second terms compatibly with $\eta^*$ and $\varepsilon_*$. Since both triangles come from short exact sequences of complexes, this identification extends to their first terms, which gives~(2).
	\end{proof}


\subsection{Commutation of Hecke functors with one-dimensional tensor twists}\label{ssec:OneDimensionalTwists}
By Proposition~\ref{prop:HeckeTriangles}(1), the Hecke functor $\fT_{\fc\sto\fa}$ is the cone of the unit $\Id\rightarrow\fZ_{\fc\sto\fa}$, where
\[\fZ_{\fc\sto\fa}:=\Res^{\fa}_{\fc}\circ\Lind^{\fa}_{\fc}\colon D^b(\Ofd(\fc))\rightarrow D^b(\Ofd(\fc))\]
is the Zuckerman functor. In this subsection we study to what extent $\fZ_{\fc\sto\fa}$ commutes with the twists by one-dimensional modules.
We keep the assumptions of~\S\ref{ssec:HeckeFunctors} and suppose, in addition, that $\dim\fa_{\overline0}/\fc_{\overline0}=1$. Let $-\alpha$ be the weight of $\fa_{\overline0}/\fc_{\overline0}$, and let $\fw=\fc_{\overline0}\oplus\fa_{\overline1}$ be the intermediate Lie superalgebra of~\eqref{eq:OddEvenSplitting}. Thus
\[\fa=\fw\oplus\Bbbk e_{-\alpha},\]
where $e_{-\alpha}$ is an even root vector. In the notation of~\S\ref{ssec:EvenInduction} this means that the parabolic subalgebra $\fp\subset\fg$ has codimension one. Hence $\alpha$ is a simple root of $\fg$ orthogonal to all the other simple roots, and the flag variety $\mathbf G/\mathbf P$ is the projective line $\mathbb P^1$.

Let $P_{\fc}\subset P$ be the sublattice of the weights $\lambda$ such that $\sh{\lambda,\beta^\vee}=0$ for all the roots $\beta$ of $\fc^{\mathrm{red}}$; in particular, $\alpha\in P_{\fc}$. For $\lambda\in P_{\fc}$ let $\Bbbk_\lambda$ be the one-dimensional $\fc$-module of weight $\lambda$ and $\Tau$-degree $0$, and let
\[X^\lambda:=\Bbbk_\lambda\otimes-\colon D^b(\Ofd(\fc))\rightarrow D^b(\Ofd(\fc))\]
be the corresponding twist, which is an autoequivalence with the inverse $X^{-\lambda}$. The module $\Bbbk_\lambda$ extends to $\fw$ by the trivial action of $\fa_{\overline1}$, and we denote the twist of $D^b(\Ofd(\fw))$ by this extension also by $X^\lambda$.

As in Proposition~\ref{prop:HeckeTriangles}(1), by an \emph{exact triangle of endofunctors} we mean a sequence of natural transformations $F_1\rightarrow F_2\rightarrow F_3\rightarrow F_1[1]$ whose value on every object is an exact triangle.

\begin{proposition}\label{prop:OneDimensionalTwists}
	Let $\dim\fa_{\overline0}/\fc_{\overline0}=1$, let $-\alpha$ be the weight of $\fa_{\overline0}/\fc_{\overline0}$, and let $\lambda\in P_{\fc}$.
	\begin{enumerate}
		\item If $\sh{\lambda,\alpha^\vee}=0$, then there is an isomorphism of endofunctors of $D^b(\Ofd(\fc))$:
		\[\fZ_{\fc\sto\fa}\circ X^\lambda\simeq X^\lambda\circ\fZ_{\fc\sto\fa}.\]
		\item If $\sh{\lambda,\alpha^\vee}=1$, then there is an exact triangle of endofunctors of $D^b(\Ofd(\fc))$:
		\[X^\lambda\circ\Res^{\fw}_{\fc}\circ\Ind^{\fw}_{\fc}\rightarrow\fZ_{\fc\sto\fa}\circ X^\lambda\rightarrow X^{\lambda-\alpha}\circ\fZ_{\fc\sto\fa}\xrightarrow{+1},\]
		where the first arrow is induced by the unit of the adjunction $\Lind^{\fa}_{\fw}\dashv\Res^{\fa}_{\fw}$.
	\end{enumerate}
\end{proposition}
For example, let $\fa=\fsl_2$, let $\fc=\fw$ be its Borel subalgebra, and let $\sh{\mu,\alpha^\vee}\geq0$. Then $\fZ_{\fc\sto\fa}(\Bbbk_\mu)$ is the simple $\fsl_2$-module $L(\mu)$ with highest weight $\mu$, and the triangle in~(2), applied to $\Bbbk_\mu$, is the short exact sequence of $\fc$-modules
\[0\rightarrow\Bbbk_{\lambda+\mu}\rightarrow L(\lambda+\mu)\rightarrow\Bbbk_{\lambda-\alpha}\otimes L(\mu)\rightarrow0.\]
In other words, the quotient of $L(\lambda+\mu)$ by its highest weight line is a twist of $L(\mu)$.
\begin{proof}
	First, let us reduce both statements to the even step $\fw\subset\fa$. By Corollary~\ref{cor:InductionFactorization},
	\[\fZ_{\fc\sto\fa}\simeq\Res^{\fw}_{\fc}\circ\fZ_{\fw\sto\fa}\circ\Ind^{\fw}_{\fc},\qquad\text{where}\quad\fZ_{\fw\sto\fa}=\Res^{\fa}_{\fw}\circ\Lind^{\fa}_{\fw}.\]
	The functors $\Res^{\fw}_{\fc}$ and $\Ind^{\fw}_{\fc}$ are exact. By Lemma~\ref{lem:commutationRestriction}, they commute with the twists $X^\lambda$, since the $\fc$-module $\Bbbk_\lambda$ is the restriction of a $\fw$-module. Hence it suffices to construct an isomorphism $\fZ_{\fw\sto\fa}\circ X^\lambda\simeq X^\lambda\circ\fZ_{\fw\sto\fa}$ in case~(1) and an exact triangle
	\[X^\lambda\xrightarrow{\ \eta\ }\fZ_{\fw\sto\fa}\circ X^\lambda\rightarrow X^{\lambda-\alpha}\circ\fZ_{\fw\sto\fa}\xrightarrow{+1}\]
	of endofunctors of $D^b(\Ofd(\fw))$ in case~(2), where $\eta$ is the unit of the adjunction. Composing them with $\Ind^{\fw}_{\fc}$ on the right and with $\Res^{\fw}_{\fc}$ on the left, we get the proposition. In case~(1) the weight $\lambda$ is orthogonal to all the roots of $\fa^{\mathrm{red}}$, so $\Bbbk_\lambda$ is the restriction of a one-dimensional $\fa$-module, and the isomorphism is again given by Lemma~\ref{lem:commutationRestriction}.

	Second, let $\sh{\lambda,\alpha^\vee}=1$. Then the simple $\fa$-module $L(\lambda)$ with highest weight $\lambda$ is two-dimensional. As a $\fw$-module it has the submodule $\Bbbk_\lambda$, spanned by the highest weight vector, and the quotient $\Bbbk_{\lambda-\alpha}$. Let $F:=\Res^{\fa}_{\fw}\circ\widetilde\Ind^{\fa}_{\fw}$, so that $\fZ_{\fw\sto\fa}=\mathbf LF$. We consider the sequence of endofunctors of the abelian category $\Ofd(\fw)$
	\[0\rightarrow X^\lambda\xrightarrow{\ \eta\ }F\circ X^\lambda\xrightarrow{\ \psi\ }X^{\lambda-\alpha}\circ F\rightarrow0,\]
	where $X^\lambda$ is again the tensor product with $\Bbbk_\lambda$, $\eta$ is the unit of the adjunction, and $\psi$ is the composition
	\[F(\Bbbk_\lambda\otimes-)\rightarrow F(L(\lambda)\otimes-)\simeq L(\lambda)\otimes F(-)\rightarrow\Bbbk_{\lambda-\alpha}\otimes F(-)\]
	of the tensor identity and of the natural transformations induced by $\Bbbk_\lambda\hookrightarrow L(\lambda)$ and $L(\lambda)\twoheadrightarrow\Bbbk_{\lambda-\alpha}$.

	Third, let us show that $X^\lambda$ preserves the class of $\widetilde\Ind^{\fa}_{\fw}$-acyclic modules, and that this sequence is exact on this class. By~\S\ref{sssec:ReductionToParabolic}, it is enough to check this for the embedding $\fp\hookrightarrow\fg$. Let $N$ be a $\fp$-module, let $\mathcal E:=\mathcal L(N^*)$ be the corresponding vector bundle on $\mathbb P^1$, and let $x_0\in\mathbb P^1$ be the base point. Since $\sh{\lambda,\alpha^\vee}=1$, we have $\mathcal L(\Bbbk_{-\lambda})\simeq\mathcal O(1)$ and $\mathcal L\bigl((\Bbbk_\lambda\otimes N)^*\bigr)\simeq\mathcal E(1)$. By Theorem~\ref{thm:EvenInduction}(3), the modules $L(\lambda)$, $F(N)$ and $F(\Bbbk_\lambda\otimes N)$ are dual to the spaces of global sections of $\mathcal O(1)$, $\mathcal E$ and $\mathcal E(1)$, respectively. Under this duality $\eta$ corresponds to the evaluation of the sections of $\mathcal E(1)$ at $x_0$, as in the proof of Lemma~\ref{lem:HeckeAdapted}, and $\psi$ corresponds to the multiplication by the section $s$ of $\mathcal O(1)$ that spans the line $\Bbbk_{\alpha-\lambda}\subset L(\lambda)^*$. This line is the kernel of the evaluation at $x_0$, so $s$ has a simple zero at $x_0$ and no other zeros. Thus we have the exact sequence of $\mathbf P$-equivariant sheaves
	\[0\rightarrow\Bbbk_{\alpha-\lambda}\otimes\mathcal E\xrightarrow{\ s\ }\mathcal E(1)\rightarrow\mathcal E(1)|_{x_0}\rightarrow0.\]
	If $N$ is acyclic, i.e. if $H^1(\mathbb P^1,\mathcal E)=0$, then the long exact sequence of cohomology shows that $H^1(\mathbb P^1,\mathcal E(1))=0$, so that $\Bbbk_\lambda\otimes N$ is acyclic, and that the corresponding sequence of global sections is exact. The latter is dual to the value of our sequence of functors on $N$.

	Finally, every object of $D^b(\Ofd(\fw))$ is represented by a bounded complex $N^\bullet$ of $\widetilde\Ind^{\fa}_{\fw}$-acyclic modules, and $\fZ_{\fw\sto\fa}$ is computed by applying $F$ to such complexes. Since the modules $\Bbbk_\lambda\otimes N^i$ are acyclic as well, we obtain the short exact sequence of complexes
	\[0\rightarrow X^\lambda(N^\bullet)\xrightarrow{\ \eta\ }F\bigl(X^\lambda(N^\bullet)\bigr)\xrightarrow{\ \psi\ }X^{\lambda-\alpha}\bigl(F(N^\bullet)\bigr)\rightarrow0.\]
	This sequence is natural in $N^\bullet$. Hence $\eta$, $\psi$ and the connecting morphism are natural transformations of endofunctors of $D^b(\Ofd(\fw))$, and they form the required exact triangle.
\end{proof}

On the level of the Grothendieck group the functor $\Res^{\fw}_{\fc}\circ\Ind^{\fw}_{\fc}$ is the multiplication by the character of $\Lambda(\fa_{\overline1}/\fc_{\overline1})$. Hence, for $\sh{\lambda,\alpha^\vee}=1$, the exact triangle of Proposition~\ref{prop:OneDimensionalTwists}(2) gives the relation
\[[\fZ_{\fc\sto\fa}]\,[X^\lambda]-[X^{\lambda-\alpha}]\,[\fZ_{\fc\sto\fa}]=\ch\Lambda(\fa_{\overline1}/\fc_{\overline1})\cdot[X^\lambda]\]
of operators on $K_0(\Ofd(\fc))$. Since $[\fZ_{\fc\sto\fa}]=[\fT_{\fc\sto\fa}]+1$ and $\lambda-\alpha=s_\alpha(\lambda)$, this is the relation of Theorem~\ref{thm:HeckeRelations}(4) between the Hecke operators $[\fT_{\fc\sto\fa}]$ and the operators $[X^\lambda]$. The weights $\lambda$ with $\sh{\lambda,\alpha^\vee}\in\{0,1\}$ generate the lattice $P_{\fc}$, so the relation for an arbitrary $\lambda\in P_{\fc}$ follows from the two cases of the proposition.

\section{Balanced (co)induction functors}
\label{sec:Balanced}
In this section we study the following class of embeddings of Cartan-decomposable Lie superalgebras. Throughout the section, all embeddings $\fc\hookrightarrow\fa$ are homogeneous, their even parts are as in~\S\ref{sssec:ReductionToParabolic}, and we keep the notation of~\S\ref{ssec:OddInduction}. We denote by $\rho_{\bar{0}}$ the Weyl vector of the reductive part $\fa^{\mathrm{red}}$, that is, the half-sum of its positive roots (it depends only on $\fa$, unlike the half-sum $\rho^{\overline0}_{\fa/\fc}$ of the even weights of $\fa/\fc$), by $W$ the Weyl group of $\fa^{\mathrm{red}}$, and by $|\cdot|$ the norm associated with a $W$-invariant scalar product on the real span of the weights.

\begin{definition}\label{def:BalancedEmbedding}
	A parabolic embedding $\fc\hookrightarrow\fa$ of Cartan-decomposable Lie superalgebras is called \emph{balanced} if
	\begin{itemize}
		\item the sum of the odd weights of $\fa/\fc$ compensates the sum of its even weights,
		\[\rho^{\overline1}_{\fa/\fc}=\rho^{\overline0}_{\fa/\fc},\]
		i.e., the relative Weyl vector $\rho_{\fa/\fc}$ vanishes;

		\item every weight of the exterior algebra of the odd complement, shifted by the even Weyl vector, either is singular, i.e. fixed by a reflection in $W$, or lies in the convex hull of the orbit of the even Weyl vector:
		\[\lambda+\rho_{\bar{0}}\ \text{is singular}\quad\text{or}\quad\lambda+\rho_{\bar{0}}\in\operatorname{conv}(W\rho_{\bar{0}})\qquad\text{for all}\quad \lambda\in\mathrm{wt}\bigl(\Lambda(\fa_{\overline1}/\fc_{\overline1})\bigr).\]
	\end{itemize}
	Note that no condition is imposed on the $\Tau$-degree $\underline w$: for a balanced embedding the odd weights compensate the even ones only up to the $\Tau$-grading.
\end{definition}
The second condition means that every weight $\lambda+\rho_{\bar{0}}$ either is singular or belongs to the orbit $W\rho_{\bar{0}}$ itself. Indeed, the ball of radius $|\rho_{\bar{0}}|$ is convex and $W$-invariant, so $|\nu|\leq|\rho_{\bar{0}}|$ for all $\nu\in\operatorname{conv}(W\rho_{\bar{0}})$. On the other hand, if $\lambda+\rho_{\bar{0}}$ is regular, then $u(\lambda+\rho_{\bar{0}})=\mu+\rho_{\bar{0}}$ for some $u\in W$ and some dominant weight $\mu$, and $|\mu+\rho_{\bar{0}}|>|\rho_{\bar{0}}|$ unless $\mu=0$. In other words, all the weights $\lambda$ of $\Lambda(\fa_{\overline1}/\fc_{\overline1})$ with regular $\lambda+\rho_{\bar{0}}$ lie in the orbit $W\cdot0=W\rho_{\bar{0}}-\rho_{\bar{0}}$ of zero with respect to the dot action of $W$. By the Borel--Weil--Bott theorem, the singular weights do not contribute to $\Lind^{\fa}_{\fc}(\Bbbk)$, see Theorem~\ref{thm:InductionOfTrivial} below.

We say that an embedding satisfies the \emph{convex hull condition} if all the weights $\lambda+\rho_{\bar{0}}$, including the singular ones, lie in the convex hull:
\begin{equation}\label{eq:ConvexHullCondition}
	\lambda+\rho_{\bar{0}}\in\operatorname{conv}(W\rho_{\bar{0}})\qquad\text{for all}\quad \lambda\in\mathrm{wt}\bigl(\Lambda(\fa_{\overline1}/\fc_{\overline1})\bigr).
\end{equation}
This stronger condition is equivalent to the upper-triangularity of the induction with respect to the dominance order of $\fa^{\mathrm{red}}$, see Theorem~\ref{thm:UpperTriangular}.

\begin{proposition}\label{prop:BalancedSerreDuality}
	Let $\fc\hookrightarrow\fa$ be a balanced embedding, and let $d=\dim\fa_{\overline0}/\fc_{\overline0}$. Then the derived induction and coinduction differ only by the homological shift and the shift of the $\Tau$-grading:
	\[\Lind^{\fa}_{\fc}\simeq\Rcoind^{\fa}_{\fc}\circ\sh{\underline w}[d].\]
\end{proposition}
\begin{proof}
	Only the first condition of Definition~\ref{def:BalancedEmbedding} is needed here, namely that the relative Weyl vector $\rho_{\fa/\fc}$ vanishes. By Proposition~\ref{prop:InductionCoinductionTwist}, $\Lind^{\fa}_{\fc}(V)\simeq\Rcoind^{\fa}_{\fc}(V\otimes\Bbbk_{\fc\sto\fa})[d]$, where the one-dimensional module $\Bbbk_{\fc\sto\fa}$ has weight $-2\rho_{\fa/\fc}=0$ and $\Tau$-degree $\underline w$. Thus $\Bbbk_{\fc\sto\fa}$ and $\Bbbk\sh{\underline w}$ are simple modules with the same character, and since the character map is injective on $K_0(\Ofd(\fc))$ (\S\ref{ssec:CategoriesOfRepresentations}), they are isomorphic. In other words, the even and the odd weight shifts cancel each other.
\end{proof}

\subsection{Derived induction of the trivial module}\label{ssec:InductionOfTrivial}
Let $e_1,\dots,e_m\in\fa_{\overline1}$ be the odd vectors $e_{\gamma^{\overline1}_i}$ of~\S\ref{ssec:OddInduction}, so that their images form a basis of $\fa_{\overline1}/\fc_{\overline1}$. For a subset $I\subset\{1,\dots,m\}$ we set
\[\lambda_I:=\sum_{i\in I}\gamma^{\overline1}_i,\qquad \underline w_I:=\sum_{i\in I}\underline w_i;\]
these are the weight and the $\Tau$-degree of the vector $\bigwedge_{i\in I}e_i$ of $\Lambda(\fa_{\overline1}/\fc_{\overline1})$. Thus $\{\lambda_I\}_{I\subset\{1,\dots,m\}}$ is the multiset of weights of $\Lambda(\fa_{\overline1}/\fc_{\overline1})$, and $\{\lambda_I\}_{|I|=k}$ is the multiset of weights of $\Lambda^k(\fa_{\overline1}/\fc_{\overline1})$.
\begin{definition}
Let $\mathcal{S}_{\fc\sto\fa}$ be the set of subsets $I$ such that $\lambda_I+\rho_{\bar{0}}\in W\rho_{\bar{0}}$. \\ 
For $I\in\mathcal{S}_{\fc\sto\fa}$ let $u_I\in W$ be the unique element with $u_I(\lambda_I+\rho_{\bar{0}})=\rho_{\bar{0}}$.
\end{definition}
For a balanced embedding, $I\in{\mathcal{S}_{\fc\sto\fa}}$ if and only if $\lambda_I+\rho_{\bar{0}}$ is regular and $|\lambda_I+\rho_{\bar{0}}|=|\rho_{\bar{0}}|$.

\begin{theorem}\label{thm:InductionOfTrivial}
	Let $\fc\hookrightarrow\fa$ be a balanced embedding, and let $d=\dim\fa_{\overline0}/\fc_{\overline0}$.
	\begin{enumerate}
		\item As a complex of $\fa^{\mathrm{red}}$-modules, $\Lind^{\fa}_{\fc}(\Bbbk)$ is a direct sum of shifted trivial modules $\Bbbk\sh{\underline\tau}[n]$, and its class in the Grothendieck group is
		\[[\Lind^{\fa}_{\fc}(\Bbbk)]=\sum_{I\in{\mathcal{S}_{\fc\sto\fa}}}(-1)^{\ell(u_I)}\,t^{\underline w_I}.\]
		\item The empty set and the full set $\{1,\dots,m\}$ belong to ${\mathcal{S}_{\fc\sto\fa}}$, and they contribute the summands $\Bbbk$ and $\Bbbk\sh{\underline w}[d]$: we have $u_\emptyset=1$ and $\ell(u_{\{1,\dots,m\}})=d$.
		\item If $\ell(u_I)=\ell(u_J)$ for all $I,J\in{\mathcal{S}_{\fc\sto\fa}}$ with $|I|=|J|$ and $\underline w_I=\underline w_J$, then, as complexes of $\fa^{\mathrm{red}}$-modules,
		\[\Lind^{\fa}_{\fc}(\Bbbk)\simeq\bigoplus_{I\in{\mathcal{S}_{\fc\sto\fa}}}\Bbbk\sh{\underline w_I}[\ell(u_I)].\]
	\end{enumerate}
\end{theorem}
\begin{proof}
	Let $\fg:=\fa^{\mathrm{red}}$ and $\fp:=\fw\cap\fg$ be as in~\S\ref{sssec:ReductionToParabolic}, and let $\fh\oplus\fn^+\subset\fp$ be the Borel subalgebra of $\fg$. First, let us reduce the computation to one-dimensional modules over $\fh\oplus\fn^+$. By Corollary~\ref{cor:InductionFactorization} and~\S\ref{sssec:ReductionToParabolic}, as a complex of $\fg$-modules,
	\[\Lind^{\fa}_{\fc}(\Bbbk)\simeq\Lind^{\fg}_{\fp}\bigl(\Res^{\fw}_{\fp}\Ind^{\fw}_{\fc}(\Bbbk)\bigr).\]
	By the Poincar\'e--Birkhoff--Witt theorem, as in the proof of Lemma~\ref{lem:OddSerreDuality}, $\Ind^{\fw}_{\fc}(\Bbbk)\simeq\Lambda(\fa_{\overline1}/\fc_{\overline1})$, where $\fc_{\overline0}\supset\fp$ acts through its adjoint action on $\fa_{\overline1}/\fc_{\overline1}$. Hence, as a $\fp$-module, $\Ind^{\fw}_{\fc}(\Bbbk)$ is the direct sum of the components $\Lambda^k_{\underline\tau}$ of $\Lambda(\fa_{\overline1}/\fc_{\overline1})$ of exterior degree $k$ and $\Tau$-degree $\underline\tau$. Moreover, $\Lind^{\fg}_{\fp}(V)\simeq\Lind^{\fg}_{\fh\oplus\fn^+}(\Res^{\fp}_{\fh\oplus\fn^+}V)$ for every $V\in\Ofd(\fp)$: indeed, $\Lind^{\fg}_{\fh\oplus\fn^+}\simeq\Lind^{\fg}_{\fp}\circ\Lind^{\fp}_{\fh\oplus\fn^+}$, and $\Lind^{\fp}_{\fh\oplus\fn^+}(\Res V)\simeq V\otimes\Lind^{\fp}_{\fh\oplus\fn^+}(\Bbbk)\simeq V$ by the tensor identity and Theorem~\ref{thm:EvenInduction}(3) applied to the Levi subalgebra of $\fp$ (see~\S\ref{sssec:ReductionToParabolic}), since the structure sheaf of a flag variety has no higher cohomology. Choosing a flag of $\fh\oplus\fn^+$-submodules of $\Lambda^k_{\underline\tau}$ with one-dimensional subquotients, we see that $\Lind^{\fg}_{\fp}(\Lambda^k_{\underline\tau})$ is an iterated extension of the complexes $\Lind^{\fg}_{\fh\oplus\fn^+}(\Bbbk_{\lambda_I})\sh{\underline\tau}$ with $|I|=k$ and $\underline w_I=\underline\tau$.

	Second, by the Borel--Weil--Bott theorem~\cite{Bot57}, in the form of Theorem~\ref{thm:EvenInduction}(3), we have $\Lind^{\fg}_{\fh\oplus\fn^+}(\Bbbk_\lambda)=0$ if $\lambda+\rho_{\bar{0}}$ is singular, and $\Lind^{\fg}_{\fh\oplus\fn^+}(\Bbbk_\lambda)\simeq L\bigl(u(\lambda+\rho_{\bar{0}})-\rho_{\bar{0}}\bigr)[\ell(u)]$ if $u(\lambda+\rho_{\bar{0}})$ is dominant and regular, where $L(\mu)$ denotes the irreducible $\fg$-module with highest weight $\mu$. By the discussion preceding the theorem, for the weights $\lambda=\lambda_I$ the second case occurs only for $I\in{\mathcal{S}_{\fc\sto\fa}}$, and then $\Lind^{\fg}_{\fh\oplus\fn^+}(\Bbbk_{\lambda_I})\simeq\Bbbk[\ell(u_I)]$. Since the category $\Ofd(\fg)$ is semisimple, every complex of $\fg$-modules is the direct sum of its shifted cohomology modules, and the cohomology of an iterated extension of trivial modules consists of trivial modules. This proves~(1); the formula for the class follows from the additivity of the Euler characteristic (Lemma~\ref{lem:DerivedAdditive}). Under the assumption of~(3), for given $k$ and $\underline\tau$ all nonzero complexes $\Lind^{\fg}_{\fh\oplus\fn^+}(\Bbbk_{\lambda_I})$ with $|I|=k$ and $\underline w_I=\underline\tau$ are concentrated in the same degree. Hence so is their iterated extension $\Lind^{\fg}_{\fp}(\Lambda^k_{\underline\tau})$, and the dimension of its cohomology is the number of such $I\in{\mathcal{S}_{\fc\sto\fa}}$. This proves~(3).

	Finally, let us prove~(2). We have $\lambda_\emptyset=0$, so $\emptyset\in{\mathcal{S}_{\fc\sto\fa}}$ and $u_\emptyset=1$. For the full set, $\lambda_{\{1,\dots,m\}}=2\rho^{\overline1}_{\fa/\fc}=2\rho^{\overline0}_{\fa/\fc}$ since the embedding is balanced, and $2\rho^{\overline0}_{\fa/\fc}$ is the sum of the weights of $\fg/\fp$, i.e. $2\rho^{\overline0}_{\fa/\fc}=-2\rho_{\fp}$ in the notation of~\S\ref{sssec:EquivariantSheaves}. Writing $\rho_{\bar{0}}=\rho_{\fl}+\rho_{\fp}$, where $\rho_{\fl}$ is the half-sum of the positive roots of the Levi subalgebra $\fl$ of $\fp$, we get
	\[\lambda_{\{1,\dots,m\}}+\rho_{\bar{0}}=\rho_{\fl}-\rho_{\fp}=w_{\fl}w_0(\rho_{\bar{0}}),\]
	where $w_0$ and $w_{\fl}$ are the longest elements of $W$ and of the Weyl group of $\fl$; here we use that $\rho_{\fp}$ is invariant under the Weyl group of $\fl$. Hence $u_{\{1,\dots,m\}}=w_0w_{\fl}$, whose length is $\dim\fg/\fp=d$, and the corresponding summand $\Bbbk\sh{\underline w}[d]$ sits in the $\Tau$-degree $\underline w_{\{1,\dots,m\}}=\underline w$.
\end{proof}

\subsection{Upper-triangularity of the induction}\label{ssec:UpperTriangular}
In this subsection we compute the derived induction of an arbitrary simple object of $\Ofd(\fc)$ on the level of characters, and show that it is upper triangular. Let $\fg:=\fa^{\mathrm{red}}$, let $\fp:=\fw\cap\fg$ be the parabolic subalgebra of~\S\ref{sssec:ReductionToParabolic} with the Levi decomposition $\fp=\fl\oplus\fn_{\fp}$ as in~\S\ref{sssec:EquivariantSheaves}, and let $\fw:=\fh\oplus\fn^+\subset\fp$ be the Borel subalgebra of $\fg$. Since $\fc_{\overline0}=\fw_{\overline0}=\fp\ltimes R_{\overline0}$, we have
\[\fc=\fl\ltimes\bigl(\fn_{\fp}\oplus R_{\overline0}\oplus\fc_{\overline1}\bigr),\]
so that the reductive part of $\fc$ is the Levi subalgebra $\fl$, and the radical $\fn_{\fp}\oplus R_{\overline0}\oplus\fc_{\overline1}$ of $\fc$ acts trivially on the simple objects of $\Ofd(\fc)$, see~\S\ref{ssec:CategoriesOfRepresentations}. Hence the simple objects of $\Ofd(\fc)$ are, up to the shifts $\sh{\underline\tau}$ of the $\Tau$-grading, the modules $L_{\fc}(\lambda)$, where $\lambda$ is a dominant weight of $\fl$ and $L_{\fc}(\lambda)$ is the simple $\fl$-module with highest weight $\lambda$, with the trivial action of the radical. Similarly, for a dominant weight $\mu$ of $\fg$ we denote by $L(\mu)$ the simple $\fg$-module with highest weight $\mu$, regarded as an $\fa$-module with the trivial action of $R$.

Let $W_{\fl}\subset W$ be the Weyl group of $\fl$. For a weight $\mu$ we denote by $\mu_+$ the unique dominant weight of $\fg$ in the orbit $W\mu$. We write $\mu\leq\nu$ if $\nu-\mu$ is a linear combination of the simple roots of $\fg$ with nonnegative rational coefficients; on every coset of the root lattice this is the usual dominance order. Recall that $w\mu\leq\mu_+$ for all $w\in W$. Hence every element of the $W$-invariant convex hull $\operatorname{conv}(W\rho_{\bar{0}})$ is $\leq\rho_{\bar{0}}$. Conversely, if $\nu\notin\operatorname{conv}(W\rho_{\bar{0}})$, then $w\nu\not\leq\rho_{\bar{0}}$ for some $w\in W$.

If some of the weights $\lambda_I+\rho_{\bar{0}}$ do not belong to $\operatorname{conv}(W\rho_{\bar{0}})$, then we need a larger order, which takes into account the odd weights. Let $\Pi_{\fc\sto\fa}$ be the convex hull of all the weights $u(\lambda_I+\rho_{\bar{0}})$ with $u\in W$ and $I\subset\{1,\dots,m\}$. This is a $W$-invariant polytope, which contains $\operatorname{conv}(W\rho_{\bar{0}})$, since $\lambda_\emptyset=0$. We write $\mu\preccurlyeq\nu$ if $\nu-\mu$ is a linear combination of the weights
\begin{equation}\label{eq:OddOrder}
	\rho_{\bar{0}}-u(\lambda_I+\rho_{\bar{0}}),\qquad u\in W,\quad I\subset\{1,\dots,m\},
\end{equation}
with nonnegative rational coefficients. For $I=\emptyset$ and the reflection $u=s_\alpha$ in a simple root $\alpha$ of $\fg$ the weight~\eqref{eq:OddOrder} is equal to $\alpha$, so $\mu\leq\nu$ implies $\mu\preccurlyeq\nu$. The relation $\preccurlyeq$ is reflexive and transitive. It is a partial order if and only if $\rho_{\bar{0}}$ is a vertex of $\Pi_{\fc\sto\fa}$: each of these two conditions means that some linear function is positive on all the nonzero weights~\eqref{eq:OddOrder}.

Finally, for $\mu\in P$ we denote by
\[\chi_{\mu}:=\frac{\sum_{w\in W}(-1)^{\ell(w)}X^{w(\mu+\rho_{\bar{0}})}}{\sum_{w\in W}(-1)^{\ell(w)}X^{w\rho_{\bar{0}}}}\]
the Weyl character. Thus $\chi_{\mu}=0$ if $\mu+\rho_{\bar{0}}$ is singular, and $\chi_{\mu}=(-1)^{\ell(u)}\ch L\bigl(u(\mu+\rho_{\bar{0}})-\rho_{\bar{0}}\bigr)$ if $u(\mu+\rho_{\bar{0}})$ is dominant and regular. By the Borel--Weil--Bott theorem, in the form used in the proof of Theorem~\ref{thm:InductionOfTrivial}, $\chi_{\mu}=[\Lind^{\fg}_{\fb}(\Bbbk_{\mu})]$.

\begin{lemma}\label{lem:InductionOfSimple}
	Let $\fc\hookrightarrow\fa$ be an embedding as in this section, and let $\lambda$ be a dominant weight of $\fl$. Then, as complexes of $\fg$-modules,
	\[\Lind^{\fa}_{\fc}\bigl(L_{\fc}(\lambda)\bigr)\simeq\Lind^{\fg}_{\fb}\bigl(\Bbbk_{\lambda}\otimes\Res^{\fp}_{\fb}\Lambda(\fa_{\overline1}/\fc_{\overline1})\bigr).\]
	Every simple constituent of the cohomology of this complex is of the form $L\bigl(u(\lambda+\lambda_I+\rho_{\bar{0}})-\rho_{\bar{0}}\bigr)\sh{\underline w_I}$, where $I\subset\{1,\dots,m\}$ and $u\in W$ is such that $u(\lambda+\lambda_I+\rho_{\bar{0}})$ is dominant and regular, and
	\[\bigl[\Lind^{\fa}_{\fc}\bigl(L_{\fc}(\lambda)\bigr)\bigr]=\sum_{I\subset\{1,\dots,m\}}t^{\underline w_I}\chi_{\lambda+\lambda_I}.\]
	In particular, this character is $W$-invariant.
\end{lemma}
\begin{proof}
	First, let us use that the tensor product with an integrable module commutes with the induction, see Lemma~\ref{lem:commutationRestriction}. The odd part $\fa_{\overline1}$ is an ideal of $\fw$ with $\fw/\fa_{\overline1}\simeq\fc_{\overline0}$, and $\fc_{\overline1}$ acts trivially on $L_{\fc}(\lambda)$. Hence $L_{\fc}(\lambda)\simeq\Res^{\fw}_{\fc}L_{\fw}(\lambda)$, where $L_{\fw}(\lambda)$ is the $\fc_{\overline0}$-module $L_{\fc}(\lambda)$ with the trivial action of $\fa_{\overline1}$. The tensor identity and the isomorphism $\Ind^{\fw}_{\fc}(\Bbbk)\simeq\Lambda(\fa_{\overline1}/\fc_{\overline1})$ of $\fc_{\overline0}$-modules from the proof of Theorem~\ref{thm:InductionOfTrivial} give
	\[\Ind^{\fw}_{\fc}\bigl(L_{\fc}(\lambda)\bigr)\simeq L_{\fw}(\lambda)\otimes\Ind^{\fw}_{\fc}(\Bbbk)\simeq L_{\fw}(\lambda)\otimes\Lambda(\fa_{\overline1}/\fc_{\overline1}).\]
	Further, by Theorem~\ref{thm:EvenInduction}(1),(3) applied to the Levi subalgebra of $\fp$ (see~\S\ref{sssec:ReductionToParabolic}), the module $\Bbbk_{\lambda}$ is $\widetilde\Ind^{\fp}_{\fb}$-acyclic, since $\lambda$ is dominant for $\fl$, and $\widetilde\Ind^{\fp}_{\fb}(\Bbbk_{\lambda})$ is the simple $\fl$-module with highest weight $\lambda$, on which the ideal $\fn_{\fp}\subset\fb$ of $\fp$ acts trivially. Thus $\Lind^{\fp}_{\fb}(\Bbbk_{\lambda})\simeq\Res^{\fw}_{\fp}L_{\fw}(\lambda)$, and the tensor identity for $\fb\subset\fp$ gives
	\[\Res^{\fw}_{\fp}\Ind^{\fw}_{\fc}\bigl(L_{\fc}(\lambda)\bigr)\simeq\Lind^{\fp}_{\fb}(\Bbbk_{\lambda})\otimes\Lambda(\fa_{\overline1}/\fc_{\overline1})\simeq\Lind^{\fp}_{\fb}\bigl(\Bbbk_{\lambda}\otimes\Res^{\fp}_{\fb}\Lambda(\fa_{\overline1}/\fc_{\overline1})\bigr).\]
	Applying $\Lind^{\fg}_{\fp}$ and using Corollary~\ref{cor:InductionFactorization}, the reduction of~\S\ref{sssec:ReductionToParabolic} and the isomorphism $\Lind^{\fg}_{\fb}\simeq\Lind^{\fg}_{\fp}\circ\Lind^{\fp}_{\fb}$, we obtain the first claim.

	Second, as in the proof of Theorem~\ref{thm:InductionOfTrivial}, choosing a flag of $\fb$-submodules of $\Bbbk_{\lambda}\otimes\Lambda(\fa_{\overline1}/\fc_{\overline1})$ with one-dimensional subquotients, compatible with the $\Tau$-grading, we see that $\Lind^{\fa}_{\fc}(L_{\fc}(\lambda))$ is an iterated extension of the complexes $\Lind^{\fg}_{\fb}(\Bbbk_{\lambda+\lambda_I})\sh{\underline w_I}$ with $I\subset\{1,\dots,m\}$. By the Borel--Weil--Bott theorem, such a complex vanishes if $\lambda+\lambda_I+\rho_{\bar{0}}$ is singular, and it is isomorphic to $L\bigl(u(\lambda+\lambda_I+\rho_{\bar{0}})-\rho_{\bar{0}}\bigr)\sh{\underline w_I}[\ell(u)]$ if $u(\lambda+\lambda_I+\rho_{\bar{0}})$ is dominant and regular; in both cases its class is $t^{\underline w_I}\chi_{\lambda+\lambda_I}$. The long exact sequences of cohomology show that every simple constituent of the cohomology of an iterated extension is a simple constituent of the cohomology of one of its pieces, and the formula for the class follows from the additivity of the Euler characteristic (Lemma~\ref{lem:DerivedAdditive}).
\end{proof}

The next theorem does not use the conditions of Definition~\ref{def:BalancedEmbedding}.

\begin{theorem}\label{thm:UpperTriangular}
	Let $\fc\hookrightarrow\fa$ be an parabolic embedding of Cartan-decomposable Lie superalgebras as in this section, and let $\lambda$ be a dominant weight of $\fl$.
	\begin{enumerate}
		\item Every simple constituent $L(\mu)\sh{\underline\tau}$ of the cohomology of $\Lind^{\fa}_{\fc}(L_{\fc}(\lambda))$ satisfies $\mu\preccurlyeq\lambda_+$. In other words, the character of $\Lind^{\fa}_{\fc}(L_{\fc}(\lambda))$ is $W$-symmetric with highest weight at most $\lambda_+$:
		\[\bigl[\Lind^{\fa}_{\fc}\bigl(L_{\fc}(\lambda)\bigr)\bigr]=\sum_{\mu\preccurlyeq\lambda_+}c_{\lambda,\mu}\ch L(\mu),\qquad c_{\lambda,\mu}\in\mathbb Z[\Tau].\]
		\item Suppose that $\rho_{\bar{0}}$ is a vertex of $\Pi_{\fc\sto\fa}$, so that $\preccurlyeq$ is a partial order. Then the leading coefficient is
		\[c_{\lambda,\lambda_+} = \sum_{I\in{\mathcal{S}_{\fc\sto\fa}}\colon u_I\lambda=\lambda_+}(-1)^{\ell(u_I)}\,t^{\underline w_I}.\]
		In particular, if $\lambda$ is a regular dominant weight of $\fg$, then $c_{\lambda,\lambda}=\sum_{I\colon\lambda_I=0}t^{\underline w_I}\neq0$.
		\item The relation $\preccurlyeq$ in~(1) cannot be replaced by a smaller one: if a convex cone contains the simple roots of $\fg$ and the differences $\lambda_+-\mu$ for all dominant weights $\lambda$ of $\fl$ and all the weights $\mu$ from~(1), then it contains all the weights~\eqref{eq:OddOrder}.
	\end{enumerate}
\end{theorem}
Thus, if $\rho_{\bar{0}}$ is a vertex of $\Pi_{\fc\sto\fa}$, the homomorphism $[\Lind^{\fa}_{\fc}]\colon K_0(\Ofd(\fc))\rightarrow K_0(\Ofd(\fa))$ is upper triangular with respect to the bases formed by the classes of simple modules, ordered via $\lambda\mapsto\lambda_+$. For $\lambda=0$ and a balanced embedding we recover the formula for the class $[\Lind^{\fa}_{\fc}(\Bbbk)]$ of Theorem~\ref{thm:InductionOfTrivial}(1).
\begin{proof}
	First, let us prove~(1). By Lemma~\ref{lem:InductionOfSimple}, every simple constituent of the cohomology of $\Lind^{\fa}_{\fc}(L_{\fc}(\lambda))$ has the form $L(\mu)\sh{\underline w_I}$, where $\mu+\rho_{\bar{0}}=u(\lambda+\lambda_I+\rho_{\bar{0}})$ for some $u\in W$. Then
	\begin{equation}\label{eq:UpperTriangularDifference}
		\lambda_+-\mu=(\lambda_+-u\lambda)+\bigl(\rho_{\bar{0}}-u(\lambda_I+\rho_{\bar{0}})\bigr).
	\end{equation}
	The first summand is $\geq0$, since $\lambda_+$ is the dominant element of $W\lambda$, and the second summand is one of the weights~\eqref{eq:OddOrder}. Hence $\mu\preccurlyeq\lambda_+$.

	Second, let us prove~(2). Since $\preccurlyeq$ is a partial order, the sum of two weights that are $\succcurlyeq0$ vanishes only if both of them vanish. Hence~\eqref{eq:UpperTriangularDifference} shows that $\mu=\lambda_+$ if and only if $u\lambda=\lambda_+$ and $u(\lambda_I+\rho_{\bar{0}})=\rho_{\bar{0}}$, i.e. if and only if $I\in{\mathcal{S}_{\fc\sto\fa}}$, $u=u_I$ and $u_I\lambda=\lambda_+$. For such $I$ the summand $t^{\underline w_I}\chi_{\lambda+\lambda_I}$ of Lemma~\ref{lem:InductionOfSimple} equals $(-1)^{\ell(u_I)}t^{\underline w_I}\ch L(\lambda_+)$, while the other summands are combinations of the characters $\ch L(\mu)$ with $\mu\neq\lambda_+$. This proves the formula for $c_{\lambda,\lambda_+}$. If $\lambda$ is dominant and regular, then $u_I\lambda=\lambda$ forces $u_I=1$, i.e. $\lambda_I=0$, and the resulting sum has nonnegative coefficients and contains the summand $1$ corresponding to $I=\emptyset$.

	Finally, let us prove~(3). Let $\mathcal K$ be a convex cone as in~(3), let $J\subset\{1,\dots,m\}$ and let $w\in W$. We have to show that $\rho_{\bar{0}}-w(\lambda_J+\rho_{\bar{0}})\in\mathcal K$. Write $w=v^{-1}y$, where $y\in W_{\fl}$ and $v$ is the element of minimal length in the coset $W_{\fl}w^{-1}$, so that $v^{-1}$ sends the positive roots of $\fl$ to positive roots. The multiset of weights of the $\fl$-module $\Lambda(\fa_{\overline1}/\fc_{\overline1})$ is $W_{\fl}$-invariant, so $y\lambda_J=\lambda_K$ for some $K$, and
	\[\rho_{\bar{0}}-w(\lambda_J+\rho_{\bar{0}})=\bigl(\rho_{\bar{0}}-v^{-1}(\lambda_K+\rho_{\bar{0}})\bigr)+v^{-1}(\rho_{\bar{0}}-y\rho_{\bar{0}}).\]
	Since $\rho_{\bar{0}}-y\rho_{\bar{0}}$ is a sum of positive roots of $\fl$, the second summand is a sum of positive roots of $\fg$, so it belongs to $\mathcal K$. Let us show that the first summand is one of the differences $\lambda_+-\mu$. Let $\lambda:=v(n\rho_{\bar{0}})$ with $n\in 2\mathbb Z_{>0}$; this weight is dominant for $\fl$, and $\lambda_+=n\rho_{\bar{0}}$. For $n\gg0$ the weight $v^{-1}(\lambda+\lambda_I+\rho_{\bar{0}})=n\rho_{\bar{0}}+v^{-1}(\lambda_I+\rho_{\bar{0}})$ is dominant and regular for every $I$, so Lemma~\ref{lem:InductionOfSimple} gives
	\[\bigl[\Lind^{\fa}_{\fc}\bigl(L_{\fc}(\lambda)\bigr)\bigr]=(-1)^{\ell(v)}\sum_{I\subset\{1,\dots,m\}}t^{\underline w_I}\ch L\bigl(n\rho_{\bar{0}}+v^{-1}(\lambda_I+\rho_{\bar{0}})-\rho_{\bar{0}}\bigr).\]
	The summands with different weights $\lambda_I$ involve different simple modules, so the coefficient of $\ch L(\mu)$ for $\mu:=n\rho_{\bar{0}}+v^{-1}(\lambda_K+\rho_{\bar{0}})-\rho_{\bar{0}}$ is $(-1)^{\ell(v)}\sum_{I\colon\lambda_I=\lambda_K}t^{\underline w_I}\neq0$. Hence $L(\mu)\sh{\underline\tau}$ is a simple constituent of the cohomology of $\Lind^{\fa}_{\fc}(L_{\fc}(\lambda))$ for some $\underline\tau$, and $\lambda_+-\mu=\rho_{\bar{0}}-v^{-1}(\lambda_K+\rho_{\bar{0}})$.
\end{proof}

\begin{remark}\label{rem:OddOrder}
	Let us compare the order $\preccurlyeq$ with the dominance order and with the order given by the odd roots.
	\begin{enumerate}
		\item If all the weights $\lambda_I+\rho_{\bar{0}}$ belong to the convex hull $\operatorname{conv}(W\rho_{\bar{0}})$, i.e. if the convex hull condition~\eqref{eq:ConvexHullCondition} holds, then the partial order $\preccurlyeq$ coincides with the ordinary dominance order $\leq$. Indeed, in this case $\Pi_{\fc\sto\fa}=\operatorname{conv}(W\rho_{\bar{0}})$, so all the weights~\eqref{eq:OddOrder} are $\geq0$, and $\rho_{\bar{0}}$ is a vertex of $\Pi_{\fc\sto\fa}$. Conversely, if $\mu\leq\lambda_+$ for all $\lambda$ and $\mu$ in Theorem~\ref{thm:UpperTriangular}(1), then all the weights~\eqref{eq:OddOrder} are $\geq0$ by Theorem~\ref{thm:UpperTriangular}(3). This means that $u(\lambda_I+\rho_{\bar{0}})\leq\rho_{\bar{0}}$ for all $u$ and $I$, and then the convex hull condition holds.
		\item In the examples below the order $\preccurlyeq$ is controlled by the positive odd roots. Let $-\beta_1,\dots,-\beta_m$ be the weights of $\fa_{\overline1}/\fc_{\overline1}$. Suppose that this collection can be extended to a collection of weights $-\beta_1,\dots,-\beta_M$, $M\geq m$, with the following properties: the collection $\pm\beta_1,\dots,\pm\beta_M$ is $W$-invariant, with multiplicities; the weight $\rho_{\bar{0}}-\sigma$, where $\sigma:=\frac12(\beta_1+\dots+\beta_M)$, is $W$-invariant; the weights $\beta_1,\dots,\beta_M$ lie in an open half-space. Then $\rho_{\bar{0}}$ is a vertex of $\Pi_{\fc\sto\fa}$, and $\mu\preccurlyeq\nu$ implies that $\nu-\mu$ is a linear combination of $\beta_1,\dots,\beta_M$ with nonnegative rational coefficients. Indeed, every $u\in W$ permutes the weights $\beta_1,\dots,\beta_M$ up to signs, so it maps a weight of the form $\frac12(\pm\beta_1\pm\dots\pm\beta_M)$ to a weight of the same form. The weights $\sigma+\lambda_I$ have this form, because $\lambda_I=-\sum_{i\in I}\beta_i$. Hence
		\[\rho_{\bar{0}}-u(\lambda_I+\rho_{\bar{0}})=\sigma-u(\sigma+\lambda_I)\]
		is the sum of some of the weights $\beta_1,\dots,\beta_M$. If, moreover, all the weights $\beta_j$ are $\geq0$, then all the weights~\eqref{eq:OddOrder} are $\geq0$, and we are in the situation of~(1). This is the case in Examples~\ref{ex:AHA}, \ref{ex:DAHA} and~\ref{ex:CveeCn} below, but not in Example~\ref{ex:GenusTwo}.
	\end{enumerate}
\end{remark}

\subsection{Minimal balanced embeddings and spherical functors}\label{ssec:Spherical}

\begin{definition}\label{def:MinimalBalanced}
	A balanced embedding $\fc\hookrightarrow\fa$ is called \emph{minimal} if no weight of the intermediate exterior powers $\Lambda^i(\fa_{\overline1}/\fc_{\overline1})$, $0<i<m$, belongs to the orbit $W\cdot0=W\rho_{\bar{0}}-\rho_{\bar{0}}$ of zero with respect to the dot action of $W$:
	\[\lambda_I\notin W\cdot0\qquad\text{for all}\quad I\subset\{1,\dots,m\}\quad\text{with}\quad 0<|I|<m.\]
\end{definition}
Since $\lambda_I\in W\cdot0$ if and only if $I\in{\mathcal{S}_{\fc\sto\fa}}$, and since $\emptyset$ and $\{1,\dots,m\}$ belong to ${\mathcal{S}_{\fc\sto\fa}}$ by Theorem~\ref{thm:InductionOfTrivial}(2), a balanced embedding is minimal if and only if ${\mathcal{S}_{\fc\sto\fa}}=\bigl\{\emptyset,\{1,\dots,m\}\bigr\}$. In other words, the only weights of $\Lambda(\fa_{\overline1}/\fc_{\overline1})$ in the orbit $W\cdot0$ are the weight $0$ of $\Lambda^0$ and the weight $2\rho^{\overline1}_{\fa/\fc}$ of the top exterior power $\Lambda^m$. Equivalently, the weight $\lambda_I+\rho_{\bar{0}}$ is singular for every $I$ with $0<|I|<m$.

$\rho_{\overline1}$ of the top exterior power $\Lambda^m$. 

\begin{corollary}\label{cor:MinimalTrivial}
	Let $\fc\hookrightarrow\fa$ be a minimal balanced embedding with $d=\dim\fa_{\overline0}/\fc_{\overline0}\geq1$. Then the cohomology of $\Lind^{\fa}_{\fc}(\Bbbk)$ is the trivial module $\Bbbk$ in degree $0$ and $\Bbbk\sh{\underline w}$ in degree $-d$, and the cohomology of $\Rcoind^{\fa}_{\fc}(\Bbbk)$ is $\Bbbk$ in degree $0$ and $\Bbbk\sh{-\underline w}$ in degree $d$.
\end{corollary}
\begin{proof}
	The assumption of Theorem~\ref{thm:InductionOfTrivial}(3) holds trivially, since ${\mathcal{S}_{\fc\sto\fa}}$ consists of two subsets of different cardinality. By Theorem~\ref{thm:InductionOfTrivial}(2),(3), the cohomology of $\Lind^{\fa}_{\fc}(\Bbbk)$ consists of one-dimensional modules of weight zero, $\Bbbk$ in degree $0$ and $\Bbbk\sh{\underline w}$ in degree $-d$; by~\S\ref{ssec:CategoriesOfRepresentations}, they are trivial $\fa$-modules. The statement about $\Rcoind^{\fa}_{\fc}(\Bbbk)$ follows from Proposition~\ref{prop:BalancedSerreDuality}. 
\end{proof}

Besides the unit $\eta$ and the counit $\varepsilon$ of Proposition~\ref{prop:HeckeTriangles}, we use the unit $\eta'\colon\Id\rightarrow\Rcoind\circ\Res$ of the adjunction $\Res\dashv\Rcoind$ and the counit $\varepsilon'\colon\Lind\circ\Res\rightarrow\Id$ of the adjunction $\Lind\dashv\Res$; these are natural transformations of endofunctors of $D^b(\Ofd(\fa))$.

\begin{definition}\label{def:Spherical}
	The restriction functor $\Res^{\fa}_{\fc}\colon D^b(\Ofd(\fa))\rightarrow D^b(\Ofd(\fc))$ is called \emph{spherical} if the natural transformations
	\begin{gather*}
		\Rcoind^{\fa}_{\fc}\oplus\Lind^{\fa}_{\fc}\xrightarrow{\ (\Rcoind\circ\eta,\ \eta'\circ\Lind)\ }\Rcoind^{\fa}_{\fc}\circ\Res^{\fa}_{\fc}\circ\Lind^{\fa}_{\fc},\\
		\Lind^{\fa}_{\fc}\circ\Res^{\fa}_{\fc}\circ\Rcoind^{\fa}_{\fc}\xrightarrow{\ (\Lind\circ\varepsilon,\ \varepsilon'\circ\Rcoind)\ }\Lind^{\fa}_{\fc}\oplus\Rcoind^{\fa}_{\fc}
	\end{gather*}
	are isomorphisms.
\end{definition}
This is the form of the notion of a spherical functor used in~\cite{KKhM}, cf.~\cite{Kuznetsov-2019}.

\begin{theorem}\label{thm:Spherical}
	Let $\fc\hookrightarrow\fa$ be a minimal balanced embedding with $d=\dim\fa_{\overline0}/\fc_{\overline0}\geq1$. Then the restriction functor $\Res^{\fa}_{\fc}$ is spherical. In particular,
	\[\Rcoind^{\fa}_{\fc}\circ\Res^{\fa}_{\fc}\circ\Lind^{\fa}_{\fc}\simeq\Rcoind^{\fa}_{\fc}\oplus\Lind^{\fa}_{\fc}.\]
\end{theorem}
\begin{proof}
	We omit the indices $\fa$ and $\fc$. By Corollary~\ref{cor:MinimalTrivial}, $\widetilde\Ind(\Bbbk)\simeq\widetilde\coInd(\Bbbk)\simeq\Bbbk$. By the tensor identity (Lemma~\ref{lem:commutationRestriction}), for every $X\in\Ofd(\fa)$ the complex $\Rcoind(\Res X)\simeq X\otimes\Rcoind(\Bbbk)$ has the cohomology $X$ in degree $0$ and $X\sh{-\underline w}$ in degree $d$, and the complex $\Lind(\Res X)\simeq X\otimes\Lind(\Bbbk)$ has the cohomology $X$ in degree $0$ and $X\sh{\underline w}$ in degree $-d$; all other cohomology vanishes. Both transformations in Definition~\ref{def:Spherical} are morphisms of triangulated functors, so the objects on which they are isomorphisms form a triangulated subcategory of $D^b(\Ofd(\fc))$. By Lemma~\ref{lem:HeckeAdapted}, every object of $D^b(\Ofd(\fc))$ is quasi-isomorphic to a bounded complex of objects of $\mathfrak A^-_{\eta}$, and also to a bounded complex of objects of $\mathfrak A^+_{\varepsilon}$. Hence it suffices to check the first transformation on modules $M\in\mathfrak A^-_{\eta}$, and the second one on modules $N\in\mathfrak A^+_{\varepsilon}$.

	First, let $M\in\mathfrak A^-_{\eta}$ and $X:=\widetilde\Ind(M)$. Then $\Lind(M)\simeq X$ is concentrated in degree $0$, and by Proposition~\ref{prop:BalancedSerreDuality} the complex $\Rcoind(M)\simeq X\sh{-\underline w}[-d]$ is concentrated in degree $d$. The target $\Rcoind(\Res X)$ has the cohomology $X$ in degree $0$ and $X\sh{-\underline w}$ in degree $d$. Since $d\geq1$, it suffices to show that $\eta'_X$ induces an isomorphism in degree $0$, and that $\Rcoind(\eta_M)$ induces an isomorphism in degree $d$. In degree $0$, the map $\eta'_X\colon X\rightarrow\widetilde\coInd(\Res X)$ is injective, since $\varepsilon_{\Res X}\circ\Res(\eta'_X)=\Id$ by the triangle identity, and both modules have the same character; hence it is an isomorphism. In degree $d$, consider the short exact sequence
	\[0\rightarrow M\xrightarrow{\ \eta_M\ }\Res X\rightarrow\fK(M)\rightarrow0,\]
	where $\eta_M$ is injective since $M\in\mathfrak A^-_{\eta}$, and $\fK=\fK_{\fc\sto\fa}$. The map $\widetilde\Ind(\eta_M)\colon X\rightarrow\widetilde\Ind(\Res X)\simeq X$ is injective, since $\varepsilon'_X\circ\widetilde\Ind(\eta_M)=\Id$, hence it is an isomorphism, and $\widetilde\Ind(\fK(M))=0$ by right exactness. By Proposition~\ref{prop:BalancedSerreDuality}, $\mathbf R^d\widetilde\coInd\simeq\widetilde\Ind\circ\sh{-\underline w}$ on modules, so $\mathbf R^d\widetilde\coInd(\fK(M))=0$, and the long exact sequence shows that $\mathbf R^d\widetilde\coInd(\eta_M)\colon\mathbf R^d\widetilde\coInd(M)\rightarrow\mathbf R^d\widetilde\coInd(\Res X)$ is surjective. Both modules have the character of $X\sh{-\underline w}$, so it is an isomorphism.

	Second, let $N\in\mathfrak A^+_{\varepsilon}$ and $Y:=\widetilde\coInd(N)$. Dually, $\Rcoind(N)\simeq Y$ is concentrated in degree $0$, the complex $\Lind(N)\simeq Y\sh{\underline w}[d]$ is concentrated in degree $-d$, and $\Lind(\Res Y)$ has the cohomology $Y$ in degree $0$ and $Y\sh{\underline w}$ in degree $-d$. In degree $0$, the map $\varepsilon'_Y\colon\widetilde\Ind(\Res Y)\rightarrow Y$ is surjective, since $\Res(\varepsilon'_Y)\circ\eta_{\Res Y}=\Id$, hence it is an isomorphism. In degree $-d$, the counit $\varepsilon_N\colon\Res Y\rightarrow N$ is surjective with kernel $\fK^*(N)$. The map $\widetilde\coInd(\varepsilon_N)\colon\widetilde\coInd(\Res Y)\simeq Y\rightarrow Y$ is surjective, since $\widetilde\coInd(\varepsilon_N)\circ\eta'_Y=\Id$, hence it is an isomorphism, and $\widetilde\coInd(\fK^*(N))=0$ by left exactness. By Proposition~\ref{prop:BalancedSerreDuality}, $\mathbf L^{-d}\widetilde\Ind\simeq\widetilde\coInd\circ\sh{\underline w}$ on modules, so $\mathbf L^{-d}\widetilde\Ind(\fK^*(N))=0$, and the long exact sequence shows that $\mathbf L^{-d}\widetilde\Ind(\varepsilon_N)$ is injective; comparing the characters, it is an isomorphism.
\end{proof}

\begin{corollary}\label{cor:HeckeInvertible}
If $\fc\hookrightarrow\fa$ is a minimal balanced embedding then the Hecke functor $\fT_{\fc\sto\fa}$ and the coHecke functor $\fT^*_{\fc\sto\fa}$ are mutually inverse autoequivalences of $D^b(\Ofd(\fc))$.
\end{corollary}
\begin{proof}
	We write $\fT=\fT_{\fc\sto\fa}$, $\fT^*=\fT^*_{\fc\sto\fa}$, $\fZ=\Res_{\fc}^{\fa}\circ\Lind_{\fc}^{\fa}$ and $\fZ^*=\Res_{\fc}^{\fa}\circ\Rcoind_{\fc}^{\fa}$. Applying $\Res$ to the first isomorphism of Definition~\ref{def:Spherical}, we obtain the isomorphism
	\[\bigl(\fZ^*\circ\eta,\ \Res\circ\eta'\circ\Lind\bigr)\colon \fZ^*\oplus \fZ\xrightarrow{\ \simeq\ }\fZ^*\circ \fZ.\]
	Let $M\in D^b(\Ofd(\fc))$, and apply $\fZ^*$ to the triangle $M\xrightarrow{\eta_M}\fZ(M)\xrightarrow{\pi}\fT(M)\xrightarrow{+1}$ of Proposition~\ref{prop:HeckeTriangles}. Since $\fZ^*(\eta_M)$ is the inclusion of the first summand of $\fZ^*\fZ(M)\simeq \fZ^*(M)\oplus \fZ(M)$, the morphism $\phi:=\fZ^*(\pi)\circ\Res(\eta'_{\Lind M})\colon \fZ(M)\rightarrow \fZ^*\fT(M)$ is an isomorphism. Moreover,
	\[\varepsilon_{\fT(M)}\circ\phi=\pi\circ\varepsilon_{\fZ(M)}\circ\Res(\eta'_{\Lind M})=\pi\]
	by the naturality of $\varepsilon$ and the triangle identity. Hence the triangle $\fT^*\fT(M)\rightarrow \fZ^*\fT(M)\xrightarrow{\varepsilon}\fT(M)\xrightarrow{+1}$ of Proposition~\ref{prop:HeckeTriangles} is isomorphic to the triangle $M\rightarrow \fZ(M)\xrightarrow{\pi}\fT(M)\xrightarrow{+1}$, and $\fT^*\fT(M)\simeq M$, naturally in $M$. Dually, applying $\fZ$ to the triangle $\fT^*(N)\xrightarrow{\iota}\fZ^*(N)\xrightarrow{\varepsilon_N}N\xrightarrow{+1}$ and using the second isomorphism of Definition~\ref{def:Spherical}, we see that $\psi:=\Res(\varepsilon'_{\Rcoind N})\circ \fZ(\iota)\colon \fZ\fT^*(N)\rightarrow \fZ^*(N)$ is an isomorphism with $\psi\circ\eta_{\fT^*(N)}=\iota$, so that $\fT\fT^*(N)\simeq N$.
\end{proof}

In particular, the classes $[\fT_{\fc\sto\fa}]$ and $[\fT^*_{\fc\sto\fa}]$ are mutually inverse operators on the Grothendieck group $K_0(\Ofd(\fc))$.

\begin{corollary}
    Let $\fc \hookrightarrow \fa$ be a minimal balanced embedding. Then the operators 
    $[\fT_{\fc\sto\fa}]$ are unitary with respect to Ext-pairing,
    \[\left([\fT_{\fc\sto\fa}] \ttt,\ttt\right)_{\Tau}=\left(\ttt,[\fT_{\fc\sto\fa}]^{-1} \ttt\right)_{\Tau}.\]
\end{corollary}
\begin{proof}
    The adjoint functor to $\fT_{\fc\sto\fa}$ is isomorphic to $\fT_{\fc\sto\fa}^*$, therefore 
\[\left([\fT_{\fc\sto\fa}] \ttt,\ttt\right)_{\Tau}=\left(\ttt,[\fT_{\fc\sto\fa}^*] \ttt\right)_{\Tau}\stackrel{\ref{cor:HeckeInvertible}}{=}\left(\ttt,[\fT_{\fc\sto\fa}]^{-1} \ttt\right)_{\Tau}.\]
\end{proof}

\subsection{Self-adjointness of the Zuckerman functor}
One of the main characters of this paper is the Zuckerman functor. 

\begin{definition}
    The Zuckerman functor $\fZ_{\fc\sto\fa}:D^b(\Ofd(\fc))\rightarrow D^b(\Ofd(\fc))$ is defined to be the composition of the induction and the restriction:
    \[\fZ_{\fc\sto\fa}^{\fa}:=\Res^{\fa}_{\fc}\Lind^{\fa}_{\fc}.\]
\end{definition}

\begin{proposition}
    Assume that the inclusion ${\fc}\hookrightarrow{\fa}$ is balanced. Then the functor $\fZ\langle-\frac{w_\rho}{2}  \rangle$ is self-adjoint up to homological shift.
\end{proposition}
\begin{proof}
Using     Proposition \ref{prop:Adjoint} we get:
    \begin{multline*}\Hom(\Res^{\fa}_{\fc}\Lind^{\fa}_{\fc}\ttt,\ttt)\simeq \Hom(\Lind^{\fa}_{\fc}\ttt,\Rcoind^{\fa}_{\fc}\ttt)\simeq \Hom(\ttt,\Res^{\fa}_{\fc}\Rcoind^{\fa}_{\fc}\ttt)\\\simeq \Hom(\ttt,\Res^{\fa}_{\fc}\Lind^{\fa}_{\fc}\langle -w_\rho \rangle[-\dim((\fa)_{\overline{0}}/(\fc)_{\overline{0}})]\ttt ).
    \end{multline*}
    Therefore 
\[\Hom(\Res^{\fa}_{\fc}\Lind^{\fa}_{\fc}\langle -\frac{w_\rho}{2} \rangle\ttt,\ttt) \simeq\Hom(\langle -\frac{w_\rho}{2}\rangle \ttt ,\Res^{\fa}_{\fc}\Lind^{\fa}_{\fc}\langle -w_\rho  \rangle[-\dim((\fa)_{\overline{0}}/(\fc)_{\overline{0}})] \ttt) \]
and the shift of both argument completes the proof.
\end{proof}

Let $\pi$ be an automorphism of $\fc$ of order at most $2$. We denote by the same letter the corresponding twist of the representation.
\begin{proposition}
The functor $\fM_{\fa\sfrom{\pi}\fc}:=\Lind^{\fa}_{\fc}\pi \Res^{\fa}_{\fc}\langle \frac{-w_\rho}{2} \rangle$ is self-adjoint up to the homological shift.
\end{proposition}
\begin{proof}
An automorphism $\pi$ has order at most $2$, therefore, $\pi^2=id$ and
\[\Hom(\pi \ttt, \ttt) \simeq \Hom( \ttt,\pi^{-1} \ttt) =\Hom( \ttt,\pi \ttt).\]
    \begin{multline*}\Hom(\Lind^{\fa}_{\fc}\pi \Res^{\fa}_{\fc}\ttt,\ttt)\simeq \Hom(\pi\Rcoind^{\fa}_{\fc}\langle w_\rho \rangle[\dim((\fa)_{\overline{0}}/(\fc)_{\overline{0}})]\Res^{\fa}_{\fc}\ttt,\ttt)\\
    \simeq\Hom(\langle w_\rho \rangle[\dim((\fa)_{\overline{0}}/(\fc)_{\overline{0}})]\Res^{\fa}_{\fc}\ttt,\pi\Res^{\fa}_{\fc}\ttt)\simeq\Hom(\ttt,\Lind^{\fa}_{\fc}\pi\Res^{\fa}_{\fc}\langle -w_\rho \rangle[-\dim((\fa)_{\overline{0}}/(\fc)_{\overline{0}})]\ttt).
    \end{multline*}
    Therefore 
    \[\Hom(\Lind^{\fa}_{\fc}\pi \Res^{\fa}_{\fc}\langle \frac{-w_\rho}{2} \rangle\ttt,\ttt)\simeq\Hom(\ttt,\Lind^{\fa}_{\fc}\pi\Res^{\fa}_{\fc}\langle \frac{-w_\rho}{2} \rangle[-\dim((\fa)_{\overline{0}}/(\fc)_{\overline{0}})]\ttt).
    \]
\end{proof}

The character shadow of the previous two propositions is claimed in the following corollary. 
\begin{corollary}
    Let $\fc \hookrightarrow \fa$ be a balanced embedding and let $\pi$ be an automorphism of $\fc$ of order at most $2$. Then
    
    \begin{itemize}
    \item the operator    \[\sqrt{-1}^{\dim((\fa)_{\overline{0}}/(\fc)_{\overline{0}})}\left[\fZ_{\fc\sto\fa}\right]\langle \frac{-w_\rho}{2} \rangle\]
    is orthogonal with respect to Ext-pairing:
    \[\left( \sqrt{-1}^{\dim((\fa)_{\overline{0}}/(\fc)_{\overline{0}})}\left[\fZ_{\fc\sto\fa}\right]\langle \frac{-w_\rho}{2} \rangle\ttt,\ttt \right)_{\Tau}=\left( \ttt,\sqrt{-1}^{\dim((\fa)_{\overline{0}}/(\fc)_{\overline{0}})}\left[\fZ_{\fc\sto\fa}\right]\langle \frac{-w_\rho}{2} \rangle\ttt \right)_{\Tau}.\]
    \item 
    the operator \[\sqrt{-1}^{\dim((\fa)_{\overline{0}}/(\fc)_{\overline{0}})}\left[\fM_{\fa\sfrom{\pi}\fc}\right]\]
    is orthogonal with respect to the Ext-pairing:
    \[\left(\sqrt{-1}^{\dim((\fa)_{\overline{0}}/(\fc)_{\overline{0}})}\left[\fM_{\fa\sfrom{\pi}\fc}\right]\ttt, \ttt\right)_{\Tau}=\left( \ttt,\sqrt{-1}^{\dim((\fa)_{\overline{0}}/(\fc)_{\overline{0}})}\left[\fM_{\fa\sfrom{\pi}\fc}\right]\ttt\right)_{\Tau}.\]
    \end{itemize}
\end{corollary}

\subsection{Computation of the Ext pairing}
Let $\fg$ be a Cartan decomposable Lie superalgebra. Note that each $\Tau$-graded component may be decomposed into the weight spaces. Therefore each odd root space $\fg^{\gamma}$ can be decomposed into the direct sum $\fg^{\gamma}:=\bigoplus_{\underline w \in \tau}\fg^{\gamma,\underline w}$. We denote the following product:
\[\Delta_{\fg}:=\Lambda({\U(\fg)})=\frac{\prod_{\gamma \in \Phi_{\overline 0}}{(1-X^\gamma)^{\dim \fg_{\overline 0}^{\gamma}}}}{\prod_{\gamma \in \Phi_{\overline 1}}{(1-t^{\underline w}X^\gamma)^{\dim \fg_{\overline 1}^{\gamma,\underline w}}}}.\]
The following Proposition is standard; see, for example, \cite{Khoroshkin-2013, KKhM}.
\begin{lemma}\label{lem:ExtPairingExplicit}
	Let $f \in K_0(\Ofd(\fg))$, $h \in K_0(\Ofd(\fg))$.
	The $\Ext$ pairing on the Grothendieck ring can be expressed in the following form:
		\[(f,h)=(f^\star \Delta_\fg h)_0.\]
\end{lemma}

\subsection{Examples of balanced embeddings}

\begin{example}
\label{ex:BalancedCurrents}
The first example was studied at \cite{KKhM}. Let $\fa^{red}=\fsl_2$, $\fa=\fc \oplus \Bbbk f \oplus \Bbbk f \xi$, where $\xi$ is the odd variable of $\Tau$ degree $w$ and $f$ is an $-\alpha$ root vector. Then $\fc \hookrightarrow \fa$ is balanced inclusion and
\[[\Res^{\fa}_{\fc}\Lind^{\fa}_{\fc}]=(1-X^{-\alpha})^{-1}(1-X^{-\alpha}s_{\alpha})(1-tX^{-\alpha}).\]

\begin{figure}[ht]
	\centering
	\begin{tikzpicture}[x=1cm,y=1.3cm,scale=0.8]
		\draw[ambient box] (-2.7,-0.95) rectangle (2.7,1.9);
		\draw[inclusion box] (-0.45,-0.75) rectangle (2.45,1.7);
		\foreach \x in {-3,...,3}{
			\foreach \y in {0,1}{
				\node[lattice point] at (\x,\y) {};
			}
		}
		\foreach \x/\w in {-3/-3\varpi,-2/-\alpha,-1/-\varpi,0/0,1/\varpi,2/\alpha,3/3\varpi}{
			\node[weight label] at (\x,-1.25) {$\w$};
		}
		\node[even vertex, label=above:$f$] at (-2,0) {};
		\node[even vertex, label=above:$h$] at (0,0) {};
		\node[even vertex, label=above:$e$] at (2,0) {};
		\node[odd one, label={[text=oddrootone]above:$f\xi$}] at (-2,1) {};
		\node[odd one, label={[text=oddrootone]above:$h\xi$}] at (0,1) {};
		\node[odd one, label={[text=oddrootone]above:$e\xi$}] at (2,1) {};
		\node[ambient label] at (-1,-0.45) {$\fa$};
		\node[box label] at (1,-0.45) {$\fc$};
	\end{tikzpicture}
	\caption{The weights of the embedding $\fc=(\fh\oplus\fn^+)\otimes\Bbbk[\xi]\subset\fa=\fsl_2\otimes\Bbbk[\xi]$ of Example~\ref{ex:BalancedCurrents}, where $e,h,f$ is the standard basis of $\fsl_2$. The horizontal coordinate is the weight, and the vertical coordinate is the $\Tau$-degree, i.e. the degree in $\xi$. The gray dots form the lattice $P\times\Tau$, where $P=\mathbb Z\varpi$ and $\alpha=2\varpi$. The even basis elements are black, and the odd ones are red.}\label{fig:SupercurrentsSl2}
\end{figure}
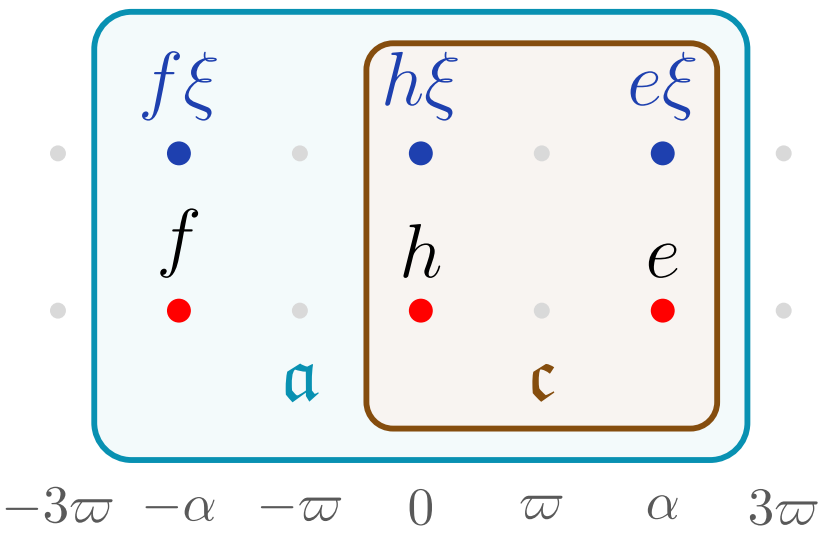

More generally, if $\fa=\fa \oplus \mathfrak{r}\oplus \mathfrak{r}\xi$, where $\mathfrak{r}$ is even space and $\xi$ is an odd variable of $\Tau$ degree $w$ then the inclusion is balanced.
\end{example}

\begin{example}
\label{ex:CveeC1}
Another example leads to the Hecke algebra of type $C^\vee C_1$. Let again $\fa^{red}=\fsl_2$, $\fa=\fc \oplus \Bbbk f \oplus \Bbbk v_1^{-}\oplus \Bbbk v_2^{-}$, where $v_i^-$ have weight $-\alpha$, $\Tau$ degree $w_i$ and $f$ is an $-2\alpha$ root vector. Then $\fc \hookrightarrow \fa$ is balanced inclusion and
\[[\Res^{\fa}_{\fc}\Lind^{\fa}_{\fc}]=(1-X^{-2\alpha})^{-1}(1-X^{-2\alpha}s_{\alpha})(1-t_1X^{-\alpha})(1-t_2X^{-\alpha}).\]

\end{example}

    All the previous examples satisfy $\dim{\fa_{\overline 0}/\fc_{\overline 0}}=1$. The next example does not satisfy this property.
\begin{example}\label{ex:D12red}
    Consider the Lie superalgebra $\fa=D(1|2,red)$ from \cite{AMS}. Then for any $i,j \in \{1,2,3\}$ the embedding $\fp_{ij}\hookrightarrow \fa$ is minimal balanced. Essentially this example is expressed in the following picture:

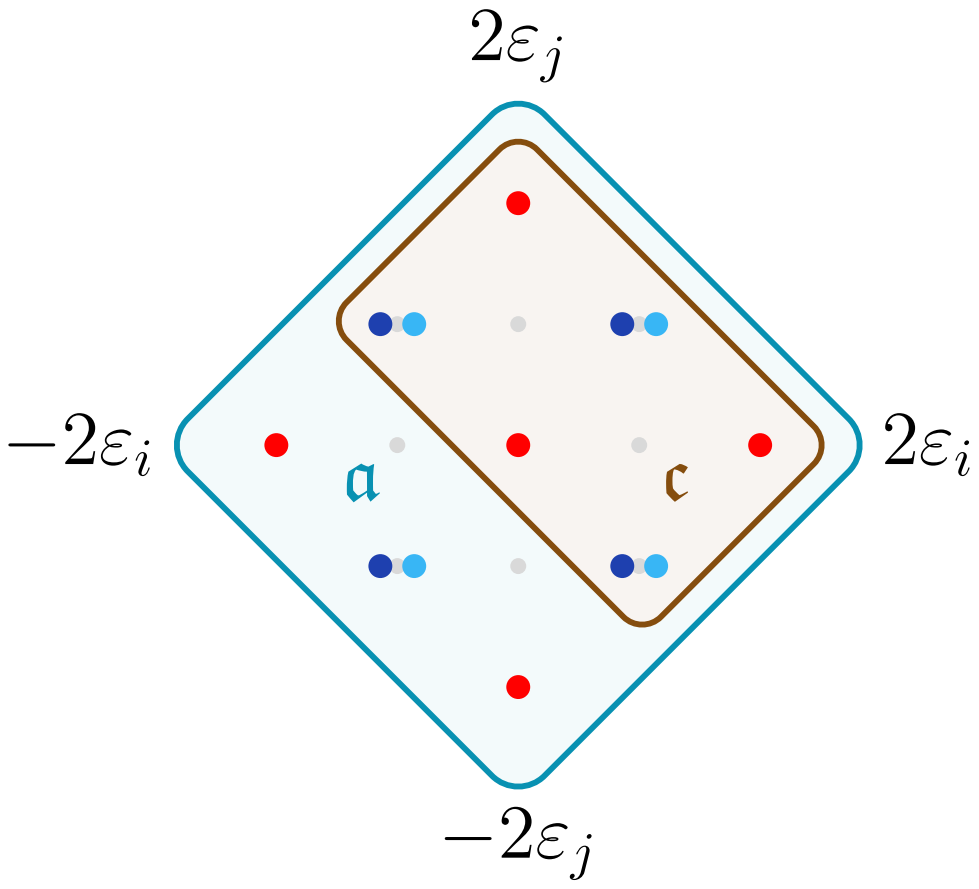
\begin{figure}[ht]
	\centering
	\begin{tikzpicture}[x=0.8cm,y=0.8cm]
		\begin{scope}[rotate=45]
			\draw[ambient box] (-2.086,-2.086) rectangle (2.086,2.086);
			\draw[inclusion box] (1.838,1.838) rectangle (-0.389,-1.838);
		\end{scope}
		\foreach \x in {-2,...,2}{
			\foreach \y in {-2,...,2}{
				\pgfmathtruncatemacro{\d}{abs(\x)+abs(\y)}
				\ifnum\d<3 \node[lattice point] at (\x,\y) {};\fi
			}
		}
        \node[even vertex] at (0,0) {};
		\node[even vertex] at (2,0) {};
		\node[even vertex] at (0,2) {};
		\node[even vertex] at (-2,0) {};
		\node[even vertex] at (0,-2) {};
		\node[anchor=west, inner sep=1pt, font=\Large] at (2.95,0) {$2\varepsilon_i$};
		\node[anchor=south, inner sep=1pt, font=\Large] at (0,2.95) {$2\varepsilon_j$};
		\node[anchor=east, inner sep=1pt, font=\Large] at (-2.95,0) {$-2\varepsilon_i$};
		\node[anchor=north, inner sep=1pt, font=\Large] at (0,-2.95) {$-2\varepsilon_j$};
		\foreach \x/\y in {1/1,1/-1,-1/1,-1/-1}{
			\node[odd one] at (\x-0.14,\y) {};
			\node[odd two] at (\x+0.14,\y) {};
		}
		\node[ambient label] at (-1.3,-0.3) {$\fa$};
		\node[box label] at (1.3,-0.3) {$\fc$};
	\end{tikzpicture}
	\caption{The weights of the embedding $\fp_{ij}\hookrightarrow\fa$ of Example~\ref{ex:D12red} in the coordinates $\varepsilon_i,\varepsilon_j$. The black vertices are the even root vectors, of weights $\pm2\varepsilon_i$ and $\pm2\varepsilon_j$. Every odd weight $\pm\varepsilon_i\pm\varepsilon_j$ has multiplicity two, and the two odd vectors of the same weight are drawn side by side. The gray dots are the points of the lattice $\mathbb Z\varepsilon_i\oplus\mathbb Z\varepsilon_j$ in the convex hull of the weights of $\fa$.}\label{fig:D12red}
\end{figure}

    This example admits the following higher-dimensional analogue. Let $\fa_{\overline 0}:=\bigoplus_{i=1}^k \fsl_2^i$, $\fa_{\overline 1}:=\Bbbk^2 \otimes \bigotimes_{i=1}^k V_{\varepsilon_i}$, $\fc_{\overline 0}:=\bigoplus_{i=1}^k \fb^i$. $\fc_{\overline 1}$ is codimension $2$ Borel subalgebra submodule spanned by all the weight vectors except for the lowest weight vectors, i.e. two vectors of the weight $-\sum_{i=0}^k \varepsilon_k$. Then the embedding $\fc\hookrightarrow \fa$ is minimal balanced embedding.

    \[[\Res^{\fa}_{\fc}\Lind^{\fa}_{\fc}]=\left(\prod_{i=1}^k(1-X_i^{-2\alpha})^{-1}(1-X_i^{-2\alpha}s_{\alpha})\right)\left(1-t_1\prod_{i=1}^kX_i^{-1}\right)\left(1-t_2\prod_{i=1}^kX_i^{-1}\right).\]
\end{example}

\begin{example}
    Let $\fg$ be a finite-dimensional Lie algebra. Consider a pair of embedded parabolic subalgebras $\fp_1 \subset \fp_2 \subset \fg$. Let $\xi$ be an odd variable. Let $\fa:=\fp_2 \otimes \Bbbk[\xi]$, $\fc:=\fp_1 \otimes \Bbbk[\xi]$ be odd current algebras. Then the embedding $\fc \hookrightarrow \fa$ is balanced. In general, this embedding is not minimal.
\end{example}

The series of non-trivial balanced inclusions will be constructed in Section \ref{sec:DegeneratedGL}.

\section{Categorical definition of Hecke algebras}\label{sec:HeckeAlgebras}
In this section we show that a family of balanced embeddings defines a family of endofunctors whose classes in the Grothendieck group generate (double) affine Hecke algebras. We consider two settings.
\begin{itemize}
	\item One smaller Lie superalgebra $\fc$ is embedded into several bigger ones $\fa_0,\dots,\fa_n$. The Hecke functors of all these embeddings act on the same category $D^b(\Ofd(\fc))$, and together with the tensor products by one-dimensional modules they define the \emph{balanced affine Hecke algebras}, see~\S\ref{ssec:AffineHecke}.
	\item Several bigger Lie superalgebras $\fp_0,\dots,\fp_m$ have pairwise intersections such that the embeddings $\fp_i\cap\fp_j\hookrightarrow\fp_i$ are balanced. Restricting to these intersections and inducing back, we get endofunctors of $D^b(\Ofd(\fp_0))$, which define the \emph{spherical (double) affine Hecke algebras}, see~\S\ref{ssec:SphericalHecke}.
\end{itemize}
The examples are collected in~\S\ref{ssec:HeckeExamples}. They include the affine and the double affine Hecke algebras of reduced root systems with equal parameters, the double affine Hecke algebras of type $C^\vee C_n$, and the genus two generalization of the spherical double affine Hecke algebra.

In this section, unlike the rest of the paper, $\fg$ denotes the \emph{ambient} Lie superalgebra, which contains all the other Lie superalgebras under consideration. We start with a \emph{parabolic embedding} $\fc\hookrightarrow\fg$ of $\Tau$-graded Cartan-decomposable Lie superalgebras. By this we mean that the embedding is homogeneous, that $\fh_{\fc}=\fh_{\fg}=:\fh$, and that $\fc$ contains the Borel subalgebra $\fh\oplus\fn^+_{\fg}$ of $\fg^{\mathrm{red}}$. In order to cover the double affine Hecke algebras, we relax the finiteness conditions of Section~\ref{sec:LieSuperalgebras} for the ambient algebra: the quotient $\fg/\fc$ may be infinite-dimensional, and $\fg^{\mathrm{red}}$ may be an affine Lie algebra with its standard triangular decomposition. By an \emph{affine Lie algebra} we mean the Lie algebra
\begin{equation}\label{eq:AffineLieAlgebra}
	\widehat{\fs}:=\fs[z,z^{-1}]\oplus\Bbbk c\oplus\Bbbk d,\qquad [xz^k,yz^l]=[x,y]z^{k+l}+k\delta_{k,-l}(x,y)\,c,\qquad [d,xz^k]=k\,xz^k,
\end{equation}
where $\fs$ is a semisimple Lie algebra with a nondegenerate invariant scalar product $(-,-)$ and $c$ is central, or a twisted version of this algebra. If $\fs$ is simple, then $\widehat{\fs}$ is the usual untwisted affine Kac--Moody Lie algebra. If $\fs$ is not simple, then we still add only one central element $c$ and only one derivation $d$. In the affine case we consider only the modules of level zero, i.e. those annihilated by $c$. Their weights have the form $\beta+k\delta$, where $\beta$ is an integral weight of $\fs$ and $\delta$ is the weight that vanishes on $c$ and on the Cartan subalgebra of $\fs$ and satisfies $\delta(d)=1$. In this case $P$ denotes the lattice of all such weights with $k\in\frac1N\mathbb Z$, where the positive integer $N$ is fixed and sufficiently divisible, and we set $q:=X^{\delta}$.

The only role of the ambient algebra is to keep the intermediate Lie superalgebras $\fc\subset\fa\subset\fg$ together. All the intermediate Lie superalgebras considered below are Cartan-decomposable in the sense of Definition~\ref{def:AKMSLiesuperalbegra}, the embeddings between them are balanced, and all the functors are defined in terms of these embeddings.

\subsection{Balanced affine Hecke algebras}\label{ssec:AffineHecke}
\begin{definition}\label{def:HeckeFamily}
	Let $\fc\hookrightarrow\fg$ be a parabolic embedding of Cartan-decomposable Lie superalgebras. A collection of intermediate Lie superalgebras
	\[\fc\subset\fa_i\subset\fg,\qquad i=0,\dots,n,\]
	is called a \emph{balanced Hecke-type family} if for every $i$ the embedding $\fc\hookrightarrow\fa_i$ is minimal balanced (Definition~\ref{def:MinimalBalanced}) and $d_i:=\dim(\fa_i)_{\overline0}/\fc_{\overline0}\geq1$.
\end{definition}
\begin{remark}\label{rem:HeckeTypeSubmodule}
	Balanced Hecke-type families usually arise as follows. Let $\fg_{\overline0}$ be a semisimple or an affine Lie algebra with a Borel subalgebra $\fb$ and the minimal parabolic subalgebras $\fp_{\alpha_i}\supset\fb$, let $\fg=\fg_{\overline0}\ltimes\fg_{\overline1}$ with $[\fg_{\overline1},\fg_{\overline1}]=0$, and let $\fc_{\overline1}\subset\fg_{\overline1}$ be a $\fb$-submodule. Then
	\[\fc:=\fb\ltimes\fc_{\overline1},\qquad \fa_i:=\fp_{\alpha_i}\ltimes\bigl(\U(\fp_{\alpha_i})\,\fc_{\overline1}\bigr)\]
	are Lie subsuperalgebras of $\fg$ with $\dim(\fa_i)_{\overline0}/\fc_{\overline0}=1$. Thus one looks for the $\fb$-submodules $\fc_{\overline1}\subset\fg_{\overline1}$ for which all the embeddings $\fc\hookrightarrow\fa_i$ are minimal balanced.
\end{remark}

Let $\fa_0,\dots,\fa_n$ be a balanced Hecke-type family. The embeddings $\fc\hookrightarrow\fa_i$ define the functors of~\S\ref{ssec:HeckeFunctors}, which we denote by
\[\fZ_i:=\fZ_{\fc\sto\fa_i},\qquad \fT_i:=\fT_{\fc\sto\fa_i},\qquad \fT_i^*:=\fT^*_{\fc\sto\fa_i}.\]
All of them are endofunctors of the same category $D^b(\Ofd(\fc))$. From now on we denote by $\underline w_i\in\Tau$ the $\Tau$-degree of the top exterior power of $(\fa_i)_{\overline1}/\fc_{\overline1}$, i.e. the element $\underline w$ of~\S\ref{ssec:OddInduction} for the embedding $\fc\hookrightarrow\fa_i$, and not the degree of an individual odd vector.

The same category carries one more family of endofunctors. Let $P_{\fc}\subset P$ be the sublattice of the weights $\lambda$ such that $\sh{\lambda,\beta^\vee}=0$ for all the roots $\beta$ of $\fc^{\mathrm{red}}$; in particular, $P_{\fc}=P$ if $\fc^{\mathrm{red}}=\fh$. For $\lambda\in P_{\fc}$ let $\Bbbk_\lambda$ be the one-dimensional $\fc$-module of weight $\lambda$ and of $\Tau$-degree $0$, and let
\[X^\lambda:=\Bbbk_\lambda\otimes-\colon D^b(\Ofd(\fc))\rightarrow D^b(\Ofd(\fc))\]
be the functor of the tensor product with $\Bbbk_\lambda$. Clearly, $X^\lambda\circ X^\mu\simeq X^{\lambda+\mu}$, so $X^\lambda$ is an autoequivalence with the inverse $X^{-\lambda}$.

\begin{definition}\label{def:AffineHeckeType}
	Let $\fa_0,\dots,\fa_n$ be a balanced Hecke-type family for a parabolic embedding $\fc\hookrightarrow\fg$. The endofunctors of $D^b(\Ofd(\fc))$ obtained by compositions and direct sums from the functors $\fT_i$, $\fT_i^*$, $0\leq i\leq n$, the functors $X^\lambda$, $\lambda\in P_{\fc}$, and the shifts $\sh{\underline\tau}$ and $[1]$ form the \emph{affine Hecke-type subalgebra of endofunctors}. Its image in the Grothendieck group, i.e. the $\mathbb Z[\Tau]$-subalgebra
	\[\mathcal H(\fg;\fa_0,\dots,\fa_n;\fc)\subset\operatorname{End}_{\mathbb Z[\Tau]}\bigl(K_0(\Ofd(\fc))\bigr)\]
	generated by the operators $[\fT_i]$, $[\fT_i^*]$ and $[X^\lambda]$, is called the \emph{balanced affine Hecke algebra}. If $\fg_{\overline0}$ is an affine Lie algebra, then it is called the \emph{balanced double affine Hecke algebra}.
\end{definition}

Let us describe the action of this algebra on characters. Let $W_{\fc}$ be the Weyl group of $\fc^{\mathrm{red}}$. By~\S\ref{ssec:CategoriesOfRepresentations}, the character map identifies $K_0(\Ofd(\fc))$ with the ring $\mathbb Z[P]^{W_{\fc}}[\Tau]$, and $[X^\lambda]$ is the operator of multiplication by $X^\lambda$. The operators $[\fT_i]=[\fZ_i]-1$ are described by the following version of the Weyl character formula, which holds for all embeddings.

\begin{proposition}\label{prop:WeylFormula}
	Let $\fc\hookrightarrow\fa$ be an embedding as in Section~\ref{sec:Balanced}, not necessarily balanced. Let $W_{\fc}\subset W_{\fa}$ be the Weyl groups and $\Phi^+_{\fc}\subset\Phi^+_{\fa}$ the sets of positive roots of $\fc^{\mathrm{red}}\subset\fa^{\mathrm{red}}$, and let
	\[\varphi_{\fc\sto\fa}:=\ch\Lambda(\fa_{\overline1}/\fc_{\overline1})\]
	be the product of the factors $1+t^{\underline\tau}X^{\gamma}$ over the weights $\gamma$ of $\fa_{\overline1}/\fc_{\overline1}$, where $\underline\tau$ is the $\Tau$-degree of the corresponding weight vector. Then for every $f\in\mathbb Z[P]^{W_{\fc}}[\Tau]$
	\begin{equation}\label{eq:WeylFormula}
		[\Lind^{\fa}_{\fc}]\,f=\sum_{u\in W_{\fa}/W_{\fc}}u\left(\frac{\varphi_{\fc\sto\fa}\,f}{\prod_{\alpha\in\Phi^+_{\fa}\setminus\Phi^+_{\fc}}(1-X^{-\alpha})}\right).
	\end{equation}
\end{proposition}
\begin{proof}
	Both sides are linear over $\mathbb Z[\Tau]$, so we may assume that $f=\ch L_{\fc}(\lambda)$ for a dominant weight $\lambda$ of $\fc^{\mathrm{red}}$. The function $\varphi_{\fc\sto\fa}$ and the denominator in~\eqref{eq:WeylFormula} are $W_{\fc}$-invariant. Hence, substituting the Weyl character formula $f=\sum_{v\in W_{\fc}}v\bigl(X^\lambda\prod_{\alpha\in\Phi^+_{\fc}}(1-X^{-\alpha})^{-1}\bigr)$, we see that the right-hand side of~\eqref{eq:WeylFormula} is equal to
	\[\sum_{w\in W_{\fa}}w\left(\frac{X^\lambda\,\varphi_{\fc\sto\fa}}{\prod_{\alpha\in\Phi^+_{\fa}}(1-X^{-\alpha})}\right)=\sum_{I}t^{\underline w_I}\chi_{\lambda+\lambda_I},\]
	and this is the class of $\Lind^{\fa}_{\fc}(L_{\fc}(\lambda))$ by Lemma~\ref{lem:InductionOfSimple}.
\end{proof}
The restriction does not change the characters, so $[\fZ_{\fc\sto\fa}]$ is given by the same formula. In particular, if $\dim\fa_{\overline0}/\fc_{\overline0}=1$ and $-\alpha$ is the weight of $\fa_{\overline0}/\fc_{\overline0}$, then
\begin{equation}\label{eq:RankOneZuckerman}
	[\fZ_{\fc\sto\fa}]=(1-X^{-\alpha})^{-1}(1-X^{-\alpha}s_\alpha)\,\varphi_{\fc\sto\fa},
\end{equation}
where $s_\alpha$ is the reflection corresponding to the root $\alpha$.

\begin{theorem}\label{thm:HeckeRelations}
	Let $\fa_0,\dots,\fa_n$ be a balanced Hecke-type family. The following relations hold in the balanced affine Hecke algebra $\mathcal H(\fg;\fa_0,\dots,\fa_n;\fc)$ for all $0\leq i\leq n$ and $\lambda,\mu\in P_{\fc}$.
	\begin{enumerate}
		\item $[\fT_i][\fT_i^*]=[\fT_i^*][\fT_i]=1$.
		\item $\bigl([\fT_i]+1\bigr)\bigl([\fT_i]-(-1)^{d_i}t^{\underline w_i}\bigr)=0$; in particular, $\bigl([\fT_i]+1\bigr)\bigl([\fT_i]+t^{\underline w_i}\bigr)=0$ if $d_i=1$.
		\item $[X^\lambda][X^\mu]=[X^{\lambda+\mu}]$, and $[\fT_i][X^\lambda]=[X^\lambda][\fT_i]$ if $\sh{\lambda,\beta^\vee}=0$ for all the roots $\beta$ of $\fa_i^{\mathrm{red}}$.
		\item Let $d_i=1$, let $-\alpha_i$ be the weight of $(\fa_i)_{\overline0}/\fc_{\overline0}$, let $s_i$ be the reflection corresponding to the root $\alpha_i$, and let $\varphi_i:=\varphi_{\fc\sto\fa_i}$. Then
		\[\bigl([\fT_i]+1\bigr)[X^\lambda]-[X^{s_i\lambda}]\bigl([\fT_i]+1\bigr)=\frac{X^\lambda-X^{s_i\lambda}}{1-X^{-\alpha_i}}\,\varphi_i.\]
		In particular, if $\sh{\lambda,\alpha_i^\vee}=1$, then the right-hand side is $X^\lambda\varphi_i$.

		\item The operators $[\fT_i]$ and $[X^\lambda]$ are unitary with respect to the graded $\Ext$-pairing (Definition ~\ref{def:GradedExtPairing}), whenever it is well defined:
		\[\sh{[\fT_i]f,g}_{\Tau}=\sh{f,[\fT_i]^{-1}g}_{\Tau},\qquad \sh{[X^\lambda]f,g}_{\Tau}=\sh{f,[X^{-\lambda}]g}_{\Tau}.\]
	\end{enumerate}
	The relations~(1)--(3) follow from the isomorphisms of functors
	\begin{equation}\label{eq:HeckeFunctorRelations}
		\fT_i\circ\fT_i^*\simeq\Id\simeq\fT_i^*\circ\fT_i,\qquad \fZ_i\circ\fZ_i\simeq\fZ_i\oplus\fZ_i\sh{\underline w_i}[d_i],\qquad \fT_i\circ X^\lambda\simeq X^\lambda\circ\fT_i,
	\end{equation}
	where in the last one $\lambda$ is as in~(3).
\end{theorem}
\begin{proof}
	First, let us show the isomorphisms~\eqref{eq:HeckeFunctorRelations}. The first one is Corollary~\ref{cor:HeckeInvertible}. By Proposition~\ref{prop:BalancedSerreDuality}, $\Rcoind^{\fa_i}_{\fc}\simeq\Lind^{\fa_i}_{\fc}\circ\sh{-\underline w_i}[-d_i]$. We substitute this into the isomorphism $\Rcoind\circ\Res\circ\Lind\simeq\Rcoind\oplus\Lind$ of Theorem~\ref{thm:Spherical}, shift it by $\sh{\underline w_i}[d_i]$ and apply $\Res^{\fa_i}_{\fc}$; this gives the second isomorphism. On the Grothendieck group it reads $[\fZ_i]^2=(1+(-1)^{d_i}t^{\underline w_i})[\fZ_i]$, and the relation~(2) follows, since $[\fZ_i]=[\fT_i]+1$. Under the assumption of~(3) the module $\Bbbk_\lambda$ is the restriction of a one-dimensional $\fa_i$-module. Hence, by Lemma~\ref{lem:commutationRestriction}, tensoring with $\Bbbk_\lambda$ commutes with $\Res\circ\widetilde\Ind$ and is compatible with the unit $\eta$, so it commutes with $\fK_{\fc\sto\fa_i}$ and preserves the class $\mathfrak A^-_\eta$ of Lemma~\ref{lem:HeckeAdapted}. Therefore it commutes with the derived functor $\fT_i$.

	Second, let us show~(4). By~\eqref{eq:RankOneZuckerman}, $[\fT_i]+1=[\fZ_i]$ sends $f$ to $(1-X^{-\alpha_i})^{-1}\bigl(\varphi_if-X^{-\alpha_i}s_i(\varphi_if)\bigr)$. Replacing $f$ by $X^\lambda f$ and subtracting $X^{s_i\lambda}[\fZ_i]f$, we see that the terms with $s_i(\varphi_if)$ cancel, and the remaining terms give the right-hand side.

	Finally, (5) follows from~(1), from the adjunction of $\fT_i$ and $\fT_i^*$ in Proposition~\ref{prop:HeckeTriangles}(2), and from the fact that $X^{-\lambda}$ is right adjoint to $X^\lambda$.
\end{proof}

\begin{remark}\label{rem:HeckeParameters}
	Assume that $d_i=1$; then the root $\alpha_i$ is orthogonal to the roots of $\fc^{\mathrm{red}}$. If $(\fa_i)_{\overline1}/\fc_{\overline1}$ has only one weight, then it is equal to $-\alpha_i$. Suppose that there are several weights, counted with multiplicities. By the minimality, the weight $\gamma+\rho_{\bar{0}}$, where $\rho_{\bar{0}}$ is the Weyl vector of $\fa_i^{\mathrm{red}}$, is singular for each of these weights $\gamma$. If $\gamma$ is dominant for $\fc^{\mathrm{red}}$, this means that $\sh{\gamma,\alpha_i^\vee}=-1$. Since the set of the weights is $W_{\fc}$-invariant, we get $\sh{\gamma,\alpha_i^\vee}=-1$ for all of them, and since their sum is $-\alpha_i$, there are exactly two weights. Hence there are only two possibilities:
	\[\varphi_i=1+t^{\underline w_i}X^{-\alpha_i}\qquad\text{or}\qquad \varphi_i=\bigl(1+t^{\underline w'_i}X^{\gamma_i}\bigr)\bigl(1+t^{\underline w''_i}X^{-\alpha_i-\gamma_i}\bigr),\quad \sh{\gamma_i,\alpha_i^\vee}=-1,\quad \underline w'_i+\underline w''_i=\underline w_i.\]
	In the first case $[\fT_i]$ is the Demazure--Lusztig operator with the parameter $-t^{\underline w_i}$, and~(4) is the Bernstein--Lusztig relation of the affine Hecke algebra~\cite{Lusztig-1989}. The second case with $\gamma_i=-\frac12\alpha_i$ leads to the Hecke algebras of type $C^\vee C$, see Example~\ref{ex:CveeCn}, and in Section~\ref{sec:DegeneratedGL} the weights $\gamma_i$ and $-\alpha_i-\gamma_i$ are different. If $d_i=1$ for all $i$, and $\gamma_i\in P_{\fc}$ in the second case (this holds automatically if $\fc^{\mathrm{red}}=\fh$), then the relation~(4) allows one to move all the operators $[X^\lambda]$ to the left, so the algebra $\mathcal H(\fg;\fa_0,\dots,\fa_n;\fc)$ is spanned over $\mathbb Z[\Tau]$ by the products $[X^\lambda][\fT_{i_1}]\cdots[\fT_{i_k}]$. In general $d_i$ can be arbitrary: for the last embedding of Example~\ref{ex:D12red}, with $\fa_{\overline0}=\bigoplus_{i=1}^k\fsl_2^i$, the quadratic relation is $\bigl([\fT]+1\bigr)\bigl([\fT]-(-1)^kt_1t_2\bigr)=0$.
\end{remark}

\begin{remark}\label{rem:BraidRelations}
	Theorem~\ref{thm:HeckeRelations} contains no relations between $[\fT_i]$ and $[\fT_j]$ with $i\neq j$, and we do not claim that the braid relations hold for an arbitrary balanced Hecke-type family. They hold in the examples of~\S\ref{ssec:HeckeExamples}, where $[\fT_i]$ are the well-known operators of the polynomial representation. For the Lie superalgebras of supercurrents, except for type $G_2$, the braid relations are lifted to isomorphisms of functors in~\cite{KKhM}.
\end{remark}

\begin{remark}\label{rem:DiagramAutomorphisms}
	By a \emph{diagram automorphism} we mean an automorphism $\pi$ of $\fg$ which preserves $\fc$, $\fh$, the lattice $P$ and the $\Tau$-grading. For an intermediate Lie superalgebra $\fa$ and $M\in\Ofd(\fa)$ let $\pi(M)\in\Ofd(\pi(\fa))$ be the same vector space, on which $y\in\pi(\fa)$ acts as $\pi^{-1}(y)$ acts on $M$. This defines an equivalence
	\[\pi\colon D^b(\Ofd(\fa))\rightarrow D^b(\Ofd(\pi(\fa))),\]
	which commutes with the restriction and with the derived (co)induction, and which acts on characters by $[\pi]X^\lambda=X^{\pi(\lambda)}$, where $\pi(\lambda):=\lambda\circ\pi^{-1}$. If a group $\Omega$ of diagram automorphisms permutes the members of a balanced Hecke-type family, $\pi(\fa_i)=\fa_{\pi(i)}$, then
	\[\pi\circ\fT_i\circ\pi^{-1}\simeq\fT_{\pi(i)},\qquad \pi\circ X^\lambda\circ\pi^{-1}\simeq X^{\pi(\lambda)},\qquad \pi\in\Omega,\]
	and one can add the operators $[\pi]$ to the generators of the algebra $\mathcal H(\fg;\fa_0,\dots,\fa_n;\fc)$. We call the resulting algebra the \emph{extended} balanced (double) affine Hecke algebra.
\end{remark}

\subsection{Balanced spherical (double) affine Hecke algebras}\label{ssec:SphericalHecke}
\begin{definition}\label{def:SphericalFamily}
	Let $\fc\hookrightarrow\fg$ be a parabolic embedding. A collection of intermediate Lie superalgebras
	\[\fc\subset\fp_i\subset\fg,\qquad i=0,\dots,m,\]
	is called a \emph{spherical family} if the parabolic embeddings $\fp_0\cap\fp_i\hookrightarrow\fp_0$ are balanced for all $i> 0$.
\end{definition}
The word ``spherical'' refers here to the spherical subalgebras of Hecke algebras, see Remark~\ref{rem:SphericalIdempotent} below, and not to the spherical functors of~\S\ref{ssec:Spherical}; in particular, the embeddings $\fp_i\cap\fp_j\hookrightarrow\fp_i$ need not be minimal. For $i\neq j$ we set
\[d_{ji}:=\dim(\fp_i)_{\overline0}/(\fp_i\cap\fp_j)_{\overline0},\]
and we denote by $\underline w_{ji}\in\Tau$ the $\Tau$-degree of the top exterior power of $(\fp_i)_{\overline1}/(\fp_i\cap\fp_j)_{\overline1}$. We fix the member $\fp_0$ of a spherical family and consider the following endofunctors of the category $D^b(\Ofd(\fp_0))$.

\begin{definition}\label{def:MacdonaldFunctors}
	Let $\fp_0,\dots,\fp_m$ be a spherical family. The \emph{Macdonald functors} are the following endofunctors of $D^b(\Ofd(\fp_0))$:
	\begin{itemize}
		\item for every $i=1,\dots,m$ the composition
		\[\fM_{0\sfrom{}i}:=\Lind^{\fp_0}_{\fp_0\cap\fp_i}\circ\Res^{\fp_i}_{\fp_0\cap\fp_i}\circ\Lind^{\fp_i}_{\fp_0\cap\fp_i}\circ\Res^{\fp_0}_{\fp_0\cap\fp_i};\]
		\item for every diagram automorphism $\pi$ (Remark~\ref{rem:DiagramAutomorphisms}) such that $\pi(\fp_0)=\fp_i$, $i\neq0$, the composition
		\[\fM_{0\sfrom{\pi}i}:=\Lind^{\fp_0}_{\fp_0\cap\fp_i}\circ\Res^{\fp_i}_{\fp_0\cap\fp_i}\circ\pi.\]
	\end{itemize}
\end{definition}
If $\pi^2=\Id$, then $\pi$ preserves $\fp_0\cap\fp_i$, and $\fM_{0\sfrom{\pi}i}\simeq\Lind^{\fp_0}_{\fp_0\cap\fp_i}\circ\pi\circ\Res^{\fp_0}_{\fp_0\cap\fp_i}$.

\begin{definition}\label{def:SphericalHecke}
	Let $\fp_0,\dots,\fp_m$ be a spherical family. The \emph{balanced spherical affine Hecke algebra}
	\[\mathcal H^{\mathrm{sph}}(\fg;\fp_0,\dots,\fp_m)\subset\operatorname{End}_{\mathbb Z[\Tau]}\bigl(K_0(\Ofd(\fp_0))\bigr)\]
	is the $\mathbb Z[\Tau]$-subalgebra generated by the operators $[\fM_{0\sfrom{}i}]$, $1\leq i\leq m$, and $[V\otimes-]$, $V\in\Ofd(\fp_0)$. If $\fg_{\overline0}$ is an affine Lie algebra, then it is called the \emph{balanced spherical double affine Hecke algebra}. If a group $\Omega$ of diagram automorphisms permutes $\fp_0,\dots,\fp_m$, then the \emph{extended} algebra is obtained by adding the generators $[\fM_{0\sfrom{\pi}i}]$ for $\pi\in\Omega$ and $i\neq0$ such that $\pi(\fp_0)=\fp_i$.
\end{definition}
Let $W_0$ be the Weyl group of $\fp_0^{\mathrm{red}}$. Then $K_0(\Ofd(\fp_0))=\mathbb Z[P]^{W_0}[\Tau]$, the operators $[V\otimes-]$ are the multiplications by $W_0$-invariant polynomials, and the operators $[\fM_{0\sfrom{}i}]$ and $[\fM_{0\sfrom{\pi}i}]$ can be computed by Proposition~\ref{prop:WeylFormula}.

\begin{theorem}\label{thm:MacdonaldAdjoint}
	Let $\fp_0,\dots,\fp_m$ be a spherical family.
	\begin{enumerate}
		\item The right adjoint of $\fM_{0\sfrom{}i}$ is isomorphic to $\fM_{0\sfrom{}i}\circ\sh{-\underline w_{0i}-\underline w_{i0}}[-d_{0i}-d_{i0}]$.
		\item Let $\pi$ be a diagram automorphism such that $\pi(\fp_0)=\fp_i$ and $\pi^{-1}(\fp_0)=\fp_j$ with $i,j\neq0$. Then
		\[\fM_{0\sfrom{}i}\simeq\fM_{0\sfrom{\pi}i}\circ\fM_{0\sfrom{\pi^{-1}}j},\]
		and the right adjoint of $\fM_{0\sfrom{\pi}i}$ is isomorphic to $\fM_{0\sfrom{\pi^{-1}}j}\circ\sh{-\underline w_{0i}}[-d_{0i}]$. In particular, if $\pi^2=\Id$, then $\fM_{0\sfrom{}i}\simeq\fM_{0\sfrom{\pi}i}^2$, and the right adjoint of $\fM_{0\sfrom{\pi}i}$ is isomorphic to $\fM_{0\sfrom{\pi}i}\circ\sh{-\underline w_{0i}}[-d_{0i}]$.
	\end{enumerate}
\end{theorem}
\begin{proof}
	Let $\fw:=\fp_0\cap\fp_i$. First, the right adjoint of a composition is the composition of the right adjoints in the opposite order, so the right adjoint of $\fM_{0\sfrom{}i}$ is
	\[\Rcoind^{\fp_0}_{\fw}\circ\Res^{\fp_i}_{\fw}\circ\Rcoind^{\fp_i}_{\fw}\circ\Res^{\fp_0}_{\fw}.\]
	By Proposition~\ref{prop:BalancedSerreDuality} for the embeddings $\fw\hookrightarrow\fp_0$ and $\fw\hookrightarrow\fp_i$ we have $\Rcoind^{\fp_0}_{\fw}\simeq\Lind^{\fp_0}_{\fw}\circ\sh{-\underline w_{i0}}[-d_{i0}]$ and $\Rcoind^{\fp_i}_{\fw}\simeq\Lind^{\fp_i}_{\fw}\circ\sh{-\underline w_{0i}}[-d_{0i}]$, which proves~(1).

	Second, $\pi$ maps $\fp_j$ and $\fp_0\cap\fp_j$ onto $\fp_0$ and $\fw$, and it commutes with the restriction and with the derived induction. Hence
	\[\fM_{0\sfrom{\pi^{-1}}j}=\Lind^{\fp_0}_{\fp_0\cap\fp_j}\circ\Res^{\fp_j}_{\fp_0\cap\fp_j}\circ\pi^{-1}\simeq\pi^{-1}\circ\Lind^{\fp_i}_{\fw}\circ\Res^{\fp_0}_{\fw}.\]
	Composing this functor with $\fM_{0\sfrom{\pi}i}=\Lind^{\fp_0}_{\fw}\circ\Res^{\fp_i}_{\fw}\circ\pi$, we get $\fM_{0\sfrom{}i}$. Finally, the right adjoint of $\fM_{0\sfrom{\pi}i}$ is $\pi^{-1}\circ\Rcoind^{\fp_i}_{\fw}\circ\Res^{\fp_0}_{\fw}$, and Proposition~\ref{prop:BalancedSerreDuality} for the embedding $\fw\hookrightarrow\fp_i$ completes the proof of~(2).
\end{proof}

Thus the Macdonald functors are self-adjoint up to shifts, and on the level of the Grothendieck group these shifts can be removed by a normalization. Let us extend the graded $\Ext$-pairing sesquilinearly to the coefficients in $\mathbb Z[\sqrt{-1}][\tfrac12\Tau]$, i.e. with respect to $t^{\underline\tau}\mapsto t^{-\underline\tau}$ and $\sqrt{-1}\mapsto-\sqrt{-1}$ in the first argument.
\begin{corollary}\label{cor:MacdonaldSelfAdjoint}
	The operators
	\[\sqrt{-1}^{\,d_{0i}+d_{i0}}\,t^{-(\underline w_{0i}+\underline w_{i0})/2}\,[\fM_{0\sfrom{}i}]\qquad\text{and, if}\ \pi^2=\Id,\qquad \sqrt{-1}^{\,d_{0i}}\,t^{-\underline w_{0i}/2}\,[\fM_{0\sfrom{\pi}i}]\]
	are self-adjoint with respect to the graded $\Ext$-pairing $\sh{-,-}_{\Tau}$ on $K_0(\Ofd(\fp_0))$, whenever it is well defined.
\end{corollary}
Note that $d_{0i}+d_{i0}=\dim(\fp_0+\fp_i)_{\overline0}/(\fp_0\cap\fp_i)_{\overline0}$.

\begin{remark}\label{rem:OnlyWeylVector}
	The proof of Theorem~\ref{thm:MacdonaldAdjoint} uses only Proposition~\ref{prop:BalancedSerreDuality}, that is, only the first condition of Definition~\ref{def:BalancedEmbedding}. Hence the Macdonald functors can be defined by the same formulas, and Theorem~\ref{thm:MacdonaldAdjoint} and Corollary~\ref{cor:MacdonaldSelfAdjoint} hold, for every collection $\fp_0,\dots,\fp_m$ such that the relative Weyl vectors of all the embeddings $\fp_i\cap\fp_j\hookrightarrow\fp_i$ vanish. The convex hull condition is responsible for the upper-triangularity of the induction, see Theorem~\ref{thm:UpperTriangular}.
\end{remark}

\begin{remark}\label{rem:SphericalIdempotent}
	The two settings are related as follows. Suppose that the embedding $\fc\hookrightarrow\fp_0$ is balanced. By Theorem~\ref{thm:InductionOfTrivial}(1), the class $\kappa_0:=[\Lind^{\fp_0}_{\fc}(\Bbbk)]$ belongs to $\mathbb Z[\Tau]$, and Lemma~\ref{lem:commutationRestriction} gives $[\fZ_{\fc\sto\fp_0}]^2=\kappa_0[\fZ_{\fc\sto\fp_0}]$. Hence, if $\kappa_0\neq0$, then after inverting $\kappa_0$ we get the idempotent $\mathbf e_0:=\kappa_0^{-1}[\fZ_{\fc\sto\fp_0}]$, which projects $K_0(\Ofd(\fc))=\mathbb Z[P]^{W_{\fc}}[\Tau]$ onto $K_0(\Ofd(\fp_0))=\mathbb Z[P]^{W_0}[\Tau]$. If the embedding $\fc\hookrightarrow\fp_0\cap\fp_i$ is also balanced, and $\kappa_{0i}:=[\Lind^{\fp_0\cap\fp_i}_{\fc}(\Bbbk)]\neq0$, then in the same way
	\[[\fM_{0\sfrom{}i}]=\kappa_0\kappa_{0i}^{-2}\cdot\mathbf e_0\,[\fZ_{\fc\sto\fp_i}]\,\mathbf e_0\qquad\text{on}\quad K_0(\Ofd(\fp_0)).\]
	In Examples~\ref{ex:MacdonaldOperators} and~\ref{ex:Koornwinder} below, $[\fZ_{\fc\sto\fp_i}]$ is the sum of the elements $[\fT_w]:=[\fT_{i_1}]\cdots[\fT_{i_\ell}]$ over the elements $w=s_{i_1}\cdots s_{i_\ell}$ (reduced decompositions) of the Weyl group of $\fp_i^{\mathrm{red}}$. Hence, after inverting $\kappa_0$ and $\kappa_{0i}$, the operator $[\fM_{0\sfrom{}i}]$ belongs to the spherical subalgebra $\mathbf e_0\mathcal H\mathbf e_0$ of the double affine Hecke algebra $\mathcal H$. This explains the name.
\end{remark}

\subsection{Examples}\label{ssec:HeckeExamples}
In this subsection we state the main examples and omit the proofs. In all the examples the intermediate Lie superalgebras are given by the following construction. Let $\alpha_0,\dots,\alpha_n$ be linearly independent weights such that every weight of $\fg$ is a linear combination of them with rational coefficients. For a subset $J\subset\{0,\dots,n\}$ let $\fq_J\subset\fg$ be the span of all the weight vectors whose weights $\sum_{i=0}^na_i\alpha_i$ satisfy the condition
\begin{equation}\label{eq:ParabolicSubalgebras}
	a_i\geq0\qquad\text{for all}\quad i\in\{0,\dots,n\}\setminus J.
\end{equation}
Clearly, $\fq_J$ is a Lie subsuperalgebra of $\fg$, and $\fq_J\cap\fq_{J'}=\fq_{J\cap J'}$. We set
\begin{equation}\label{eq:StandardFamilies}
	\fc:=\fq_{\emptyset},\qquad \fa_i:=\fq_{\{i\}},\qquad \fp_i:=\fq_{\{0,\dots,n\}\setminus\{i\}},\qquad i=0,\dots,n.
\end{equation}
We call $\fc$, $\fa_i$ and $\fp_i$ the Borel, the minimal parabolic and the maximal parabolic subalgebras of $\fg$, respectively. In Example~\ref{ex:AHA} the index $0$ is omitted.

In all the examples the induction for the embeddings $\fq_{J'}\hookrightarrow\fq_J$ with $J'\subset J\neq\{0,\dots,n\}$ is upper triangular by Theorem~\ref{thm:UpperTriangular} and Remark~\ref{rem:OddOrder}(2). Here $-\beta_1,\dots,-\beta_M$ are the weights of $(\fq_J)_{\overline1}/(\fq_{\emptyset})_{\overline1}$, and $\mu\preccurlyeq\nu$ implies that $\nu-\mu$ is a linear combination of the weights $\alpha_j$, $j\in J$, with nonnegative rational coefficients.

\begin{example}[Affine Hecke algebras]\label{ex:AHA}
	Let $\fs$ be a semisimple Lie algebra with a Borel subalgebra $\fb$, the simple roots $\alpha_1,\dots,\alpha_n$, the simple reflections $s_1,\dots,s_n$ and the weight lattice $P$. Let
	\[\fg:=\fs\otimes\Bbbk[\xi],\qquad \Tau:=\mathbb Z,\]
	be the Lie superalgebra of supercurrents, graded by the degree in the odd variable $\xi$. Then $\fc=\fb\otimes\Bbbk[\xi]$ and $\fa_i=\fp_{\alpha_i}\otimes\Bbbk[\xi]$, where $\fp_{\alpha_i}=\fb\oplus\Bbbk f_i$ is the minimal parabolic subalgebra of $\fs$ corresponding to $\alpha_i$. The collection $\fa_1,\dots,\fa_n$ is a balanced Hecke-type family with $d_i=\underline w_i=1$, and
	\begin{equation}\label{eq:DemazureLusztig}
		[\fT_i]=(1-X^{-\alpha_i})^{-1}(1-X^{-\alpha_i}s_i)(1+tX^{-\alpha_i})-1=-ts_i-(1+t)(X^{\alpha_i}-1)^{-1}(s_i-1)
	\end{equation}
	are the Demazure--Lusztig operators. They satisfy the quadratic relations $([\fT_i]+1)([\fT_i]+t)=0$ and the braid relations. The algebra $\mathcal H(\fg;\fa_1,\dots,\fa_n;\fc)$ is the affine Hecke algebra associated with the root system of $\fs$ and the lattice $P$, with the Hecke parameter $-t$, acting in its polynomial representation $K_0(\Ofd(\fc))=\mathbb Z[t^{\pm1}][P]$, see~\cite{KKhM}.
\end{example}

\begin{example}[Double affine Hecke algebras]\label{ex:DAHA}
	Let $\fg_{\overline0}$ be the affine Lie algebra, untwisted or twisted, of an indecomposable affine Cartan matrix, let $\alpha_0,\dots,\alpha_n$ be its simple roots, and let
	\[\fg:=\fg_{\overline0}\otimes\Bbbk[\xi],\qquad \Tau:=\mathbb Z.\]
	Then $\fc=\fb\otimes\Bbbk[\xi]$ and $\fa_i=\fp_{\alpha_i}\otimes\Bbbk[\xi]$, where $\fb$ is the standard Borel (Iwahori) subalgebra of $\fg_{\overline0}$, and $\fp_{\alpha_i}=\fb\oplus\Bbbk f_i$ is its minimal parabolic (parahoric) subalgebra corresponding to $\alpha_i$. The collection $\fa_0,\dots,\fa_n$ is a balanced Hecke-type family with $d_i=\underline w_i=1$, and the operators $[\fT_0],\dots,[\fT_n]$ are given by the formula~\eqref{eq:DemazureLusztig}. For instance, if $\fg_{\overline0}=\widehat{\fs}$ for a simple Lie algebra $\fs$ with the highest root $\theta$, then $\alpha_0=\delta-\theta$ and
	\[s_0(X^\lambda)=q^{\sh{\lambda,\theta^\vee}}X^{s_\theta(\lambda)}\qquad\text{for all weights}\ \lambda\ \text{of}\ \fs.\]
	The algebra $\mathcal H(\fg;\fa_0,\dots,\fa_n;\fc)$ is the double affine Hecke algebra of the corresponding affine root system~\cite{Cherednik-2005,Macdonald-2003} with all the Hecke parameters equal to $-t$, acting in its polynomial representation $K_0(\Ofd(\fc))=\mathbb Z[t^{\pm1}][P]$. If $\fg_{\overline0}=\widehat{\fs}$, then the group $\Omega\simeq P^\vee/Q^\vee$, where $Q^\vee\subset P^\vee$ are the coroot and the coweight lattices of $\fs$, acts on $\fg$ by diagram automorphisms, and adding the operators $[\pi]$, $\pi\in\Omega$, as in Remark~\ref{rem:DiagramAutomorphisms}, we get the extended double affine Hecke algebra.
\end{example}

\begin{example}[Macdonald operators]\label{ex:MacdonaldOperators}
	In the setting of Example~\ref{ex:DAHA}, let $\fg_{\overline0}=\widehat{\fs}$ for a simple Lie algebra $\fs$ with the Weyl group $W$. The subalgebras $\fp_0,\dots,\fp_n$ are the maximal parabolic subalgebras of $\widehat{\fs}$ tensored with $\Bbbk[\xi]$; in particular, $\fp_0=(\fs[z]\oplus\Bbbk c\oplus\Bbbk d)\otimes\Bbbk[\xi]$, so that $K_0(\Ofd(\fp_0))=\mathbb Z[t^{\pm1}][P]^W$. The collection $\fp_0,\dots,\fp_n$ is a spherical family, and $d_{ji}=\underline w_{ji}$ for all $i\neq j$. The operators $[\fM_{0\sfrom{}1}],\dots,[\fM_{0\sfrom{}n}]$ commute with each other, and the Macdonald polynomials $P_\lambda(q,-t)$ of the root system of $\fs$ (with equal parameters) are their common eigenfunctions.

	Let $\omega_i^\vee$ be the $i$-th fundamental coweight of $\fs$. If it is minuscule, i.e. if $i=\pi(0)$ for some $\pi\in\Omega$, then
	\[[\fM_{0\sfrom{\pi}i}]f=\sum_{w\in W/W_i}w\Biggl(\prod_{\substack{\alpha>0\\ \sh{\alpha,\omega_i^\vee}=1}}\frac{1+tX^{-\alpha}}{1-X^{-\alpha}}\cdot f(q^{-\omega_i^\vee}x)\Biggr),\qquad f\in\mathbb Z[t^{\pm1}][P]^W,\]
	where $W_i\subset W$ is the stabilizer of $\omega_i^\vee$, and $f(q^{-\omega_i^\vee}x)$ is obtained from $f$ by the substitution $X^\lambda\mapsto q^{-\sh{\lambda,\omega_i^\vee}}X^\lambda$. These are the Macdonald $q$-difference operators~\cite{Macdonald-2000} with the parameter $-t$ instead of $t$, and by Theorem~\ref{thm:MacdonaldAdjoint}(2) the operator $[\fM_{0\sfrom{}i}]$ is the product of two of them. For instance, for $\fs=\fsl_2$, writing $x$ for $X^{\varpi}$, we have
	\[[\fM_{0\sfrom{\pi}1}]f(x)=\frac{1+tX^{-2}}{1-X^{-2}}\,f(q^{-\frac12}x)+\frac{1+tX^{2}}{1-X^{2}}\,f(q^{\frac12}x).\]
\end{example}

\begin{figure}[ht]
	\centering
	\begin{tikzpicture}[
		x={(0.85cm,0cm)}, y={(0.55cm,0.32cm)}, z={(0cm,2.6cm)},
		line cap=round, line join=round
	]
		\draw[affine k axis] (0,0,-0.75) -- (0,0,-0.5);
		\draw[affine level plane] (-2.6,0,-0.5) -- (0,-2.6,-0.5) -- (2.6,0,-0.5) -- (0,2.6,-0.5) -- cycle;
		\draw[affine k axis] (0,0,-0.5) -- (0,0,0);
		\draw[affine level plane] (-2.6,0,0) -- (0,-2.6,0) -- (2.6,0,0) -- (0,2.6,0) -- cycle;
		\draw[affine borel plane] (-0.3,0,0) -- (1.05,-1.35,0) -- (2.4,0,0) -- (0,2.4,0) -- (-0.3,2.1,0) -- cycle;
		\foreach \z in {0.5,1}{
			\draw[affine k axis] (0,0,\z-0.5) -- (0,0,\z);
			\draw[affine level plane] (-2.6,0,\z) -- (0,-2.6,\z) -- (2.6,0,\z) -- (0,2.6,\z) -- cycle;
			\draw[affine borel plane] (-2.4,0,\z) -- (0,-2.4,\z) -- (2.4,0,\z) -- (0,2.4,\z) -- cycle;
		}
		\draw[affine k axis, -stealth] (0,0,1) -- (0,0,1.36) node[left, font=\footnotesize, text=gray!70!black] {$k$};
		\node[affine level label] at (-4.5,0,1.3) {$\quad\vdots$};
		\node[affine level label] at (-4.5,0,1) {$k=1$};
		\node[affine level label] at (-4.5,0,0.5) {$k=\tfrac12$};
		\node[affine level label] at (-4.5,0,0) {$k=0$};
		\node[affine level label] at (-4.5,0,-0.5) {$k=-\tfrac12$};
		\node[affine level label] at (-4.5,0,-0.7) {$\quad\vdots$};
		\foreach \z in {0,1}{
			\pic at (0,0,\z) {affine lattice plane};
			\pic at (0,0,\z) {affine integer roots};
		}
		\foreach \z in {-0.5,0.5}{
			\pic at (0,0,\z) {affine lattice plane};
			\pic at (0,0,\z) {affine half-integer roots};
		}
		\node[above, font=\footnotesize] at (-2,0,1.02) {$\alpha_0$};
		\node[below, font=\footnotesize] at (1,-1,-0.02) {$\alpha_1$};
		\node[above, font=\footnotesize] at (0,2,0.02) {$\alpha_2$};
		\node[text=oddtext, font=\large, inner sep=0pt] at (1.5,0,0.5) {$\fc$};
		\node[text=gray!90!black, font=\large, inner sep=0pt] at (1.5,0,-0.5) {$\fg$};
		\begin{scope}[shift={(4.1,0,1)}, x=1cm, y=0.5cm, font=\small]
			\foreach \c/\w [count=\l from 0] in {red/\text{even weights},moduleone/\underline t_1,moduletwo/\underline t_2,modulefive/\underline t_3,modulefour/\underline t_4,modulethree/\underline t_5}{
				\node[affine vertex, fill=\c, label={[font=\small]right:$\w$}] at (0,-\l) {};
			}
		\end{scope}
		\begin{scope}[shift={(4.1,0,-0.62)}]
			\draw[affine frame] (0,0,0) -- (1,0,0) node[right, font=\footnotesize, inner sep=1pt] {$\varepsilon_1$};
			\draw[affine frame] (0,0,0) -- (0,1,0) node[above, font=\footnotesize, inner sep=1pt] {$\varepsilon_2$};
		\end{scope}
	\end{tikzpicture}
	\caption{The weights $\beta+k\delta$ of the Lie superalgebra $\fg$ of Example~\ref{ex:CveeCn} for $n=2$, where $\beta$ is a combination of $\varepsilon_1$ and $\varepsilon_2$; one plane is drawn for every value of $k$. The even weights are red, and the weights of the five summands of $\fg_{\overline1}$ have different colors, labelled by the $\Tau$-degrees $\underline\tau_1,\dots,\underline\tau_5$ of the summands. Different weight vectors of the same weight are drawn side by side. The brown regions contain the weights of the Borel subalgebra $\fc$, and $\alpha_0,\alpha_1,\alpha_2$ are the simple roots.}\label{fig:CC2}
\end{figure}
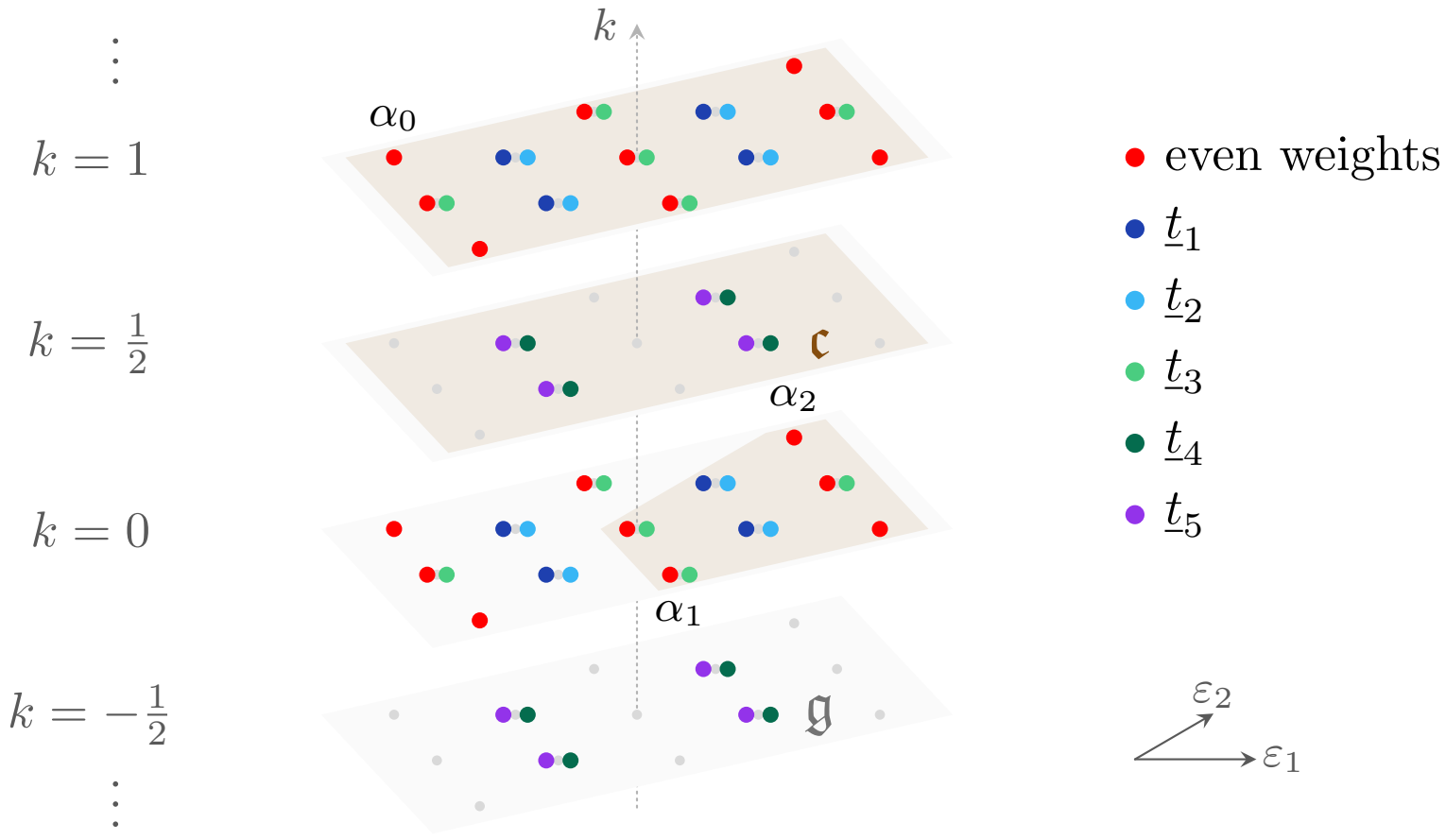

\begin{example}[Double affine Hecke algebras of type $C^\vee C_n$]\label{ex:CveeCn}
	Let $\varepsilon_1,\dots,\varepsilon_n$ be the standard basis of the weight lattice of $\fsp_{2n}$, so that the roots of $\fsp_{2n}$ are $\pm2\varepsilon_i$ and $\pm\varepsilon_i\pm\varepsilon_j$, $i<j$. Let $V_{\varepsilon_1}$ and $V_{\varepsilon_1+\varepsilon_2}$ be the first two fundamental $\fsp_{2n}$-modules, where $V_{\varepsilon_1+\varepsilon_2}:=0$ for $n=1$. Let $\Tau:=\mathbb Z^5$ with the standard basis $\underline\tau_1,\dots,\underline\tau_5$, and let $\fg:=\fg_{\overline0}\ltimes\fg_{\overline1}$ with $[\fg_{\overline1},\fg_{\overline1}]=0$, where $\fg_{\overline0}:=\widehat{\fsp_{2n}}$ is the affine Lie algebra of type $C^{(1)}_n$ and the five summands of
	\[\fg_{\overline1}:=V_{\varepsilon_1}[z^{\pm1}]\oplus V_{\varepsilon_1}[z^{\pm1}]\oplus V_{\varepsilon_1+\varepsilon_2}[z^{\pm1}]\oplus z^{\frac12}V_{\varepsilon_1}[z^{\pm1}]\oplus z^{\frac12}V_{\varepsilon_1}[z^{\pm1}]\]
	have the $\Tau$-degrees $\underline\tau_1,\dots,\underline\tau_5$, respectively. The weights of $\fg$ are the following, where $1\leq i\leq n$, $i<j\leq n$ and $k\in\mathbb Z$:
	\[\renewcommand{\arraystretch}{1.25}
	\begin{array}{l|l|c}
		 & \text{weights} & \Tau\text{-degrees}\\\hline
		\fg_{\overline0} & \pm2\varepsilon_i+k\delta,\quad \pm\varepsilon_i\pm\varepsilon_j+k\delta,\quad k\delta & 0\\
		V_{\varepsilon_1}[z^{\pm1}]\ \text{(two copies)} & \pm\varepsilon_i+k\delta & \underline\tau_1,\ \underline\tau_2\\
		V_{\varepsilon_1+\varepsilon_2}[z^{\pm1}] & \pm\varepsilon_i\pm\varepsilon_j+k\delta,\quad k\delta & \underline\tau_3\\
		z^{\frac12}V_{\varepsilon_1}[z^{\pm1}]\ \text{(two copies)} & \pm\varepsilon_i+(k+\frac12)\delta & \underline\tau_4,\ \underline\tau_5
	\end{array}\]
	For $n=2$ they are shown in Figure~\ref{fig:CC2}. We take the simple roots of $\widehat{\fsp_{2n}}$,
	\[\alpha_0=\delta-2\varepsilon_1,\qquad \alpha_i=\varepsilon_i-\varepsilon_{i+1}\quad(1\leq i\leq n-1),\qquad \alpha_n=2\varepsilon_n.\]
	The collection $\fa_0,\dots,\fa_n$ is a balanced Hecke-type family with $d_i=1$. The odd weights of $\fa_i/\fc$ are $-\frac12\alpha_0$, in the $\Tau$-degrees $\underline\tau_4$ and $\underline\tau_5$, for $i=0$; $-\alpha_i$, in the $\Tau$-degree $\underline\tau_3$, for $1\leq i\leq n-1$; and $-\frac12\alpha_n$, in the $\Tau$-degrees $\underline\tau_1$ and $\underline\tau_2$, for $i=n$. Hence, with the notation $X_i:=X^{\varepsilon_i}$ and $t_j:=t^{\underline\tau_j}$,
	\begin{align*}
		[\fT_0]&=(1-q^{-1}X_1^2)^{-1}(1-q^{-1}X_1^2s_0)(1+q^{-\frac12}t_4X_1)(1+q^{-\frac12}t_5X_1)-1,\\
		[\fT_i]&=(1-X_i^{-1}X_{i+1})^{-1}(1-X_i^{-1}X_{i+1}s_i)(1+t_3X_i^{-1}X_{i+1})-1,\qquad 1\leq i\leq n-1,\\
		[\fT_n]&=(1-X_n^{-2})^{-1}(1-X_n^{-2}s_n)(1+t_1X_n^{-1})(1+t_2X_n^{-1})-1,
	\end{align*}
	where $s_0(X_1)=qX_1^{-1}$, $s_n(X_n)=X_n^{-1}$, and $s_i$ permutes $X_i$ and $X_{i+1}$ for $1\leq i\leq n-1$. These operators satisfy the braid relations of the affine type $C_n$ and the quadratic relations
	\[\bigl([\fT_0]+1\bigr)\bigl([\fT_0]+t_4t_5\bigr)=0,\qquad \bigl([\fT_i]+1\bigr)\bigl([\fT_i]+t_3\bigr)=0,\qquad \bigl([\fT_n]+1\bigr)\bigl([\fT_n]+t_1t_2\bigr)=0.\]
	The algebra $\mathcal H(\fg;\fa_0,\dots,\fa_n;\fc)$ is the double affine Hecke algebra of type $C^\vee C_n$ introduced in~\cite{Sahi-1999}, see~\cite{Zhedanov-1991,NoumiStokman-2004,Terwilliger-2011} for the rank one case. It acts in its polynomial representation, the ring of Laurent polynomials in $X_1,\dots,X_n$, and depends, besides $q$, on the five independent parameters $t_1,\dots,t_5$; for $n=1$ the parameter $t_3$ does not appear.
\end{example}

\begin{example}[Koornwinder operators]\label{ex:Koornwinder}
	In the setting of Example~\ref{ex:CveeCn}, the collection $\fp_0,\dots,\fp_n$ is a spherical family. The even part of $\fp_0$ is $\fsp_{2n}[z]\oplus\Bbbk c\oplus\Bbbk d$, so $K_0(\Ofd(\fp_0))$ consists of the Laurent polynomials in $X_1,\dots,X_n$ that are invariant under the permutations of the variables and under the substitutions $X_i\mapsto X_i^{-1}$. We have
	\begin{align*}
		d_{i0}&=2i(n-i)+\tfrac{i(i+1)}2, & \underline w_{i0}&=i(\underline\tau_1+\underline\tau_2)+\bigl(2i(n-i)+\tfrac{i(i-1)}2\bigr)\underline\tau_3,\\
		d_{0i}&=\tfrac{i(i+1)}2, & \underline w_{0i}&=i(\underline\tau_4+\underline\tau_5)+\tfrac{i(i-1)}2\,\underline\tau_3.
	\end{align*}
	The operator $[\fM_{0\sfrom{}1}]$ differs by a constant from the second order $q$-difference operator $D$ of~\cite{Koornwinder-1992}:
	\[[\fM_{0\sfrom{}1}]=D+(1-t_4t_5)\bigl(1-(-t_3)^{n-1}t_1t_2\bigr)\sum_{k=0}^{n-1}(-t_3)^k,\]
	where
	\begin{gather*}
		Df(x):=\sum_{i=1}^n\Bigl(\Phi_i(x)\bigl(f(X_1,\dots,qX_i,\dots,X_n)-f(x)\bigr)+\Phi_i(X^{-1})\bigl(f(X_1,\dots,q^{-1}X_i,\dots,X_n)-f(x)\bigr)\Bigr),\\
		\Phi_i(x):=\frac{(1+t_1X_i)(1+t_2X_i)(1+q^{\frac12}t_4X_i)(1+q^{\frac12}t_5X_i)}{(1-X_i^2)(1-qX_i^2)}\prod_{j\neq i}\frac{(1+t_3X_iX_j)(1+t_3X_iX_j^{-1})}{(1-X_iX_j)(1-X_iX_j^{-1})}.
	\end{gather*}
	Thus the parameters of~\cite{Koornwinder-1992} are $(a,b,c,d;t)=\bigl(-t_1,-t_2,-q^{\frac12}t_4,-q^{\frac12}t_5;-t_3\bigr)$. The operators $[\fM_{0\sfrom{}1}],\dots,[\fM_{0\sfrom{}n}]$ commute with each other, and the Koornwinder polynomials with these parameters are their common eigenfunctions. For $n=1$ these are the Askey--Wilson polynomials~\cite{AW}, see also~\cite{Koornwinder-2007}.
\end{example}

\begin{example}[The genus two generalization]\label{ex:GenusTwo}
	Let $\fg$ be obtained from the loop superalgebra $\Daff$ of~\cite{AMS} by adding the elements $c$ and $d$ of~\eqref{eq:AffineLieAlgebra}. Thus $\Tau=\mathbb Z$, the even part is $\fg_{\overline0}=\widehat{\fs}$ for $\fs=\fsl_2\oplus\fsl_2\oplus\fsl_2$ with the roots $\pm2\varepsilon_1,\pm2\varepsilon_2,\pm2\varepsilon_3$, and the odd part is the abelian ideal $\fg_{\overline1}=(V_{\varepsilon_1}\otimes V_{\varepsilon_2}\otimes V_{\varepsilon_3})[z^{\pm1}]$ of $\Tau$-degree $1$. In this example the weights $\alpha_0,\dots,\alpha_3$ are odd:
	\[\alpha_0=\delta-\varepsilon_1-\varepsilon_2-\varepsilon_3,\qquad \alpha_1=-\varepsilon_1+\varepsilon_2+\varepsilon_3,\qquad \alpha_2=\varepsilon_1-\varepsilon_2+\varepsilon_3,\qquad \alpha_3=\varepsilon_1+\varepsilon_2-\varepsilon_3.\]
	We consider the maximal parabolic subalgebras $\fp_0,\dots,\fp_3$. Here $\fp_0=\Ddeg\otimes\Bbbk[z]\oplus\Bbbk c\oplus\Bbbk d$, so $K_0(\Ofd(\fp_0))$ consists of the Laurent polynomials in $X_i:=X^{\varepsilon_i}$, $i=1,2,3$, that are invariant under the substitutions $X_i\mapsto X_i^{-1}$. The group $\Omega=\{1,\pi_1,\pi_2,\pi_3\}\simeq(\mathbb Z/2\mathbb Z)^2$ of diagram automorphisms permutes $\fp_0,\dots,\fp_3$, and for $\{i,j,k\}=\{1,2,3\}$ we have $\pi_k(\fp_0)=\fp_k$ and
	\[[\pi_k]X_i=q^{\frac12}X_i^{-1},\qquad [\pi_k]X_j=q^{\frac12}X_j^{-1},\qquad [\pi_k]X_k=X_k.\]
	The quotient $\fp_0/(\fp_0\cap\fp_k)$ has the even weights $-2\varepsilon_i,-2\varepsilon_j$ and the odd weights $-\varepsilon_i-\varepsilon_j\pm\varepsilon_k$. Hence the relative Weyl vectors of all the embeddings $\fp_k\cap\fp_l\hookrightarrow\fp_k$ vanish, and $d_{lk}=\underline w_{lk}=2$ for all $k\neq l$. Moreover, the Weyl vector of $\fp_0^{\mathrm{red}}$ is $\rho_{\bar{0}}=\varepsilon_1+\varepsilon_2+\varepsilon_3$, so for the two odd weights $\lambda=-\varepsilon_i-\varepsilon_j\pm\varepsilon_k$ the weights $\lambda+\rho_{\bar{0}}$ are equal to $2\varepsilon_k$ and $0$. Both of them are singular. Hence all these embeddings are minimal balanced, and $\fp_0,\dots,\fp_3$ is a spherical family.

	The weight $2\varepsilon_k$ does not belong to $\operatorname{conv}(W\rho_{\bar{0}})$, so the convex hull condition~\eqref{eq:ConvexHullCondition} is not satisfied, and by Remark~\ref{rem:OddOrder}(1) the induction is not upper triangular with respect to the dominance order. However, it is upper triangular with respect to the order $\preccurlyeq$ of Theorem~\ref{thm:UpperTriangular}. Indeed, for the embedding $\fp_0\cap\fp_k\hookrightarrow\fp_0$ the polytope $\Pi_{\fc\sto\fa}$ is the union of the cube $\operatorname{conv}(W\rho_{\bar{0}})$ and of two pyramids with the apexes $\pm2\varepsilon_k$ on its opposite faces, and $\rho_{\bar{0}}$ is still a vertex of $\Pi_{\fc\sto\fa}$. In Remark~\ref{rem:OddOrder}(2) we can take the same weights $\beta_j$ for all three embeddings, namely $\alpha_1$, $\alpha_2$, $\alpha_3$ and $\alpha_1+\alpha_2+\alpha_3$; their half-sum is $\rho_{\bar{0}}$. Hence all three inductions are upper triangular with respect to one partial order, for which $\mu$ is smaller than $\nu$ if $\nu-\mu=n_1\alpha_1+n_2\alpha_2+n_3\alpha_3$ with $n_1,n_2,n_3\geq0$. For instance, $\varepsilon_3$ is smaller than $\varepsilon_1+\varepsilon_2$, because the difference is the odd root $\alpha_3$, but these two weights are not comparable in the dominance order.                                             

	The operators $[\fM_{0\sfrom{\pi_k}k}]$ have the form
	\[[\fM_{0\sfrom{\pi_k}k}]f=\sum_{a,b=\pm1}\frac{(1+tX_i^{-a}X_j^{-b}X_k)(1+tX_i^{-a}X_j^{-b}X_k^{-1})}{(1-X_i^{-2a})(1-X_j^{-2b})}\,f\big|_{X_i\mapsto q^{-a/2}X_i,\ X_j\mapsto q^{-b/2}X_j},\qquad\{i,j,k\}=\{1,2,3\}.\]
	They are upper triangular with respect to the same order, because $\pi_k$ acts on the weights modulo $\delta$ by an element of the Weyl group of $\fp_0^{\mathrm{red}}$. For example, let $f_1:=(X_1+X_1^{-1})(X_2+X_2^{-1})$ and $f_2:=X_3+X_3^{-1}$ be the characters of the simple $\fp_0$-modules with highest weights $\varepsilon_1+\varepsilon_2$ and $\varepsilon_3$. Then
	\[[\fM_{0\sfrom{\pi_3}3}]f_1=(q^{-1}+t^2q)f_1+t(q-2+q^{-1})f_2,\qquad [\fM_{0\sfrom{\pi_3}3}]f_2=(1+t^2)f_2,\]
	and the common eigenfunction of the three operators with the leading term $f_1$ is $f_1+\frac{t(1-q)}{1-qt^2}f_2$.
	The normalized operators $-t^{-1}[\fM_{0\sfrom{\pi_k}k}]$, $k=1,2,3$, which are self-adjoint by Corollary~\ref{cor:MacdonaldSelfAdjoint}, are the three genus two Macdonald operators of~\cite{ArthamonovShakirov-2019}, see~\cite[Theorem~B]{AMS}, where our $-t$ is denoted by $t$. Together with the operators of multiplication by $X_i+X_i^{-1}$ they generate the genus two double affine Hecke algebra of~\cite{ArthamonovShakirov-2019}, see also~\cite{CookeSamuelson-2021}.
\end{example}

\section{Degeneration of \texorpdfstring{$\widehat{\fsl(n|n)}$}{sl(n|n)}.}\label{sec:DegeneratedGL}

As an illustration of the breadth of our main Theorem \ref{thm:HeckeRelations} and Corollary \ref{cor:MacdonaldSelfAdjoint} we construct a new example of the affine Hecke algebra and spherical DAHA from the degeneration of affine Kac-Moody Lie superalgebra $\widehat{\fsl(n|n)}$. The underlying non-semisimple $\mathbb Z^2$-graded Lie superalgebra is obtained by zeroing in the odd-odd component of the Lie bracket, similar to how degeneration of $D(2|1,\alpha)$ was obtained in \cite{AMS}.

\subsection{Construction of the family of Lie superalgebras}
Consider an affine Lie superalgebra $\widehat{\fsl(n|n)}$. We choose a Borel subalgebra $\fb \subset \widehat{\fsl(n|n)}$ such that all the simple roots are odd. Let's denote them by $\alpha_0, \alpha_1, \dots, \alpha_{2n-1}$. The Dynkin diagram looks in the following way:

\begin{figure*}[ht]
\centering
\begin{tikzpicture}[line cap=round, line join=round]
  \def\R{2.1}  
  \def\r{0.19} 

  \draw[line width=0.55pt] (245:\R) arc[start angle=245, end angle=-65, radius=\R];
  \draw[line width=0.55pt, dash pattern=on 0.4pt off 2.2pt]
    (-68:\R) arc[start angle=-68, end angle=-112, radius=\R];

  \foreach \ang/\name in {90/a0, 45/a1, 0/a2, -45/a3, -135/a2nm3, 180/a2nm2, 135/a2nm1} {
    \coordinate (\name) at (\ang:\R);
    \filldraw[fill=white, draw=black, line width=0.55pt] (\name) circle (\r);
    \draw[line width=0.5pt]
      ($(\name)+( 45:\r)$) -- ($(\name)+(225:\r)$)
      ($(\name)+(135:\r)$) -- ($(\name)+(-45:\r)$);
  }

  \node[font=\small, anchor=south] at ($(a0)+(0, \r+0.14)$)
    {$\alpha_0 = \varkappa_n - \varepsilon_1 + \delta$};

  \node[font=\small, anchor=west] at ($(a1)+(0.34,  0.08)$) {$\alpha_1 = \varepsilon_1 - \varkappa_1$};
  \node[font=\small, anchor=west] at ($(a2)+(0.34,  0.00)$) {$\alpha_2 = \varkappa_1 - \varepsilon_2$};
  \node[font=\small, anchor=west] at ($(a3)+(0.34, -0.08)$) {$\alpha_3 = \varepsilon_2 - \varkappa_2$};

  \node[font=\small, anchor=east] at ($(a2nm1)+(-0.34,  0.08)$) {$\alpha_{2n-1} = \varepsilon_n - \varkappa_n$};
  \node[font=\small, anchor=east] at ($(a2nm2)+(-0.34,  0.00)$) {$\alpha_{2n-2} = \varkappa_{n-1} - \varepsilon_n$};
  \node[font=\small, anchor=east] at ($(a2nm3)+(-0.34, -0.08)$) {$\alpha_{2n-3} = \varepsilon_{n-1} - \varkappa_{n-1}$};
\end{tikzpicture}
\end{figure*}

The root system $\Phi$ of this superalgebra is contained in $\mathbb{Z}\langle \varepsilon_1,\dots,\varepsilon_n,\kappa_1,\dots,\kappa_n,\delta\rangle/\mathbb{Z}\langle \sum_{i=1}^n\varepsilon_i-\sum_{i=1}^n\kappa_i \rangle$
equipped with the bi-linear form defined by $(\varepsilon_i,\varepsilon_j)=\delta_{ij}$, $(\varkappa_i,\varkappa_j)=-\delta_{ij}$, $(\varepsilon_i,\varkappa_j)=0$, $(\delta,\ttt)=0$.

We use the notation $\alpha_{2i-1}=\varepsilon_i-\varkappa_i$, $i=1, \dots, n$, $\alpha_{2i}=\varkappa_{i-1}-\varepsilon_i$, $i=1,\dots,n-1$, $\alpha_0=\varkappa_n-\varepsilon_1+\delta$.
Let $J\subset \{0,1,\dots,2n-1\}$ be a subset of the indexes of the simple roots.
We denote by $\fp_{J}$ the corresponding parabolic subalgebra, i. e. the subalgebra generated by $\fb$ and $\{e_{-\alpha_j}|j \in J\}$. We use the following shortening of the notations:
\[\fp_{j_1,\dots,j_l}:=\fp_{\{j_1,\dots j_l\}},\qquad \fp_{\widehat{j_1},\dots,\widehat{j_l}}:=\fp_{\{0,\dots,2n-1\}\backslash \{j_1,\dots,j_l\}}.\]

We consider the following degeneration of these superalgebras. Let $\fg=\fg_{\overline 0}\oplus \fg_{\overline{1}}$ be a superalgebra. Take a parameter $\tau$ and consider the flat family of multiplications on the underlying superspace
	\begin{equation*}
		[X,Y]_\tau:=\begin{cases}
			[X,Y], &\text{ if }X \in  \fg_{\overline 0}\text{ or }Y \in  \fg_{\overline 0},\\
			\tau [X,Y], &\text{ if }X,Y \in  \fg_{\overline 1}.
		\end{cases}
	\end{equation*}
	One checks directly that $[\cdot,\cdot]_\tau$ is a Lie superbracket, i.e.\ that it satisfies the Jacobi identity and super-antisymmetry.
	For $\tau \neq 0$ this bracket is isomorphic to the original one. The case of interest for us is the special point $\tau=0$. We denote the superalgebra with such a multiplication by $\fg(deg)$.

    This section is dedicated to study of the degeneration of the Lie superalgebra $\widehat{\fsl(n|n)}(deg)$. The even part is the affinization of the direct sum of two special linear algebras:
    \[\widehat{\fsl(n) \oplus \fsl(n)}\] and its root system is equal to the even part of the root system on non-degenerate Lie superalgebra, i.e.
    \[
    \Phi^{\overline 0}=
    \{\varepsilon_i-\varepsilon_j+k \delta,1 \leq i\neq j \leq n, k \in \mathbb{Z}\}\cup \{\varkappa_i-\varkappa_j+k \delta,1 \leq i\neq j \leq n, k \in \mathbb{Z}\} \cup\{k \delta, k \in \mathbb{Z}, k \neq 0\}.
    \]
    The odd part of the root system is equal to $\Phi^{\overline 1}_{1,0}\cup \Phi^{\overline 1}_{0,1}$, where:
    \[\Phi^{\overline 1}_{1,0}=\{\varepsilon_i-\varkappa_j+k \delta,1 \leq i,j \leq n, k \in \mathbb{Z}\} \]
    \[\Phi^{\overline 1}_{0,1}=\{\varkappa_i-\varepsilon_j+k \delta,1 \leq i,j \leq n, k \in \mathbb{Z}\}. \]

    The degenerate Lie algebra $\widehat{\fsl(n|n)}^{\mathrm{deg}}$ admits $\mathbb{Z}^2$ grading, where its even part is equal to the zero graded component, $e_{\gamma} \in \widehat{\fsl(n|n,\mathrm{deg})}^{(0,1)}$ if $\gamma \in \Phi^{\overline 1}_{1,0}$ and $e_{\gamma} \in \widehat{\fsl}(n|n,deg)^{(1,0)}$ if $\gamma \in \Phi^{\overline 1}_{0,1}$.
    We use the following notation for the characters.
    \begin{notation}
    \[X^{\varepsilon_i}=X_i,~ X^{\varkappa_i}=Y_i,~X^{\delta}=q,~t^{1,0}=t_1,~t^{0,1}=t_2.\]    
    \end{notation}

    Consider $2n$ Lie subalgebras $\fp_{i,i+1}$. 
    By the construction
    \[\fp_{i,i+1}=\fb \oplus \Bbbk{e_{-\alpha_i}} \oplus \Bbbk{e_{-\alpha_{i+1}}} \oplus \Bbbk{e_{-\alpha_i-\alpha_{i+1}}}.\]
\subsection{Two lemmas on balanced embeddings}
In this subsection we prove two lemmas. The first one will allow us to construct non-spherical DAHA.
   \begin{lemma}
    The embedding $\fb(deg)\hookrightarrow\fp_{i,i+1}(deg)$ is minimal balanced.
    \end{lemma}
    \begin{proof}
    The root vectors $e_{-\alpha_i}, e_{-\alpha_{i+1}}$ are odd, the root $e_{-\alpha_i-\alpha_{i+1}}$ is even. Therefore the relative Weyl vector is equal to zero. Further, $\rho_{\bar{0}}=\frac12(\alpha_i+\alpha_{i+1})$, so for $\lambda=-\alpha_i$ and $\lambda=-\alpha_{i+1}$ the weight $\lambda+\rho_{\bar{0}}$ is equal to $\mp\frac12(\alpha_i-\alpha_{i+1})$. The odd simple roots are isotropic, hence $(\alpha_i-\alpha_{i+1},\alpha_i+\alpha_{i+1})=(\alpha_i,\alpha_i)-(\alpha_{i+1},\alpha_{i+1})=0$, and both weights are singular. The remaining weights $0$ and $-\alpha_i-\alpha_{i+1}$ of the exterior algebra belong to the orbit $W\cdot0$.
    \end{proof}
The following Lemma allows us to define spherical DAHA.
\begin{lemma}
    The embedding $\fp_{\widehat 0,\widehat{i}}(deg)\hookrightarrow\fp_{\widehat 0}(deg)$ is balanced.    
\end{lemma}
\begin{proof}
    By definition
    \[\fp_{\widehat 0}(deg)=\fp_{\widehat 0,\widehat{i}}(deg)\oplus \bigoplus_{j\leq i \leq k}\Bbbk e_{-(\alpha_j + \dots + \alpha_k)}.\]
    The roots appearing in this sum have the following description:
    \[\alpha_j + \dots + \alpha_k=
    \begin{cases}
    \varepsilon_{\lceil\frac{j}{2}\rceil}-\varepsilon_{\frac{k}{2}+1},~\text{if}~ j \in 2 \mathbb{Z}+1,k \in 2\mathbb{Z},\\
    \varkappa_{\frac{j}{2}}-\varkappa_{\lceil\frac{k}{2}\rceil},~\text{if}~ j \in 2 \mathbb{Z},k \in 2\mathbb{Z}+1\\    
    \varkappa_{\frac{j}{2}}-\varepsilon_{\frac{k}{2}+1},~\text{if}~ j \in 2 \mathbb{Z},k \in 2\mathbb{Z},\\
    \varepsilon_{\lceil\frac{j}{2}\rceil}-\varkappa_{\lceil\frac{k}{2}\rceil},~\text{if}~ j \in 2 \mathbb{Z}+1,k \in 2\mathbb{Z}+1.
    \end{cases}\]     
    Thus by the direct computation we get:
    \[2\rho_{\fa/\fc}=\sum_{j \leq i \leq k} (-1)^{{k-j}}(\alpha_j + \dots + \alpha_k)=0\qquad\text{for}\quad\fa=\fp_{\widehat 0}(deg),\quad\fc=\fp_{\widehat 0,\widehat{i}}(deg).\]
    It remains to check the second condition of Definition~\ref{def:BalancedEmbedding}. Let us write the weights as $\sum_{a}(x_a\varepsilon_a+y_a\varkappa_a)$; a weight does not change if we add the same number to all $x_a$ and subtract it from all $y_a$. The Weyl group $W=S_n\times S_n$ permutes $x_1,\dots,x_n$ and $y_1,\dots,y_n$, so a weight is singular if and only if two of the $x_a$ or two of the $y_a$ coincide. Up to a $W$-invariant summand, $\rho_{\bar{0}}$ is the weight $\rho'$ with the coordinates $x_a=y_a=n-a$. Let $\lambda$ be a sum of several different odd weights of $\fp_{\widehat 0}(deg)/\fp_{\widehat 0,\widehat{i}}(deg)$ such that $\lambda+\rho'$ is regular, and let $x_a$, $y_a$ be the coordinates of $\lambda+\rho'$. We have to show that $\lambda+\rho'\in W\rho'$.

    If $i=2l$, then the odd weights are $-\varepsilon_a+\varkappa_b$ and $-\varkappa_a+\varepsilon_b$ with $a\leq l<b$. Hence $n-a\geq x_a,y_a\geq(n-a)-(n-l)\geq0$ for $a\leq l$, and $n-b\leq x_b,y_b\leq(n-b)+l\leq n-1$ for $b>l$, so all the coordinates belong to $\{0,\dots,n-1\}$. Since the weight is regular, both $(x_a)$ and $(y_a)$ are permutations of $0,\dots,n-1$.

    If $i=2l-1$, then the odd weights are $-\varepsilon_a+\varkappa_b$ with $a\leq l\leq b$ and $-\varkappa_a+\varepsilon_b$ with $a<l<b$. In the same way we get $-1\leq x_a\leq n-1$ and $0\leq y_a\leq n$, and we have $\sum_a(x_a+y_a)=n(n-1)$. If all $x_a\geq0$, then $(x_a)$ is a permutation of $0,\dots,n-1$. Hence $\sum_ay_a=0+1+\dots+(n-1)$ is the smallest possible sum of $n$ different nonnegative integers, and $(y_a)$ is also a permutation of $0,\dots,n-1$. The equality $x_a=-1$ is possible only if $a=l$ and $\lambda$ contains all the summands $-\varepsilon_l+\varkappa_b$, $b\geq l$. In this case $y_b\geq n-b+1\geq1$ for $b\geq l$ and $y_a\geq l-a\geq1$ for $a<l$. So $(y_a)$ is a permutation of $1,\dots,n$, and, in the same way as before, $(x_a)$ is a permutation of $-1,\dots,n-2$. Adding $1$ to all $x_a$ and subtracting $1$ from all $y_a$, we see that $\lambda+\rho'\in W\rho'$.
    \end{proof}
By Theorem~\ref{thm:UpperTriangular} and Remark~\ref{rem:OddOrder}(2), the induction for the embeddings of both lemmas is upper triangular with respect to the order generated by the odd simple roots of the bigger algebra, i.e. by $\alpha_i,\alpha_{i+1}$ and by $\alpha_1,\dots,\alpha_{2n-1}$, respectively. Here $-\beta_1,\dots,-\beta_M$ are the odd weights of $\fp_{i,i+1}(deg)/\fb(deg)$ and of $\fp_{\widehat 0}(deg)/\fb(deg)$, and the Cartan subalgebra is extended to that of $\fgl(n|n)$, so that $X_1,\dots,X_n,Y_1,\dots,Y_n$ are independent variables. This is necessary, because $\alpha_1+\alpha_3+\dots+\alpha_{2n-1}=0$ on the Cartan subalgebra of $\fsl(n|n)$. For example, on this Cartan subalgebra for $n=i=3$ both weights $\rho_{\bar{0}}+\alpha_3$ and $\rho_{\bar{0}}-\alpha_3$ belong to the polytope $\Pi_{\fc\sto\fa}$ of the second lemma, so $\rho_{\bar{0}}$ is not its vertex.

    The action of the Hecke operators in our case is the following.

\begin{align*}
    [\fT_{2i-1}]=&(1-X_i^{-1}X_{i+1})^{-1}(1-X_i^{-1}X_{i+1}s_{\varepsilon_i-\varepsilon_{i+1}})(1-t_1X_i^{-1}Y_i)(1-t_2Y_i^{-1}X_{i+1}), ~i=1,\dots,n;\\
    [\fT_{2i}]=&(1-Y_i^{-1}Y_{i+1})^{-1}(1-Y_i^{-1}Y_{i+1}s_{\varkappa_i-\varkappa_{i+1}})(1-t_2Y_i^{-1}X_{i+1})(1-t_1X_{i+1}^{-1}Y_{i+1}), ~i=1,\dots,n;\\
    [\fT_{2n-1}]=&(1-q^{-1}X_n^{-1}X_{1})^{-1}(1-q^{-1}X_n^{-1}X_{1}s_{\varepsilon_n-\varepsilon_{1}+\delta})(1-t_1X_n^{-1}Y_n)(1-q^{-1}t_2Y_n^{-1}X_{1});\\
    [\fT_{0}]=&(1-q^{-1}Y_n^{-1}Y_{1})^{-1}(1-q^{-1}Y_n^{-1}Y_{1}s_{\varepsilon_n-\varepsilon_{1}+\delta})(1-q^{-1}t_2Y_n^{-1}X_1)(1-t_1X_1^{-1}Y_{1}).
\end{align*}    

\subsection{Macdonald operators}

In this subsection we describe a family of commuting self-adjoint operators which includes our Macdonald operators of type $\widehat{\fsl(n|n)}$. Put
\[
K_{I,J}=
\frac{\displaystyle
\prod_{i\in I,\ j'\notin J}\left(1-t_2\,\frac{X_i}{Y_{j'}}\right)
\prod_{j\in J,\ i'\notin I}\left(1-t_1\,\frac{Y_j}{X_{i'}}\right)}
{\displaystyle
\prod_{i\in I,\ i'\notin I}\left(1-\frac{X_i}{X_{i'}}\right)
\prod_{j\in J,\ j'\notin J}\left(1-\frac{Y_j}{Y_{j'}}\right)},
\qquad
\mathcal G_{a,b}=
\sum_{|I|=a,\ |J|=b}K_{I,J}\,T_{q,X_I}T_{q,Y_J},
\]
where $T_{q,X_I}T_{q,Y_J}$ multiplies $X_i$ by $q$ for $i\in I$ and $Y_j$ by $q$ for $j\in J$, and
\[
X_{I^c}=\prod_{i\notin I}X_i,\qquad
Y_{J^c}=\prod_{j\notin J}Y_j.
\]
We also use the shorthand $\mathcal G_i:=\mathcal G_{i,i}$ for $0\leq i\leq n$.
\begin{lemma}\label{lem:EvenOperators}
\[
\mathcal M_i=\mathcal G_n^{-1}\mathcal G_{n-i}\mathcal G_i
\qquad(1\leq i\leq n-1).
\]
\end{lemma}

We define the following family of operators, which can also be expressed as a linear combination of Macdonald operators associated with a family of subalgebras:
\begin{equation}\label{eq:C}
\begin{aligned}
\mathcal C_m={}&
\mathcal G_n^{-1}\mathcal G_{n-1,n}\mathcal G_{m+1,m}+\sum_{|I|=|J|=m}
\left(
q^{-1}t_2^{\,n-m}\frac{X_{I^c}}{Y_{J^c}}
+t_1^{\,n-m}\frac{Y_{J^c}}{X_{I^c}}
\right)K_{I,J}\,T_{q,X_I}T_{q,Y_J}.
\end{aligned}
\end{equation}
Note that $\mathcal G_n(X_i)=qX_i$ and $\mathcal G_n(Y_i)=qY_i$.

\begin{lemma}\label{lem:ExtPairing}
The $\Ext$-pairing of the Lie superalgebra $\fp_0$ is equal to
\[
\langle f,g\rangle_{\Tau}=\bigl(f^*g\,\Delta\bigr)_0,
\]
where $(\,\cdot\,)_0$ is the constant term in $X_1,\dots,X_n,Y_1,\dots,Y_n$ and
\[
\Delta=(q;q)_\infty^{2n-1}
\frac{\displaystyle\prod_{l\geq0}\prod_{i\neq i'}(1-q^lX_i/X_{i'})
\prod_{j\neq j'}(1-q^lY_j/Y_{j'})}
{\displaystyle\prod_{l\geq0}\prod_{i,j}
(1-q^lt_2\,X_i/Y_j)(1-q^lt_1\,Y_j/X_i)} .
\]
Here $\Delta$ is the inverse of the character of the universal enveloping algebra of the superalgebra modulo that of the Cartan subalgebra.
\end{lemma}

\begin{proposition}\label{prop:Commutation}
The operators $\mathcal G_i$, $1\leq i\leq n$, pairwise commute. In particular, the operators
\[
\mathcal M_i\quad(1\leq i\leq n-1),\qquad \mathcal G_n
\]
form a commuting family.
\end{proposition}

\begin{proof}
We compare with the generalized Macdonald operators $S^+[m]$ of Arutyunov--Hardi--Klabbers~\cite[equation~(4.2)]{ArutyunovHardiKlabbers-2026}. Rename their variables by
\[
Q_i^0=X_i,\qquad Q_i^1=Y_i,\qquad \mu^0=t_2,\qquad \mu^1=t_1.
\]
Then:
\[
S^+[m]=(t_1t_2)^{-\binom m2-m(n-m)}\mathcal G_{m,m}.
\]
Trace formula \cite{ArutyunovHardiKlabbers-2026}, Equation(4.1) produces commuting Hamiltonians, and the Equations~(4.3)--(4.4) convert these into the operators $S^+[m]$. Hence the $\mathcal G_{m,m}$ commute. 
\end{proof}

\begin{conjecture}\label{conj:CommonEigenbasis}
The operators
\[
\mathcal M_i\quad(1\leq i\leq n-1),\qquad
\mathcal G_n,\qquad
\mathcal C_m\quad(0\leq m\leq n-2)
\]
admit a common eigenbasis on the Laurent-polynomial representation of $\widehat{\mathfrak{sl}(n|n)}^{\mathrm{deg}}$, orthogonal with respect to $\langle\,\cdot\,,\,\cdot\,\rangle_\Tau$.
\end{conjecture}

\section*{Acknowledgements}

The work of S.~A. was partially supported by Beijing NSF grant IS-25025.

\textit{AI statement:} A large variety of language models was used during the work on this project. This includes extensive computer algebra experiments carried out throughout the project and TiKZ code for the pictures, and partial proofreading. Additionally, the appearance of difference operators from our example in Section \ref{sec:DegeneratedGL} in a recent  \cite{ArutyunovHardiKlabbers-2026} was discovered by a language model. The mathematical content and all proofs in this text, however, were written manually in their entirety with only grammar checks and polishing performed by a language model.

\appendix

	\section{Recollection from homological algebra}\label{sec:HomologicalAlgebra}
	In this section we fix the conventions on Grothendieck groups, derived functors and $\Ext$-groups used throughout the paper. All statements are standard; we refer to~\cite[Chapter~10]{weibel1994introduction} and~\cite[Chapter~13]{KashiwaraSchapira-2006} for details. Throughout the section $\mathcal C$ and $\mathcal D$ denote essentially small abelian categories.

	\subsection{Grothendieck group}\label{ssec:GrothendieckGroup}
	\begin{definition}\label{def:GrothendieckGroup}
		The \emph{Grothendieck group} $K_0(\mathcal C)$ of an abelian category $\mathcal C$ is the abelian group generated by the isomorphism classes $[A]$ of objects $A\in\mathcal C$ subject to the relations
		\[[B]=[A]+[C]\quad\text{for every short exact sequence}\quad 0\rightarrow A\rightarrow B\rightarrow C\rightarrow 0.\]
	\end{definition}
	In particular, $[A\oplus C]=[A]+[C]$. If every object of $\mathcal C$ has finite length, as is the case for the categories of finite-dimensional modules considered below, then by the Jordan--H\"older theorem $K_0(\mathcal C)$ is a free abelian group with a basis formed by the classes of simple objects: $[M]=\sum_{L}[M:L]\,[L]$, where $[M:L]$ is the multiplicity of a simple object $L$ in a composition series of $M$.

	A functor $F\colon\mathcal C\rightarrow\mathcal D$ is called \emph{exact} if it is additive and preserves short exact sequences, i.e. for any short exact sequence $0\rightarrow A\rightarrow B\rightarrow C\rightarrow 0$ in $\mathcal C$ the sequence $0\rightarrow FA\rightarrow FB\rightarrow FC\rightarrow 0$ is exact in $\mathcal D$. By definition, an exact functor induces a homomorphism of Grothendieck groups
	\[[F]\colon K_0(\mathcal C)\rightarrow K_0(\mathcal D),\qquad [F][A]:=[FA].\]

	In order to treat functors that are not exact, we pass to complexes. We use the cohomological grading: a complex $M^\bullet=(\dots\rightarrow M^{i-1}\rightarrow M^{i}\rightarrow M^{i+1}\rightarrow\dots)$ has a differential of degree $+1$ and cohomology $H^i(M^\bullet)$, and the shifted complex is $(M^\bullet[1])^{i}:=M^{i+1}$ with the differential multiplied by $-1$. A morphism of complexes is a \emph{quasi-isomorphism} if it induces isomorphisms of all cohomology groups. The \emph{derived category} $D(\mathcal C)$ is the localization of the category $\Kom(\mathcal C)$ of complexes in $\mathcal C$ with respect to the class $\mathcal Q$ of quasi-isomorphisms:
	\[D(\mathcal C):=\Kom(\mathcal C)[\mathcal Q^{-1}].\]
	We denote by $D^b(\mathcal C)$, $D^-(\mathcal C)$ and $D^+(\mathcal C)$ the full subcategories of $D(\mathcal C)$ formed by the complexes whose cohomology is bounded, bounded above and bounded below, respectively. An object $A\in\mathcal C$ is identified with the complex concentrated in degree $0$, which makes $\mathcal C$ a full subcategory of $D^b(\mathcal C)$. The derived category is triangulated, and its exact triangles
	\[A^\bullet\rightarrow B^\bullet\rightarrow C^\bullet\xrightarrow{+1}\]
	generalize short exact sequences: every short exact sequence of complexes $0\rightarrow A^\bullet\rightarrow B^\bullet\rightarrow C^\bullet\rightarrow 0$ defines an exact triangle, and every exact triangle gives rise to the long exact sequence of cohomology
	\[\dots\rightarrow H^i(A^\bullet)\rightarrow H^i(B^\bullet)\rightarrow H^i(C^\bullet)\rightarrow H^{i+1}(A^\bullet)\rightarrow\dots.\]

	\begin{definition}\label{def:EulerCharacteristic}
		The \emph{Euler characteristic} of a bounded complex $M^\bullet$ is the class
		\[[M^\bullet]:=\sum_{i\in\mathbb Z}(-1)^i[M^i]\ \in K_0(\mathcal C).\]
	\end{definition}

	\begin{lemma}\label{lem:EulerCharacteristic}
		Let $M^\bullet$ be a bounded complex in $\mathcal C$. Then
		\begin{enumerate}
			\item $[M^\bullet]=\sum_{i\in\mathbb Z}(-1)^i[H^i(M^\bullet)]$; in particular, quasi-isomorphic complexes have the same Euler characteristic, so that $[M^\bullet]$ is well defined for $M^\bullet\in D^b(\mathcal C)$;
			\item $[M^\bullet[1]]=-[M^\bullet]$;
			\item $[B^\bullet]=[A^\bullet]+[C^\bullet]$ for every exact triangle $A^\bullet\rightarrow B^\bullet\rightarrow C^\bullet\xrightarrow{+1}$ in $D^b(\mathcal C)$.
		\end{enumerate}
	\end{lemma}
	\begin{proof}
		The first item follows from the short exact sequences $0\rightarrow Z^i\rightarrow M^i\rightarrow d(M^i)\rightarrow 0$ and $0\rightarrow d(M^{i-1})\rightarrow Z^i\rightarrow H^i(M^\bullet)\rightarrow 0$, where $Z^i\subset M^i$ denotes the subobject of cocycles. The second item is clear, and the third one follows from the first item and the long exact sequence of cohomology.
	\end{proof}
	Thus the Euler characteristic extends the map $A\mapsto[A]$ from $\mathcal C$ to bounded complexes. In other words, $K_0(\mathcal C)$ is also the Grothendieck group of the triangulated category $D^b(\mathcal C)$, that is, the abelian group generated by the isomorphism classes of objects of $D^b(\mathcal C)$ subject to the relations $[B^\bullet]=[A^\bullet]+[C^\bullet]$ for all exact triangles: the isomorphism is given by the Euler characteristic, and its inverse is induced by the embedding $\mathcal C\subset D^b(\mathcal C)$. In this sense $D^b(\mathcal C)$ is a categorification of $K_0(\mathcal C)$, and the homological shift $[1]$ categorifies the multiplication by $-1$. An exact functor $F$ acts on complexes termwise, and $[F(M^\bullet)]=[F][M^\bullet]$.

	The Euler characteristic of an unbounded complex is defined by the same formula whenever the infinite sum makes sense, for instance in a suitable completion of $K_0(\mathcal C)$.

	\subsection{Left and right derived functors}\label{ssec:DerivedFunctors}
	An additive functor $F\colon\mathcal C\rightarrow\mathcal D$ is called \emph{right exact} if for any exact sequence $A\rightarrow B\rightarrow C\rightarrow 0$ the sequence $FA\rightarrow FB\rightarrow FC\rightarrow 0$ is exact, and \emph{left exact} if for any exact sequence $0\rightarrow A\rightarrow B\rightarrow C$ the sequence $0\rightarrow FA\rightarrow FB\rightarrow FC$ is exact. For example, a left adjoint functor is right exact and a right adjoint functor is left exact. A functor which is not exact does not preserve quasi-isomorphisms, so its termwise action on complexes has to be replaced by the corresponding derived functor. Classically, derived functors are computed by projective or injective resolutions. However, the categories of finite-dimensional modules considered in this paper need not have enough projective or injective objects, and we use resolutions by acyclic objects instead.

	\begin{definition}\label{def:Acyclic}
		Let $F\colon\mathcal C\rightarrow\mathcal D$ be a right exact functor. An object $C\in\mathcal C$ is called \emph{$F$-acyclic} if for every short exact sequence $0\rightarrow A\rightarrow B\rightarrow C\rightarrow 0$ the sequence $0\rightarrow FA\rightarrow FB\rightarrow FC\rightarrow 0$ is exact. Dually, if $G\colon\mathcal C\rightarrow\mathcal D$ is left exact, an object $A\in\mathcal C$ is called \emph{$G$-acyclic} if for every short exact sequence $0\rightarrow A\rightarrow B\rightarrow C\rightarrow 0$ the sequence $0\rightarrow GA\rightarrow GB\rightarrow GC\rightarrow 0$ is exact.
	\end{definition}

	\begin{definition}\label{def:AdaptedClass}
		A class of objects $\mathfrak A(F)\subset\mathcal C$ is called \emph{adapted} to a right exact functor $F$ if
		\begin{enumerate}
			\item all objects of $\mathfrak A(F)$ are $F$-acyclic;
			\item $\mathfrak A(F)$ is closed under kernels of surjections: if $0\rightarrow A\rightarrow B\rightarrow C\rightarrow 0$ is exact and $B,C\in\mathfrak A(F)$, then $A\in\mathfrak A(F)$;
			\item there are enough objects in $\mathfrak A(F)$: every $M\in\mathcal C$ admits a surjection $P\twoheadrightarrow M$ with $P\in\mathfrak A(F)$.
		\end{enumerate}
		Dually, a class $\mathfrak A(G)$ is \emph{adapted} to a left exact functor $G$ if its objects are $G$-acyclic, it is closed under cokernels of injections, and every $M\in\mathcal C$ admits an injection $M\hookrightarrow I$ with $I\in\mathfrak A(G)$.
	\end{definition}
	For instance, if $\mathcal C$ has enough projective (resp. injective) objects, then the projective (resp. injective) objects form a class adapted to any right (resp. left) exact functor.

	Let $\mathfrak A(F)$ be adapted to $F$. Applying the third condition repeatedly, we see that every object $M\in\mathcal C$ admits an \emph{$\mathfrak A(F)$-resolution}, i.e. an exact sequence
	\[\dots\rightarrow P^{-2}\rightarrow P^{-1}\rightarrow P^{0}\rightarrow M\rightarrow 0\qquad\text{with}\quad P^{-k}\in\mathfrak A(F),\]
	in other words, a quasi-isomorphism $P^\bullet\rightarrow M$ from a complex of objects of $\mathfrak A(F)$ concentrated in non-positive degrees. More generally, every complex $M^\bullet\in D^-(\mathcal C)$ is quasi-isomorphic to a bounded above complex of objects of $\mathfrak A(F)$, and the first two conditions guarantee that $F$ maps acyclic bounded above complexes of objects of $\mathfrak A(F)$ to acyclic complexes. Dually, for a class $\mathfrak A(G)$ adapted to a left exact functor $G$, every $M\in\mathcal C$ admits an $\mathfrak A(G)$-resolution $0\rightarrow M\rightarrow I^0\rightarrow I^1\rightarrow I^2\rightarrow\dots$ with $I^k\in\mathfrak A(G)$, and every $M^\bullet\in D^+(\mathcal C)$ is quasi-isomorphic to a bounded below complex of objects of $\mathfrak A(G)$.

	\begin{definition}\label{def:DerivedFunctors}
		Let $F$ be a right exact functor with an adapted class $\mathfrak A(F)$. The \emph{left derived functor} $\mathbf LF\colon D^-(\mathcal C)\rightarrow D^-(\mathcal D)$ is defined by
		\[\mathbf LF(M^\bullet):=F(P^\bullet)=\bigl(\dots\rightarrow F(P^{i-1})\rightarrow F(P^i)\rightarrow F(P^{i+1})\rightarrow\dots\bigr),\]
		where $P^\bullet\rightarrow M^\bullet$ is a quasi-isomorphism from a bounded above complex $P^\bullet$ of objects of $\mathfrak A(F)$. Dually, the \emph{right derived functor} of a left exact functor $G$ with an adapted class $\mathfrak A(G)$ is $\mathbf RG\colon D^+(\mathcal C)\rightarrow D^+(\mathcal D)$, $\mathbf RG(M^\bullet):=G(I^\bullet)$, where $M^\bullet\rightarrow I^\bullet$ is a quasi-isomorphism to a bounded below complex $I^\bullet$ of objects of $\mathfrak A(G)$. We set
		\[\mathbf L^iF(M^\bullet):=H^i\bigl(\mathbf LF(M^\bullet)\bigr),\qquad \mathbf R^iG(M^\bullet):=H^i\bigl(\mathbf RG(M^\bullet)\bigr).\]
	\end{definition}
	The derived functors do not depend, up to a canonical isomorphism, on the choice of the resolutions and of the adapted classes, since they are characterized by a universal property, see~\cite[\S10.5]{weibel1994introduction} and~\cite[\S13.3]{KashiwaraSchapira-2006}. They are triangulated functors, i.e. they commute with the shift $[1]$ and map exact triangles to exact triangles. In particular, a short exact sequence $0\rightarrow A\rightarrow B\rightarrow C\rightarrow 0$ in $\mathcal C$ gives rise to the long exact sequences
	\begin{multline*}
    \dots\rightarrow\mathbf L^{-1}F(C)\rightarrow\mathbf L^0F(A)\rightarrow\mathbf L^0F(B)\rightarrow\mathbf L^0F(C)\rightarrow 0,\qquad
\\ \qquad
    0\rightarrow\mathbf R^0G(A)\rightarrow\mathbf R^0G(B)\rightarrow\mathbf R^0G(C)\rightarrow\mathbf R^1G(A)\rightarrow\dots.
    \end{multline*}
	Moreover, $\mathbf L^0F(M)=F(M)$ and $\mathbf R^0G(M)=G(M)$ for $M\in\mathcal C$, while $\mathbf L^iF(P)=0$ and $\mathbf R^iG(I)=0$ for $i\neq0$, $P\in\mathfrak A(F)$ and $I\in\mathfrak A(G)$. If $F$ is exact, then all objects of $\mathcal C$ form an adapted class, and the derived functor is given by the termwise application of $F$; we denote this functor on the derived category by the same symbol $F$.

	If every object of $\mathcal C$ admits an $\mathfrak A(F)$-resolution of length at most $d$, i.e. with $P^{-k}=0$ for $k>d$, then $\mathbf L^iF(M)=0$ for $i<-d$ and all $M\in\mathcal C$, and $\mathbf LF$ maps $D^b(\mathcal C)$ to $D^b(\mathcal D)$. Similarly, if every object admits an $\mathfrak A(G)$-resolution of length at most $d$, then $\mathbf R^iG(M)=0$ for $i>d$, and $\mathbf RG$ maps $D^b(\mathcal C)$ to $D^b(\mathcal D)$.

	\begin{remark}\label{rem:GradingConventions}
		Since we use the cohomological grading, the resolutions used for right exact functors are negatively graded, $P^\bullet=(\dots\rightarrow P^{-2}\rightarrow P^{-1}\rightarrow P^0)$; this is the homological convention $P_k=P^{-k}$ written cohomologically. Consequently,
		\[\mathbf L^iF(M)=0\quad\text{for } i>0,\qquad \mathbf L^0F(M)=F(M),\]
		and the classical left derived functors are $L_kF=\mathbf L^{-k}F$. On the contrary, the resolutions used for left exact functors are positively graded, $I^\bullet=(I^0\rightarrow I^1\rightarrow I^2\rightarrow\dots)$, and
		\[\mathbf R^iG(M)=0\quad\text{for } i<0,\qquad \mathbf R^0G(M)=G(M).\]
		For example, if every object admits adapted resolutions of length one, then the only nonzero derived functors are $\mathbf L^0F$, $\mathbf L^{-1}F$ and $\mathbf R^0G$, $\mathbf R^1G$.
	\end{remark}

	\begin{lemma}\label{lem:DerivedAdditive}
		Let $F\colon\mathcal C\rightarrow\mathcal D$ be a right exact functor with an adapted class $\mathfrak A(F)$ such that every object of $\mathcal C$ admits an $\mathfrak A(F)$-resolution of finite length. Then $\mathbf LF$ is additive on the level of characters, that is, on Grothendieck groups: for every exact triangle $A^\bullet\rightarrow B^\bullet\rightarrow C^\bullet\xrightarrow{+1}$ in $D^b(\mathcal C)$
		\[[\mathbf LF(B^\bullet)]=[\mathbf LF(A^\bullet)]+[\mathbf LF(C^\bullet)]\quad\text{in}\quad K_0(\mathcal D).\]
		Consequently, the class $[\mathbf LF(M^\bullet)]$ depends only on $[M^\bullet]\in K_0(\mathcal C)$, and $\mathbf LF$ induces the homomorphism of Grothendieck groups
		\[[\mathbf LF]\colon K_0(\mathcal C)\rightarrow K_0(\mathcal D),\qquad [\mathbf LF][M]:=[\mathbf LF(M)]=\sum_{i\leq 0}(-1)^i\,[\mathbf L^iF(M)].\]
		The same holds for the right derived functor $\mathbf RG$ of a left exact functor $G$ admitting finite $\mathfrak A(G)$-resolutions, with $[\mathbf RG][M]=\sum_{i\geq 0}(-1)^i\,[\mathbf R^iG(M)]$.
	\end{lemma}
	This is a consequence of Lemma~\ref{lem:EulerCharacteristic} and of the fact that derived functors are triangulated, see e.g.~\cite[\S10.5]{weibel1994introduction}. When the Grothendieck groups are identified with groups of characters, as in~\S\ref{ssec:CategoriesOfRepresentations}, Lemma~\ref{lem:DerivedAdditive} says that the character of $\mathbf LF(M^\bullet)$ is determined by the character of $M^\bullet$ and depends on it additively.

	\subsection{Ext-pairing}\label{ssec:ExtPairing}
	In this subsection $\mathcal C$ is a $\Bbbk$-linear abelian category. For bounded complexes $M^\bullet,N^\bullet\in D^b(\mathcal C)$ and $i\in\mathbb Z$ we set
	\[\Ext^i_{\mathcal C}(M^\bullet,N^\bullet):=\Hom_{D^b(\mathcal C)}(M^\bullet,N^\bullet[i]).\]
	For objects $M,N\in\mathcal C$ we have $\Ext^0_{\mathcal C}(M,N)=\Hom_{\mathcal C}(M,N)$ and $\Ext^i_{\mathcal C}(M,N)=0$ for $i<0$, while for $i>0$ these are the Yoneda extension groups. An exact triangle in either argument gives rise to a long exact sequence of $\Ext$-groups.

	We say that the functor $\Hom_{\mathcal C}$ \emph{admits finite resolutions in the first argument} if for all $M,N\in\mathcal C$ there exists a finite resolution
	\[0\rightarrow P^{-d}\rightarrow\dots\rightarrow P^{-1}\rightarrow P^0\rightarrow M\rightarrow 0\]
	such that $\Ext^i_{\mathcal C}(P^{-k},N)=0$ for $i>0$ and $\Hom_{\mathcal C}(P^{-k},N)$ is finite-dimensional for all $k$. Dually, $\Hom_{\mathcal C}$ \emph{admits finite resolutions in the second argument} if for all $M,N\in\mathcal C$ there exists a finite resolution $0\rightarrow N\rightarrow I^0\rightarrow\dots\rightarrow I^d\rightarrow 0$ such that $\Ext^i_{\mathcal C}(M,I^k)=0$ for $i>0$ and $\Hom_{\mathcal C}(M,I^k)$ is finite-dimensional for all $k$. In both cases $\Ext^\bullet_{\mathcal C}(M,N)$ is the cohomology of the finite complex $\Hom_{\mathcal C}(P^{-\bullet},N)$ (resp. $\Hom_{\mathcal C}(M,I^\bullet)$) of finite-dimensional vector spaces. For example, the first (resp. second) condition holds if $\mathcal C$ has enough projective (resp. injective) objects, every object has finite projective (resp. injective) dimension, and all $\Hom$-spaces in $\mathcal C$ are finite-dimensional.

	\begin{proposition}\label{prop:ExtPairing}
		Assume that the functor $\Hom_{\mathcal C}$ admits finite resolutions in one of its arguments. Then for all $M^\bullet,N^\bullet\in D^b(\mathcal C)$ the spaces $\Ext^i_{\mathcal C}(M^\bullet,N^\bullet)$ are finite-dimensional and vanish for all but finitely many $i$, and the Euler characteristic
		\[\left( M^\bullet,N^\bullet\right):=\sum_{i\in\mathbb Z}(-1)^i\dim\Ext^i_{\mathcal C}(M^\bullet,N^\bullet)\]
		depends only on the classes $[M^\bullet],[N^\bullet]\in K_0(\mathcal C)$. Thus it defines a bilinear pairing on the Grothendieck group, called the \emph{$\Ext$-pairing}:
		\[\left(\ttt,\ttt\right)\colon K_0(\mathcal C)\times K_0(\mathcal C)\rightarrow\mathbb Z,\qquad \left([M],[N]\right)=\sum_{i\geq 0}(-1)^i\dim\Ext^i_{\mathcal C}(M,N)\quad\text{for}\quad M,N\in\mathcal C.\]
	\end{proposition}
	The additivity in each argument follows from the long exact sequences of $\Ext$-groups. Note that the $\Ext$-pairing is not symmetric in general.

	\begin{definition}\label{def:GradedExtPairing}
		Assume that a free abelian group $\Tau$ of finite rank acts on $\mathcal C$ by exact autoequivalences $M\mapsto M\sh{\underline\tau}$, $\underline\tau\in\Tau$, as the grading shifts of~\S\ref{ssec:CategoriesOfRepresentations} do. Then $K_0(\mathcal C)$ is a module over $\mathbb Z[\Tau]$ with $t^{\underline\tau}[M]:=[M\sh{\underline\tau}]$, and one considers the graded $\Ext$-pairing
        \begin{equation}
		\left( [M^\bullet],[N^\bullet]\right)_{\Tau}:=\sum_{\underline\tau\in\Tau}\left( M^\bullet\sh{\underline\tau},N^\bullet\right)\, t^{\underline\tau}=\sum_{\underline\tau\in\Tau}\sum_{i\in\mathbb Z}(-1)^i\dim\Ext^i_{\mathcal C}(M^\bullet\sh{\underline\tau},N^\bullet)\, t^{\underline\tau}.
        \label{eq:SesquilinearForm}
        \end{equation}
		It is well defined whenever the assumptions of Proposition~\ref{prop:ExtPairing} hold and the sum over $\underline\tau$ makes sense, for instance, if only finitely many $\underline\tau$ contribute, or if the sum converges in a suitable completion of $\mathbb Z[\Tau]$. The graded $\Ext$-pairing is sesquilinear:
		\[\left( t^{\underline\sigma}x,y\right)_{\Tau}=t^{-\underline\sigma}\left( x,y\right)_{\Tau},\qquad \left( x,t^{\underline\sigma}y\right)_{\Tau}=t^{\underline\sigma}\left( x,y\right)_{\Tau}.\]
	\end{definition}

\printbibliography

@article{AnnoLogvinenko-2017,
	author        = {Anno, R. and Logvinenko, T.},
	title         = {Spherical {DG}-functors},
	journal       = {J. Eur. Math. Soc. (JEMS)},
	volume        = {19},
	number        = {9},
	pages         = {2577--2656},
	year          = {2017}
}

@misc{AMS,
	author        = {Arthamonov, S. and Makedonskyi, Ie. and Sarafannikov, D.},
	title         = {Categorification of the genus two {DAHA}},
	year          = {2026},
	eprint        = {2608.13278},
	archivePrefix = {arXiv},
	primaryClass  = {math.RT}
}

@article{ArthamonovShakirov-2019,
	author        = {Arthamonov, S. and Shakirov, Sh.},
	title         = {Genus two generalization of {$A_1$} spherical {DAHA}},
	journal       = {Selecta Math. (N.S.)},
	volume        = {25},
	number        = {2},
	eid           = {17},
	year          = {2019}
}

@article{ArutyunovHardiKlabbers-2026,
	author        = {Arutyunov, G. and Hardi, L. and Klabbers, R.},
	title         = {Quantum trigonometric spin {R}uijsenaars--{S}chneider models from {$K$}-theoretic {C}oulomb branches},
	journal       = {J. High Energy Phys.},
	number        = {12},
	eid           = {230},
	year          = {2026}
}

@article{AW,
	author        = {Askey, R. and Wilson, J.},
	title         = {Some basic hypergeometric orthogonal polynomials that generalize {J}acobi polynomials},
	journal       = {Mem. Amer. Math. Soc.},
	volume        = {54},
	number        = {319},
	year          = {1985}
}

@article{BF93,
	author        = {Bell, A. D. and Farnsteiner, R.},
	title         = {On the theory of {F}robenius extensions and its application to {L}ie superalgebras},
	journal       = {Trans. Amer. Math. Soc.},
	volume        = {335},
	number        = {1},
	pages         = {407--424},
	year          = {1993}
}

@article{bezrukavnikov2012affine,
	author        = {Bezrukavnikov, R. and Riche, S.},
	title         = {Affine braid group actions on derived categories of {S}pringer resolutions},
	journal       = {Ann. Sci. {\'E}c. Norm. Sup{\'e}r. (4)},
	volume        = {45},
	number        = {4},
	pages         = {535--599},
	year          = {2012}
}

@article{Bot57,
	author        = {Bott, R.},
	title         = {Homogeneous vector bundles},
	journal       = {Ann. of Math. (2)},
	volume        = {66},
	number        = {2},
	pages         = {203--248},
	year          = {1957}
}

@article{Cherednik-1992,
	author        = {Cherednik, I.},
	title         = {Double affine {H}ecke algebras, {K}nizhnik--{Z}amolodchikov equations, and {M}acdonald's operators},
	journal       = {Int. Math. Res. Not. IMRN},
	number        = {9},
	pages         = {171--180},
	year          = {1992}
}

@book{Cherednik-2005,
	author        = {Cherednik, I.},
	title         = {Double affine {H}ecke algebras},
	series        = {London Mathematical Society Lecture Note Series},
	number        = {319},
	publisher     = {Cambridge University Press},
	address       = {Cambridge},
	year          = {2005}
}

@article{CookeSamuelson-2021,
	ids           = {CS},
	author        = {Cooke, J. and Samuelson, P.},
	title         = {On the genus two skein algebra},
	journal       = {J. Lond. Math. Soc. (2)},
	volume        = {104},
	number        = {5},
	pages         = {2260--2298},
	year          = {2021}
}

@article{EW80,
	author        = {Enright, T. J. and Wallach, N. R.},
	title         = {Notes on homological algebra and representations of {L}ie algebras},
	journal       = {Duke Math. J.},
	volume        = {47},
	number        = {1},
	pages         = {1--15},
	year          = {1980}
}

@book{DictionaryOn,
	author        = {Frappat, L. and Sciarrino, A. and Sorba, P.},
	title         = {Dictionary on {L}ie algebras and superalgebras},
	publisher     = {Academic Press},
	address       = {San Diego, CA},
	year          = {2000}
}

@book{HarRD,
	author        = {Hartshorne, R.},
	title         = {Residues and duality},
	series        = {Lecture Notes in Mathematics},
	number        = {20},
	publisher     = {Springer-Verlag},
	address       = {Berlin},
	year          = {1966}
}

@book{Har77,
	author        = {Hartshorne, R.},
	title         = {Algebraic geometry},
	series        = {Graduate Texts in Mathematics},
	number        = {52},
	publisher     = {Springer-Verlag},
	address       = {New York},
	year          = {1977}
}

@article{Iwahori-1964,
	author        = {Iwahori, N.},
	title         = {On the structure of a {H}ecke ring of a {C}hevalley group over a finite field},
	journal       = {J. Fac. Sci. Univ. Tokyo Sect. I},
	volume        = {10},
	number        = {2},
	pages         = {215--236},
	year          = {1964}
}

@article{IwahoriMatsumoto-1965,
	author        = {Iwahori, N. and Matsumoto, H.},
	title         = {On some {B}ruhat decomposition and the structure of the {H}ecke rings of {$\mathfrak{p}$}-adic {C}hevalley groups},
	journal       = {Inst. Hautes {\'E}tudes Sci. Publ. Math.},
	volume        = {25},
	pages         = {5--48},
	year          = {1965}
}

@book{Jan03,
	author        = {Jantzen, J. C.},
	title         = {Representations of algebraic groups},
	edition       = {2},
	series        = {Mathematical Surveys and Monographs},
	number        = {107},
	publisher     = {American Mathematical Society},
	address       = {Providence, RI},
	year          = {2003}
}

@article{Jos85,
	author        = {Joseph, A.},
	title         = {On the {D}emazure character formula},
	journal       = {Ann. Sci. {\'E}c. Norm. Sup{\'e}r. (4)},
	volume        = {18},
	number        = {3},
	pages         = {389--419},
	year          = {1985}
}

@book{vdK93,
	author        = {van der Kallen, W.},
	title         = {Lectures on {F}robenius splittings and {$B$}-modules},
	series        = {Lectures on Mathematics and Physics},
	number        = {84},
	note          = {notes by S.~P.~Inamdar},
	publisher     = {Tata Institute of Fundamental Research},
	address       = {Bombay},
	year          = {1993}
}

@book{KashiwaraSchapira-2006,
	author        = {Kashiwara, M. and Schapira, P.},
	title         = {Categories and sheaves},
	series        = {Grundlehren der mathematischen Wissenschaften},
	number        = {332},
	publisher     = {Springer-Verlag},
	address       = {Berlin},
	year          = {2006}
}

@misc{KKhM,
	author        = {Kato, S. and Khoroshkin, A. and Makedonskyi, Ie.},
	title         = {Categorification of {DAHA} and {M}acdonald polynomials},
	year          = {2021},
	eprint        = {2103.10009},
	archivePrefix = {arXiv},
	primaryClass  = {math.RT},
	addendum      = {to appear in J. Reine Angew. Math.}
}

@article{Kem76,
	author        = {Kempf, G. R.},
	title         = {Linear systems on homogeneous spaces},
	journal       = {Ann. of Math. (2)},
	volume        = {103},
	number        = {3},
	pages         = {557--591},
	year          = {1976}
}

@book{KV95,
	author        = {Knapp, A. W. and Vogan, Jr., D. A.},
	title         = {Cohomological induction and unitary representations},
	series        = {Princeton Mathematical Series},
	number        = {45},
	publisher     = {Princeton University Press},
	address       = {Princeton, NJ},
	year          = {1995}
}

@incollection{Koornwinder-1992,
	author        = {Koornwinder, T. H.},
	title         = {{A}skey--{W}ilson polynomials for root systems of type {$BC$}},
	booktitle     = {Hypergeometric functions on domains of positivity, {J}ack polynomials, and applications ({T}ampa, {FL}, 1991)},
	series        = {Contemporary Mathematics},
	number        = {138},
	publisher     = {American Mathematical Society},
	address       = {Providence, RI},
	pages         = {189--204},
	year          = {1992}
}

@article{Koornwinder-2007,
	author        = {Koornwinder, T. H.},
	title         = {The relationship between {Z}hedanov's algebra {$AW(3)$} and the double affine {H}ecke algebra in the rank one case},
	journal       = {SIGMA Symmetry Integrability Geom. Methods Appl.},
	volume        = {3},
	eid           = {063},
	year          = {2007}
}

@article{Kuznetsov-2019,
	ids           = {Kuz19, kuznetsov2019calabi},
	author        = {Kuznetsov, A.},
	title         = {{C}alabi--{Y}au and fractional {C}alabi--{Y}au categories},
	journal       = {J. Reine Angew. Math.},
	volume        = {753},
	pages         = {239--267},
	year          = {2019}
}

@article{Lusztig-1989,
	author        = {Lusztig, G.},
	title         = {Affine {H}ecke algebras and their graded version},
	journal       = {J. Amer. Math. Soc.},
	volume        = {2},
	number        = {3},
	pages         = {599--635},
	year          = {1989}
}

@article{Macdonald-2000,
	author        = {Macdonald, I. G.},
	title         = {Orthogonal polynomials associated with root systems},
	journal       = {S{\'e}m. Lothar. Combin.},
	volume        = {45},
	eid           = {B45a},
	year          = {2000}
}

@book{Macdonald-2003,
	author        = {Macdonald, I. G.},
	title         = {Affine {H}ecke algebras and orthogonal polynomials},
	series        = {Cambridge Tracts in Mathematics},
	number        = {157},
	publisher     = {Cambridge University Press},
	address       = {Cambridge},
	year          = {2003}
}

@book{Mus,
	author        = {Musson, I. M.},
	title         = {{L}ie superalgebras and enveloping algebras},
	series        = {Graduate Studies in Mathematics},
	number        = {131},
	publisher     = {American Mathematical Society},
	address       = {Providence, RI},
	year          = {2012}
}

@incollection{NoumiStokman-2004,
	author        = {Noumi, M. and Stokman, J. V.},
	title         = {{A}skey--{W}ilson polynomials: an affine {H}ecke algebraic approach},
	booktitle     = {{L}aredo lectures on orthogonal polynomials and special functions},
	series        = {Advances in the Theory of Special Functions and Orthogonal Polynomials},
	publisher     = {Nova Science Publishers},
	address       = {Hauppauge, NY},
	pages         = {111--144},
	year          = {2004}
}

@article{Sahi-1999,
	author        = {Sahi, S.},
	title         = {Nonsymmetric {K}oornwinder polynomials and duality},
	journal       = {Ann. of Math. (2)},
	volume        = {150},
	number        = {1},
	pages         = {267--282},
	year          = {1999}
}

@article{Terwilliger-2011,
	author        = {Terwilliger, P.},
	title         = {The universal {A}skey--{W}ilson algebra},
	journal       = {SIGMA Symmetry Integrability Geom. Methods Appl.},
	volume        = {7},
	eid           = {069},
	year          = {2011}
}

@book{Vogan-1981,
	author        = {Vogan, Jr., D. A.},
	title         = {Representations of real reductive {L}ie groups},
	series        = {Progress in Mathematics},
	number        = {15},
	publisher     = {Birkh{\"a}user},
	address       = {Boston, MA},
	year          = {1981}
}

@book{weibel1994introduction,
	author        = {Weibel, C. A.},
	title         = {An introduction to homological algebra},
	series        = {Cambridge Studies in Advanced Mathematics},
	number        = {38},
	publisher     = {Cambridge University Press},
	address       = {Cambridge},
	year          = {1994}
}

@article{Zhedanov-1991,
	author        = {Zhedanov, A. S.},
	title         = {`{H}idden symmetry' of {A}skey--{W}ilson polynomials},
	journal       = {Theoret. and Math. Phys.},
	volume        = {89},
	number        = {2},
	pages         = {1146--1157},
	year          = {1991},
	addendum      = {translated from Teoret. Mat. Fiz. 89 (1991), no.~2, 190--204}
}

@misc{Khoroshkin-2013,
	author        = {Khoroshkin, A.},
	title         = {Highest weight categories and {M}acdonald polynomials},
	year          = {2013},
	eprint        = {1312.7053},
	archivePrefix = {arXiv},
	primaryClass  = {math.RT}
}
\end{document}